\documentclass{article}
\usepackage[margin=1in]{geometry}
\usepackage{graphicx} 
\usepackage{amsmath}
\usepackage{amsthm}
\usepackage{amssymb}
\usepackage{bbm}
\usepackage{tikz-cd}
\usepackage[noadjust]{cite}
\usepackage{hyperref}
\usepackage{authblk}
\usepackage{tikz}
\usepackage{tikzit}
\usetikzlibrary{calc}
\usepackage{mathdots}
\usepackage{enumerate}
\usepackage{comment}
\usepackage{float}
\usepackage[OT1]{fontenc}
\tikzset{
  symbol/.style={
    draw=none,
    every to/.append style={
      edge node={node [sloped, allow upside down, auto=false]{$#1$}}}
  }
}

\newtheorem{thm}{Theorem}[section]
\newtheorem{prop}[thm]{Proposition}
\newtheorem{lem}[thm]{Lemma}
\newtheorem{cor}[thm]{Corollary}

\newtheorem{thmalpha}{Theorem}

\newcommand{\googlebooks}[1]{(preview at \href{https://books.google.com/books?id=#1}{google books})}

\newcommand{\numdam}[1]{}

\theoremstyle{remark}

\theoremstyle{definition}
\newtheorem{ex}[thm]{Example}
\newtheorem{defn}[thm]{Definition}

\newtheorem{rmk}[thm]{Remark}
\newtheorem{cex}[thm]{Counterexample}

\DeclareMathOperator{\Tr}{Tr}

\DeclareMathOperator{\End}{End}
\DeclareMathOperator{\Hom}{Hom}
\DeclareMathOperator{\coev}{coev}
\DeclareMathOperator{\ev}{ev}
\DeclareMathOperator{\Rot}{Rot}
\DeclareMathOperator{\id}{id}

\DeclareMathOperator{\Ad}{Ad}

\allowdisplaybreaks

\title{On the Graph Planar Algebra Embedding Theorem of Morrison and Walker}
\author{Junhwi Lim}
\date{}

\begin{document}

\maketitle

\begin{abstract}
    This note is based on the 2010 preprint of Morrison and Walker~\cite{MW10}. We follow the outline of their proof of the graph planar algebra embedding theorem and provide the analytic details needed to verify the $C^*$-condition, particularly in the infinite-depth case.
\end{abstract}
\tableofcontents
\section{Introduction}
The study of subfactors was initiated by Jones \cite{MR0696688}. He introduced the notion of the \textit{Jones index} which measures the size of a factor relative to its subfactor. He also proved that the only possible values of Jones indices are
$$
\left\{4\cos^2\frac{\pi}{n}: n\ge 3\right\}\cup[4,\infty].
$$
Later, a finer invariant, the \textit{standard invariant} for subfactors, which consists of the inclusion data of higher relative commutants was introduced \cite{MR0934296,MR999799,MR1278111}. 
Popa showed that the standard invariant completely classifies a certain class of subfactors, called the \textit{amenable} subfactors \cite{MR1278111}. Hence, understanding the standard invariant is an important task in the classification problem for subfactors. 

The standard invariant of subfactors has several equivalent axiomatizations. As one axiomatization, Ocneanu introduced the notion of \textit{paragroup}, which was later formalized by Kawahigashi \cite{MR1308617}.
Popa introduced the \textit{standard $\lambda$-lattice} \cite{MR1334479} as another axiomatization. Jones introduced \textit{planar algebra}, which is formulated by diagrams, and proved that it is equivalent to the standard $\lambda$-lattice  \cite{jones1999planaralgebrasi, MR4374438,MR2732052}. M\"uger interpreted the standard invariant using Longo's \textit{Q-system} \cite{MR1027496} and the language of tensor categories \cite{MR1966524}.

A \textit{planar algebra} consists of a family of vector spaces, called \textit{box spaces}, and an action of planar operads, i.e. multilinear actions of certain diagrams called \textit{planar tangles}. For the definition of a planar tangle, see Definition \ref{planar tangle}.
The use of planar algebra facilitates the classification of subfactors, since diagrams simplify complicated computations. 

Two important steps in constructing a subfactor planar algebra are to verify \emph{evaluability} and \emph{positivity}.
A powerful technique for proving positivity is the \textit{graph planar algebra embedding }\cite{MR2812459,MW10,MR4598730,MR4593126,BCgpa23}. 
A \textit{graph planar algebra} is a planar algebra that can be constructed from the data of a graph \cite{MR1865703, Jon19}. When the graph is a bipartite, the box spaces of the graph planar algebra have C*-algebra structure \cite{MR1865703, MR2674118}. For a non-bipartite graph, the box spaces do not have associative algebra structure, and when the graph is infinite, box spaces can be infinite dimensional. Therefore, the proof of the C*-condition needs additional technical details. 
An \textit{evaluable} or \textit{finite-dimensional} planar $*$-algebra that admits a $*$-embedding into a graph planar algebra inherits a \textit{C*-planar algebra} structure. Hence, positivity can be shown simply by finding an appropriate graph and an embedding.

The graph planar algebra embedding theorem states that a subfactor planar algebra can be embedded into a certain graph planar algebra. This theorem has various versions: Jones and Penneys showed that every finite depth subfactor admits an embedding into the graph planar algebra associated to the \textit{principal graph} \cite{MR2812459}. 
Morrison and Walker proved the theorem in a more general setting that includes the infinite depth case and lattices of intermediate subfactors \cite{MW10}. In particular, their version of graph planar algebras are not necessarily constructed from bipartite graphs.
Grossman, Morrison, Peters, Penneys and Snyder characterized the graph planar algebra embedding in terms of module categories \cite{MR4598730}: If $N\subseteq M$ is a finite depth subfactor, $\mathcal{P}$ is its planar algebra, and
$\mathcal{C}$ is the unitary multifusion category associated to $N\subseteq M$, then there is a 1-1 correspondence between the embeddings into the graph planar algebra of a finite connected bipartite graph $\Gamma$ and the indecomposable finitely semisimple pivotal $\mathcal{C}$-module C*-categories $\mathcal{M}$ whose fusion graph with respect to ${}_NL^2(M)_M$ is the bipartite $\Gamma$. This implies that if the planar algebra of a finite depth subfactor has a graph planar embedding then the graph has to be some fusion graph. Coles, Huston, Penneys, and Srinivas gave an alternative proof
of the finite depth module embedding theorem using towers of
algebras \cite[Corollary 5.2]{MR4227743}.
Using a similar module category formulation, Chen gave an alternative proof of the embedding theorem of Morrison and Walker \cite{MW10} for the infinite depth subfactor case \cite{MR4721020}. 
Montgomery \cite{MR4593126} and Bisch and C\'aceres \cite{BCgpa23} showed that for a subfactor constructed from a finite dimensional nondegenerate commuting square, its planar algebra can be embedded into the graph planar algebra of the Bratteli diagram for one of the inclusions in the commuting square. 

This note is based on an unpublished preprint of Morrison and Walker \cite{MW10}. Following their approach, we give a detailed planar algebraic proof of the following version of their graph planar algebra embedding theorem.
\begin{thmalpha}[{\cite[Theorem 4.10]{MW10}}]\label{theorem A}
    Let $G$ be a graph, $\mathcal{P}$ be a subfactor $G$-planar algebra, $\Gamma(\mathcal{P})$ be the principal graph of $\mathcal{P}$, $\pi_{\mathcal{P}}:\Gamma(\mathcal{P})\rightarrow G$ be the canonical Perron-Frobenius homomorphism associated to $\Gamma(\mathcal{P})$ and $\mathcal{G}(\pi_{\mathcal{P}})$ be the graph planar algebra associated to $\pi_{\mathcal{P}}$. Then there is a $*$-embedding from $\mathcal{P}$ into $\mathcal{G}(\pi_{\mathcal{P}})$.
\end{thmalpha}
The theorem in \cite{MW10} proves a very general version of Theorem \ref{theorem A}. However, this level of generality is not necessary for applications to subfactors. Thus, we specialize to a case relevant to subfactors and discuss C*-condition/positivity of planar algebras in detail.
To be precise, we have made the following changes:
\begin{enumerate}
    \item The explicit formulas for tangle action of graph planar algebra vary across the literature. 
    In \cite{MR1865703}, \cite{MR2812459} and \cite{MW10}, the authors use weights assigned to local extrema of the strings in a planar tangle to define its action. In \cite{Jon19} and \cite{BCgpa23}, they define the tangle action in a combinatorial way.
    Our tangle action formula is generalized from the one in \cite{BCgpa23} to the setting of \cite{MW10}.
    This formula identifies the cycles in a graph with matrix units in planar algebras as in Corollary \ref{matrix units}, and thus has some computational advantage over the others. 
    
    \item The vector spaces that constitute the planar algebra in \cite{MW10} are over an arbitrary field. In particular, the field may not be algebraically closed. This prevents the use of the square root which appears in the aforementioned tangle action formula. All vector spaces in this note are over the complex field $\mathbb{C}$.

    \item The graphs in \cite{MW10} are bidirected, i.e. they are directed, and each edge has a reverse. This allows each edge to have a different weight than its reverse. Since subfactor planar algebras are spherical by definition, we only consider the case of undirected graphs, which is equivalent to bidirected graphs in which each edge and its reverse have the same weight.  

    \item Non-subfactor examples from \cite{MW10} such as Lie algebras, quantum groups, and TQFT are omitted.

    \item Positivity, or the C*-condition, of planar algebras is discussed in detail. In particular, bounds of degree and Perron-Frobenius dimension of the vertices in a graph are also discussed, as these bounds yield the well-definedness and C*-structure of graph planar algebras built from infinite graphs. The condition was proved by Burstein for the case $G=\begin{tikzpicture}
    \draw (-0.25,0) -- (0.25,0);
    \filldraw[fill=black] (0.25,0) circle (0.05);
    \filldraw[fill=white] (-0.25,0) circle (0.05);
    
\end{tikzpicture}$ \cite[Section 2]{MR2674118}. We take a different approach as his commutant trick does not work in general.

    \item \textit{Change-of-basis} automorphisms of a graph planar algebra are discussed. These are well-known to experts, but we prove this fact for the record.
\end{enumerate}

\paragraph{Acknowledgements} The author thanks Kevin Walker for helpful discussions and for permission to post this note on arXiv.  
The author also thanks Dietmar Bisch for suggestions that improved the exposition. 

\paragraph{AI Statement} ChatGPT 6 Astra was used to write TikZ code for Figures \ref{planar tangle example}-\ref{planar algebra composition}. ChatGPT 6.2 Astra was used in the revision of this manuscript. No mathematical content was generated by AI.

\section{C*-2-categories}
For a finite index $\rm{II}_1$ subfactor $N\subseteq M$, there are associated bimodules ${}_N L^2(M)_M$ and ${}_M L^2(M)_N$. These bimodules generate a $2$-category. A rather incorrect but intuitive definition of a $2$-category would be ``a collection of certain mathematical objects (1-morphisms) and maps (2-morphisms) between them, equipped with the tensor product (horizontal composition)." In this section, we discuss (evaluable strictly pivotal C*-)2-categories as they are equivalent to planar algebras of subfactors.

By a \textit{2-category}, we mean a strict bicategory, i.e. a bicategory whose associators and the left and right unitors are all identities. 
We refer the reader to \cite[Definition 2.1.3]{MR4261588} for the definition of \textit{bicategory}. We use $\Hom_{\mathcal{C}}(A\rightarrow B)$, or simply $\Hom(A\rightarrow B)$ to denote the hom $1$-category from an object $A$ to $B$ of a 2-category $\mathcal{C}$ and $\Hom_{\mathcal{C}}(X\Rightarrow Y)$, or simply $\Hom(X\Rightarrow Y)$, to denote the $2$-morphism space from a $1$-morphism $X$ to another $1$-morphism $Y$ of a common $1$-category $\Hom_{\mathcal{C}}(A\rightarrow B)$. In addition, we use $\otimes$ to denote the horizontal composition of $1$- and $2$-morphisms. To indicate a $1$-morphism $X$ is from a hom $1$-category $\Hom(A\rightarrow B)$, we use the notation ${}_A X_B$.

A \textit{strictly pivotal} 2-category is a 2-category together with a choice of a (anti-monoidal, contravariant) dual functor such that the double dual is precisely equal to the identity functor. 
A 2-category is said to be \textit{small} if the class of objects is a set and all the hom $1$-categories are small.
\textit{Throughout the note, we assume all the 2-categories are small.}

We adapt the definition of \cite{MR3687214} and \cite{MR3204665}.
\begin{defn}
    \begin{itemize}
        \item A 2-category $\mathcal{C}$ is said to be \textit{$\mathbb{C}$-linear} if all $2$-morphism space are $\mathbb{C}$-vector spaces and the horizontal and the vertical compositions are bilinear.
        \item A $\mathbb{C}$-linear 2-category is said to be \textit{finite dimensional} if all the $2$-morphism spaces are finite dimensional.
        \item A $\mathbb{C}$-linear 2-category $\mathcal{C}$ is called a \textit{$*$-2-category}, if there is an antilinear operation $*:\Hom(X\Rightarrow Y)\rightarrow \Hom(Y\Rightarrow X)$ for each pair of $1$-morphisms $X$ and $Y$ in the same hom $1$-category such that
        \begin{enumerate}
            \item $(x^*)^*=x$ for all $2$-morphisms $x$.
            \item $(xy)^*=y^*x^*$ for all $2$-morphisms $x$ and $y$ whenever the vertical composition makes sense. 
            \item $(x\otimes y)^*=x^*\otimes y^*$ for any $2$-morphisms whenever the horizontal composition makes sense.
        \end{enumerate}
        \item \cite{MR1444286} A $*$-2-category is called a \textit{C*-2-category} if all the $2$-morphism spaces are equipped with the norm $\|\cdot\|$ making them into Banach spaces, and the norm satisfies
        \begin{enumerate}
            \item (Submultiplicativity) $\|xy\|\le \|x\|\|y\|$ for all $2$-morphisms $x$ and $y$ whenever the vertical composition makes sense.
            \item (C*-identity) $\|x^*x\|=\|x\|^2$ for all $2$-morphisms $x$.
            \item For all $2$-morphisms $x\in \Hom(X\Rightarrow Y)$ there exists a $2$-morphism $y\in \Hom(X\Rightarrow X)$ such that 
            $x^*x=y^*y$, i.e. $x^*x$ is positive.
        \end{enumerate}
        \item A C*-2-category $\mathcal{C}$ is said to be \textit{strictly pivotal} if it is strictly pivotal as a 2-category with the choice of duals $(\overline{X},\ \ev_X:\overline{X}\otimes X\rightarrow \mathbbm{1},\ \coev_X:\mathbbm{1}\rightarrow X\otimes\overline{X})$ that satisfies 
        $$
        \ev_X^*=\coev_{\overline{X}}\ \ \ \text{ and }\ \ \ \coev_X^*=\ev_{\overline{X}}
        $$
        for all $1$-morphisms $X\in\mathcal{C}$, and for any $2$-morphism $x$ the identity
        $$
        \overline{(x^*)}=(\overline{x})^*
        $$
        holds.
    \end{itemize}
\end{defn}

A 2-category $\mathcal{C}$ is said to be \textit{evaluable} if $\End(1_A)=\mathbb{C}\id_{1_A}$ for every object $A\in \mathcal{C}$.\footnote{This is not a standard terminology in category theory, but have been used in planar algebra.}
\begin{prop}[{\cite[Lemma 3.2]{MR1444286},\cite[Proposition 2.2.8]{MR3204665}}]\label{findimprop}
    Let $\mathcal{C}$ be an evaluable strictly pivotal C*-2-category.\footnote{This theorem was originally proved for evaluable \textit{rigid} C*-tensor categories, which has direct generalization to evaluable rigid C*-2-categories.} Then for all $1$-morphism $X$ of $\mathcal{C}$ we have $\dim(\End(X))<\infty$.
\end{prop}
\begin{cor}\label{findimcor}
    Let $\mathcal{C}$ be an evaluable strictly pivotal C*-2-category. Then for every pair of objects $A,B\in\mathcal{C}$ for all $1$-morphism $X,Y\in\Hom(A\rightarrow B)$ we have $\dim(\Hom(Y\Rightarrow X))<\infty$.
\end{cor}
\begin{proof}
    Suppose $\dim(\Hom(Y\Rightarrow X))\ne 0$. Choose $a\in \Hom(Y\Rightarrow X)\setminus\{0\}$.
    Consider the maps of vector spaces $\psi_1:\Hom(Y\Rightarrow X)\rightarrow \End(\overline{X}\otimes Y)$ and $\psi_2:\End(\overline{X}\otimes Y)\rightarrow \Hom(Y\Rightarrow X)$.
    given by 
    \begin{align*}
        \psi_1(x)&=(\id_{\overline{X}}\otimes a^*)\ev_X^*\ev_X(\id_{\overline{X}}\otimes x),\\
        \psi_2(y)&=\id_X\otimes [(\ev_X(\id_{\overline{X}}\otimes aa^*)\ev_X^*)^{-1}\ev_X(\id_{\overline{X}}\otimes a)y][\coev_X\otimes \id_Y].
    \end{align*}
    Here, we omitted the associators and the unitors. Then $\psi_2\psi_1=\id_{\Hom(Y\Rightarrow X)}$. Thus, $\psi_1$ is an embedding of a vector space $\Hom(Y\Rightarrow X)$ into $\End(\overline{X}\otimes Y)$. By Proposition \ref{findimprop} 
    \[
    \dim(\Hom(Y\Rightarrow X))\le \dim(\End(\overline{X}\otimes Y))<\infty.\qedhere
    \]
\end{proof}

Let $\mathcal{C}$ be a strictly pivotal evaluable C*-2-category. The left trace $\Tr_{X}^L:\End(X)\rightarrow \mathbb{C}$ and the right trace $\Tr_X^R:\End(X)\rightarrow \mathbb{C}$ of a $1$-morphism $X\in \Hom(A\rightarrow B)$ are given by
\begin{align*}
    \Tr_X^L(x)\id_{1_B}&=\ev_X(\id_{\overline{X}}\otimes x)\ev_X^*,\\
    \Tr_X^R(x)\id_{1_A}&=\coev_X^*(x\otimes\id_{\overline{X}})\coev_X.
\end{align*}
A strictly pivotal evaluable $2$-category is said to be \textit{spherical} if for every 1-morphism $X\in\Hom(A\rightarrow B)$ and every $x\in\End(X)$ the identity $\Tr_X^L(x)=\Tr_X^R(x)$ holds.
\begin{prop}\label{nondegenerate trace}
    Let $\mathcal{C}$ be a strictly pivotal evaluable C*-2-category. Then the left and right traces are positive and faithful. i.e for every $1$-morphism $X\in\Hom(A\rightarrow B)$ and every $x\in\End(X)$, we have $\Tr_X^L(x^*x)\ge 0$ and $\Tr_X^L(x^*x)=0$ if and only if $x=0$, and similar conditions hold for the right trace.
\end{prop}
\begin{proof}
    We only prove the left-trace case. The proof for the right trace is similar. Note that 
    \begin{equation}
        \Tr_X^L(x^*x)\id_{1_B}=((\id_{\overline{X}}\otimes x)\ev_{X}^*)^*((\id_{\overline{X}}\otimes x)\ev_{X}^*)\ge0.\label{positivity of trace}
    \end{equation}
    This shows the positivity.
    By taking the norm on both sides of the identity in (\ref{positivity of trace}), we obtain
    \begin{align*}
        \left\|\Tr_X^L(x^*x)\right\|=\left\|((\id_{\overline{X}}\otimes x)\ev_{X}^*)^*((\id_{\overline{X}}\otimes x)\ev_{X}^*)\right\|=\left\|(\id_{\overline{X}}\otimes x)\ev_{X}^*\right\|^2=\left\|(\id_{\overline{X}}\otimes x)\coev_{\overline{X}}\right\|^2.
    \end{align*}
    Thus, $\Tr_X^L(x^*x)=0$ if and only if $(\id_{\overline{X}}\otimes x)\coev_{\overline{X}}=0$. The zigzag axiom implies that 
    $$
    \End(X)\ni x\ \ \mapsto \ \ (\id_{\overline{X}}\otimes x)\coev_{\overline{X}}\in \Hom(1_B\Rightarrow \overline{X}\otimes X)
    $$
    is a bijective correspondence. Thus, $(\id_{\overline{X}}\otimes x)\coev_{\overline{X}}=0$ if and only if $x=0$. This proves the faithfulness.
\end{proof}

A $1$-morphism $X$ of a $\mathbb{C}$-linear 2-category $\mathcal{C}$ is said to be \textit{simple} if $\End(X)=\mathbb{C}\id_X$.
\begin{lem}[Schur's lemma{\cite[Proposition 1.3.4]{MR3204665}}]\label{schur}
    Let $\mathcal{C}$ be a C*-2-category, and  $X,Y\in\Hom(A\rightarrow B)$ be simple $1$-morphisms. If $X$ and $Y$ are isomorphic, then $\dim\Hom(X\Rightarrow Y)=1$. Otherwise, $\Hom(X\Rightarrow Y)=0$.
\end{lem}

\begin{defn}
A C*-2-category $\mathcal{C}$ is called \emph{projection complete}
if, for every pair of objects $A,B$, every 1-morphism
$X\in\Hom_{\mathcal{C}}(A\to B)$, and every projection
$p\in\End_{\mathcal{C}}(X)$, there exist a 1-morphism
$Y\in\Hom_{\mathcal{C}}(A\to B)$ and a 2-morphism
$v\in\operatorname{Hom}_{\mathcal{C}}(Y\Rightarrow X)$ such that $v^*v=\operatorname{id}_Y$ and $vv^*=p$.
\end{defn}
\section{$G$-Planar Algebras}

\subsection{Graphs and Notations}
While the notion of graph is basic, we explicitly define it to clarify the setup.
\begin{defn}
    A \textit{graph} is a triple $G=(V^G,E^G,\phi)$ where $V^G$ and $E^G$ are sets called the \textit{vertex set} and the \textit{edge set}, respectively, and $\phi:E^G\rightarrow \{\{v,w\}:v,w\in V^G\}$ is a function called an \textit{incidence function} that maps each edge to an unordered pair of vertices. We do not require injectivity of $\phi$.
    We say an edge $e$ is \textit{incident} on vertices $v$ and $w$, or $v$ and $w$ are the \textit{endpoints} of $e$, if $\phi(e)=\{v,w\}$.
    For a pair $v,w\in V$ of vertices, which can possibly be identical, we write $v\stackrel{e}{\sim}_G w$ if an edge $e\in E^G$ is incident on $v$ and $w$. We omit the edge $e$ and write $v\sim_G w$ to only indicate existence of $e$. We will omit the graph $G$ and write $v\stackrel{e}{\sim} w$ or $v\sim w$ when there is no confusion.
    An edge $e\in E$ is called a \textit{loop} if $\phi(e)$ consists of a single vertex. 
\end{defn}
By a slight abuse of notation, we will omit the incidence function when we denote a graph $G=(V^G,E^G)$. Moreover, the letters $V$ and $E$ having a graph $G$ as their superscripts will always indicate the vertex set and the edge set of $G$, respectively. 

\begin{defn}
    Let $G$ be a graph. The \textit{degree} $\deg_G(v)$ (or simply, $\deg(v)$) of the vertex $v\in V^G$ in $G$ is defined by the number of edges in $G$ that are incident on $v$. A graph $G$ is said to be \textit{locally finite} if $\deg_G(v)<\infty$ for all vertices $v$ in $G$.
\end{defn}

\begin{defn}
    A \textit{path} in a graph is a finite alternating sequence $l=v_0e_1v_1e_2\cdots e_n v_n$ of vertices and edges that starts and ends with vertices and each edge $e_i$ is incident on the vertices $v_{i-1}$ and $v_{i}$ for $1\le i\le n$. The vertices $v_i$ and the edges $e_i$ are not necessarily distinct.    
    Given a path $l=v_0e_1\cdots v_n$, its source $s(l)$ and range $r(l)$ are defined by
    $$
    s(l)=v_0\ \ \ \text{ and }\ \ \ r(l)=v_n. 
    $$
    The \textit{length} of a path is the number of edges in it, counting multiplicity. Thus, a length-$0$ path is a vertex and a length-$1$ path is an edge with a choice of source and a range. 
    We call a path $l$ a \textit{cycle}, if $s(l)=r(l)$. Given a path $l=v_0e_1\cdots v_n$, the \textit{reverse path} of $l$ is denoted by $\overline{l}$ and defined by
    $$
    \overline{l}=v_n e_n v_{n-1} e_{n-1}\cdots e_2 v_1 e_1 v_0.
    $$
    Given two paths $l^1=v_0e_1v_1e_2\cdots e_nv_n$ and $l^2=w_0f_1w_1f_2\cdots f_mw_m$ with $v_n=r(l^1)=s(l^2)=w_0$ their \textit{concatenation} is denoted by $l^1l^2$ and is defined by
    $$
    l^1l^2=v_0e_1v_1e_2\cdots e_n v_n f_1w_1f_2\cdots f_mw_m.
    $$
\end{defn}

\begin{defn}
    A graph $G$ is said to be \textit{connected} if for all pairs $v,w$ of vertices of $G$, there exists a path $l$ in $G$ such that $s(l)=v$ and $r(l)=w$. A \textit{(connected) component} is a maximal subgraph that is connected.
\end{defn}

\subsection{Planar Algebras}
\begin{figure}[h]
\begin{align*}
    &
    T_2=\begin{tikzpicture}[x=0.6cm,y=0.6cm,line width=.65pt,
  line cap=round,line join=round,
  every node/.style={font=\small,inner sep=0pt,outer sep=0pt}, shift={(1.75,2.75)}]
  \coordinate (L) at (-2.1,-1.65); \def\rL{0.72}
  \coordinate (B) at (-0.65,-3.85); \def\rB{0.65}
  \coordinate (C) at (-1.75,-2.75); \def\rC{2.5}
  \coordinate (P1) at ($(C)+(132:\rC)$); \coordinate (v1) at (0.18,-0.35);
  \coordinate (P2) at ($(C)+(105:\rC)$); \coordinate (v2) at (0,-0.2);
  \coordinate (P3) at ($(C)+(75:\rC)$); \coordinate (v3) at (-0.06,-0.25);
  \coordinate (P4) at ($(C)+(42:\rC)$); \coordinate (v4) at (-0.33,-0.23);
  \coordinate (P5) at ($(C)+(14:\rC)$); \coordinate (v5) at (-0.34,-0.15);
  \coordinate (P6) at ($(C)+(302:\rC)$); \coordinate (v6) at (0.07,-0.22);

  \draw[very thick] (L) circle[radius=\rL];
  \draw[very thick] (B) circle[radius=\rB];
  
  \draw (P1)
    .. controls ($(P1)+(v1)$) and (-2.98,-1.02) .. ($(L)+(150:\rL)$);
  \draw (P2)
    .. controls ($(P2)+(v2)$) and (-2.34,-0.72) .. ($(L)+(100:\rL)$);
  \draw (P3)
    .. controls ($(P3)+(v3)$) and (-1.26,-1.02) .. ($(L)+(30:\rL)$);
  \draw (P4)
    .. controls ($(P4)+(v4)$) and (-0.92,-1.65) .. ($(L)+(0:\rL)$);
  \draw (P5)
    .. controls ($(P5)+(v5)$) and (-0.84,-2.38) .. ($(L)+(315:\rL)$);
  \draw ($(B)+(280:\rB)$)
    .. controls (-0.53,-4.61) and ($(P6)-(v6)$) .. (P6);
  \draw ($(L)+(188:\rL)$)
    .. controls (-3.95,-1.89) and (-3.53,-3.51) .. ($(L)+(275:\rL)$);
  \draw ($(L)+(285:\rL)$)
    .. controls (-1.75,-2.85) and (-1.2,-3.06) .. ($(B)+(130:\rB)$);

  \node at (-4.48,-3.18) {$\star$};
  \node at (-3.04,-2.05) {$\star$};
  \node at (-1.55,-4.06) {$\star$};
  \draw[very thick] (C) circle[radius=\rC]; 
\end{tikzpicture},\\
    &\begin{tikzpicture}[x=0.6cm,y=0.6cm,line width=.65pt,
  line cap=round,line join=round,
  every node/.style={font=\small,inner sep=0pt,outer sep=0pt}]
  \coordinate (O) at (0,0); \def\rO{6.2}
  \coordinate (A) at (-2.45,2.55); \def\rA{0.78}
  \coordinate (T) at (1.2,4.2); \def\rT{0.67}
  \coordinate (R) at (3,1.55); \def\rR{0.92}
  \coordinate (M) at (-2.4,0.7); \def\rM{0.46}
  \coordinate (L) at (-2.1,-1.65); \def\rL{0.72}
  \coordinate (B) at (-0.65,-3.85); \def\rB{0.65}
  \coordinate (I) at (5.1,0.1); \def\rI{0.35}
  \coordinate (F) at (3.55,-2.35); \def\rF{1.55}
  \coordinate (S) at (3.5,-2.35); \def\rS{0.58}
  \coordinate (C) at (-1.75,-2.75); \def\rC{2.5}
  \coordinate (P1) at ($(C)+(132:\rC)$); \coordinate (v1) at (0.18,-0.35);
  \coordinate (P2) at ($(C)+(105:\rC)$); \coordinate (v2) at (0,-0.2);
  \coordinate (P3) at ($(C)+(75:\rC)$); \coordinate (v3) at (-0.06,-0.25);
  \coordinate (P4) at ($(C)+(42:\rC)$); \coordinate (v4) at (-0.33,-0.23);
  \coordinate (P5) at ($(C)+(14:\rC)$); \coordinate (v5) at (-0.34,-0.15);
  \coordinate (P6) at ($(C)+(302:\rC)$); \coordinate (v6) at (0.07,-0.22);
  \draw[very thick] (O) circle[radius=\rO];
  \draw[very thick] (A) circle[radius=\rA];
  \draw[very thick] (T) circle[radius=\rT];
  \draw[very thick] (R) circle[radius=\rR];
  \draw[very thick] (M) circle[radius=\rM];
  \draw (I) circle[radius=\rI];
  \draw (F) circle[radius=\rF];
  \draw[very thick] (S) circle[radius=\rS];

  
  \draw ($(O)+(124:\rO)$)
    .. controls (-3.27,4.6) and (-2.99,3.68) .. ($(A)+(118:\rA)$);
  \draw ($(O)+(77:\rO)$)
    .. controls (1.4,5.63) and (1.34,5.2) .. ($(T)+(80:\rT)$);
  \draw ($(R)+(43:\rR)$)
    .. controls (4.2,2.55) and (4.9,2.88) .. ($(O)+(29:\rO)$);
  \draw ($(R)+(350:\rR)$)
    .. controls (4.45,1.36) and (5.42,1.4) .. ($(O)+(15:\rO)$);
  \draw ($(A)+(80:\rA)$)
    .. controls (-1.8,3.95) and (1.2,3.3) .. ($(R)+(115:\rR)$);
  \draw ($(A)+(35:\rA)$)
    .. controls (-0.6,3.08) and (1,2.65) .. ($(R)+(150:\rR)$);
  \draw ($(A)+(0:\rA)$)
    .. controls (-0.5,2.27) and (1,1.75) .. ($(R)+(185:\rR)$);
  \draw ($(A)+(270:\rA)$)
    .. controls (-2.45,1.53) and (-2.4,1.4) .. ($(M)+(90:\rM)$);
  \draw ($(M)+(45:\rM)$)
    .. controls (-1.15,1.35) and (-1.15,0.05) .. ($(M)+(315:\rM)$);
  \draw ($(A)+(225:\rA)$)
    .. controls (-3.65,1.2) and ($(P1)-(v1)$) .. (P1);
  \draw ($(M)+(270:\rM)$)
    .. controls (-2.4,0.03) and ($(P2)-(v2)$) .. (P2);
  \draw ($(A)+(342:\rA)$)
    .. controls (-0.65,1.75) and ($(P3)-(v3)$) .. (P3);
  \draw ($(R)+(218:\rR)$)
    .. controls (1.65,0.15) and ($(P4)-(v4)$) .. (P4);
  \draw ($(R)+(278:\rR)$)
    .. controls (2.7,-0.82) and ($(P5)-(v5)$) .. (P5);
  \draw (P6)
    .. controls ($(P6)+(v6)$) and (0.18,-5.87) .. ($(O)+(274:\rO)$);
  \draw ($(S)+(120:\rS)$)
    .. controls (2.55,-0.56) and (5.1,-0.7) .. ($(S)+(15:\rS)$);
  \draw ($(S)+(90:\rS)$)
    .. controls (3.38,-1.02) and (4.18,-1.12) .. ($(S)+(57:\rS)$);
  \draw ($(S)+(235:\rS)$)
    .. controls (2.86,-4.11) and (4.87,-3.78) .. ($(S)+(335:\rS)$);

  \node at (-6,5.5) {\normalsize $T_1=$};
  \node at (-6.55,-0.45) {$\star$};
  \node at (2.05,3.69) {$\star$};
  \node at (-3.43,2.6) {$\star$};
  \node at (2.12,2.35) {$\star$};
  \node at (-2.98,1.15) {$\star$};
  \node at (2.71,-2.16) {$\star$};
  \node at (-4.48,-3.18) {$\star$};
  \node at (C) {$D$};
  \draw[very thick] (C) circle[radius=\rC]; 
\end{tikzpicture}\ ,\ \ \     \begin{tikzpicture}[x=0.6cm,y=0.6cm,line width=.65pt,
  line cap=round,line join=round,
  every node/.style={font=\small,inner sep=0pt,outer sep=0pt}]
  \coordinate (O) at (0,0); \def\rO{6.2}
  \coordinate (A) at (-2.45,2.55); \def\rA{0.78}
  \coordinate (T) at (1.2,4.2); \def\rT{0.67}
  \coordinate (R) at (3,1.55); \def\rR{0.92}
  \coordinate (M) at (-2.4,0.7); \def\rM{0.46}
  \coordinate (L) at (-2.1,-1.65); \def\rL{0.72}
  \coordinate (B) at (-0.65,-3.85); \def\rB{0.65}
  \coordinate (I) at (5.1,0.1); \def\rI{0.35}
  \coordinate (F) at (3.55,-2.35); \def\rF{1.55}
  \coordinate (S) at (3.5,-2.35); \def\rS{0.58}
  \coordinate (C) at (-1.75,-2.75); \def\rC{2.5}
  \coordinate (P1) at ($(C)+(132:\rC)$); \coordinate (v1) at (0.18,-0.35);
  \coordinate (P2) at ($(C)+(105:\rC)$); \coordinate (v2) at (0,-0.2);
  \coordinate (P3) at ($(C)+(75:\rC)$); \coordinate (v3) at (-0.06,-0.25);
  \coordinate (P4) at ($(C)+(42:\rC)$); \coordinate (v4) at (-0.33,-0.23);
  \coordinate (P5) at ($(C)+(14:\rC)$); \coordinate (v5) at (-0.34,-0.15);
  \coordinate (P6) at ($(C)+(302:\rC)$); \coordinate (v6) at (0.07,-0.22);
  \draw[very thick] (O) circle[radius=\rO];
  \draw[very thick] (A) circle[radius=\rA];
  \draw[very thick] (T) circle[radius=\rT];
  \draw[very thick] (R) circle[radius=\rR];
  \draw[very thick] (M) circle[radius=\rM];
  \draw (I) circle[radius=\rI];
  \draw (F) circle[radius=\rF];
  \draw[very thick] (S) circle[radius=\rS];

  
  \draw ($(O)+(124:\rO)$)
    .. controls (-3.27,4.6) and (-2.99,3.68) .. ($(A)+(118:\rA)$);
  \draw ($(O)+(77:\rO)$)
    .. controls (1.4,5.63) and (1.34,5.2) .. ($(T)+(80:\rT)$);
  \draw ($(R)+(43:\rR)$)
    .. controls (4.2,2.55) and (4.9,2.88) .. ($(O)+(29:\rO)$);
  \draw ($(R)+(350:\rR)$)
    .. controls (4.45,1.36) and (5.42,1.4) .. ($(O)+(15:\rO)$);
  \draw ($(A)+(80:\rA)$)
    .. controls (-1.8,3.95) and (1.2,3.3) .. ($(R)+(115:\rR)$);
  \draw ($(A)+(35:\rA)$)
    .. controls (-0.6,3.08) and (1,2.65) .. ($(R)+(150:\rR)$);
  \draw ($(A)+(0:\rA)$)
    .. controls (-0.5,2.27) and (1,1.75) .. ($(R)+(185:\rR)$);
  \draw ($(A)+(270:\rA)$)
    .. controls (-2.45,1.53) and (-2.4,1.4) .. ($(M)+(90:\rM)$);
  \draw ($(M)+(45:\rM)$)
    .. controls (-1.15,1.35) and (-1.15,0.05) .. ($(M)+(315:\rM)$);
  \draw ($(A)+(225:\rA)$)
    .. controls (-3.65,1.2) and ($(P1)-(v1)$) .. (P1);
  \draw ($(M)+(270:\rM)$)
    .. controls (-2.4,0.03) and ($(P2)-(v2)$) .. (P2);
  \draw ($(A)+(342:\rA)$)
    .. controls (-0.65,1.75) and ($(P3)-(v3)$) .. (P3);
  \draw ($(R)+(218:\rR)$)
    .. controls (1.65,0.15) and ($(P4)-(v4)$) .. (P4);
  \draw ($(R)+(278:\rR)$)
    .. controls (2.7,-0.82) and ($(P5)-(v5)$) .. (P5);
  \draw (P6)
    .. controls ($(P6)+(v6)$) and (0.18,-5.87) .. ($(O)+(274:\rO)$);
  \draw ($(S)+(120:\rS)$)
    .. controls (2.55,-0.56) and (5.1,-0.7) .. ($(S)+(15:\rS)$);
  \draw ($(S)+(90:\rS)$)
    .. controls (3.38,-1.02) and (4.18,-1.12) .. ($(S)+(57:\rS)$);
  \draw ($(S)+(235:\rS)$)
    .. controls (2.86,-4.11) and (4.87,-3.78) .. ($(S)+(335:\rS)$);

  \node at (-5.05,5.5) {\normalsize $T_1\circ_D T_2=$};
  \node at (-6.55,-0.45) {$\star$};
  \node at (2.05,3.69) {$\star$};
  \node at (-3.43,2.6) {$\star$};
  \node at (2.12,2.35) {$\star$};
  \node at (-2.98,1.15) {$\star$};
  \node at (2.71,-2.16) {$\star$};
  \draw[very thick] (L) circle[radius=\rL];
  \draw[very thick] (B) circle[radius=\rB];


  \draw (P1)
    .. controls ($(P1)+(v1)$) and (-2.98,-1.02) .. ($(L)+(150:\rL)$);
  \draw (P2)
    .. controls ($(P2)+(v2)$) and (-2.34,-0.72) .. ($(L)+(100:\rL)$);
  \draw (P3)
    .. controls ($(P3)+(v3)$) and (-1.26,-1.02) .. ($(L)+(30:\rL)$);
  \draw (P4)
    .. controls ($(P4)+(v4)$) and (-0.92,-1.65) .. ($(L)+(0:\rL)$);
  \draw (P5)
    .. controls ($(P5)+(v5)$) and (-0.84,-2.38) .. ($(L)+(315:\rL)$);
  \draw ($(B)+(280:\rB)$)
    .. controls (-0.53,-4.61) and ($(P6)-(v6)$) .. (P6);
  \draw ($(L)+(188:\rL)$)
    .. controls (-3.95,-1.89) and (-3.53,-3.51) .. ($(L)+(275:\rL)$);
  \draw ($(L)+(285:\rL)$)
    .. controls (-1.75,-2.85) and (-1.2,-3.06) .. ($(B)+(130:\rB)$);

  \node at (-3.04,-2.05) {$\star$};
  \node at (-1.55,-4.06) {$\star$};
  \draw[very thick, dashed] (C) circle[radius=\rC]; 
\end{tikzpicture}
\end{align*}
\caption{An example of composition of planar tangles (Circles with thick boundary are disks, and thin curves are strings. In particular, thin closed curves are loops.)\label{planar tangle example}}
\end{figure}
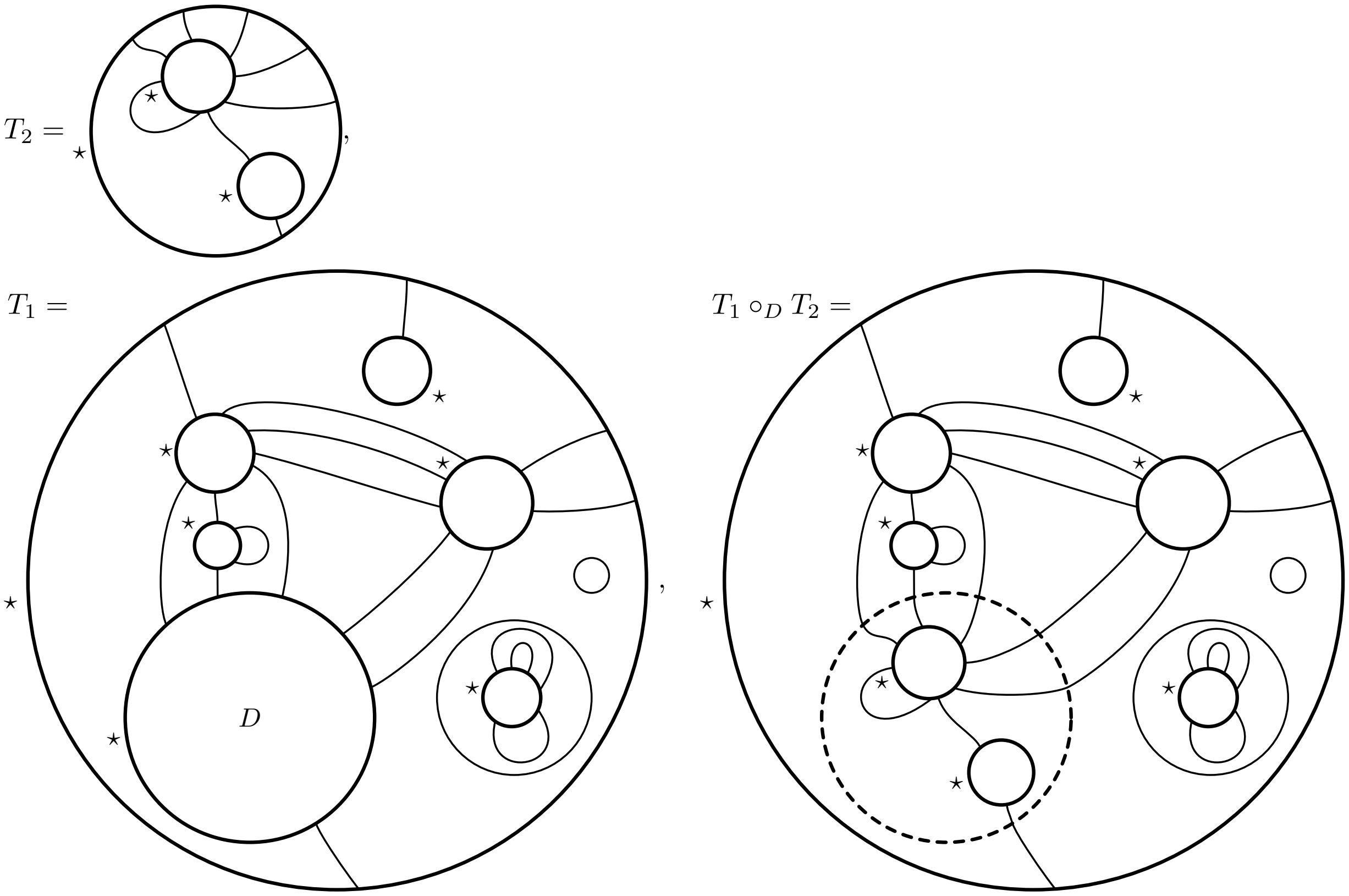

\begin{defn}\label{planar tangle}
    A \textit{planar tangle} $T$ consists of the following data:
    \begin{enumerate}
        \item A smooth (closed) disk $D_T$ in $\mathbb{R}^2$ called an \textit{output disk} of $T$,
        \item A finite collection $\mathfrak{D}_T$ of disjoint smooth (closed) disks $D_i$ in the interior of $D_T$ called the \textit{input disks},
        \item A finite collection $\mathfrak{S}_T$ of disjoint smooth curves in $D_T\setminus \bigcup_{D_i\in\mathfrak{D}_T}\text{int}(D_i)$ called the \textit{strings} such that 
        \begin{enumerate}
            \item the strings meet with $\partial D_T\cup\bigcup_{D_i\in\mathfrak{D}_T}\partial D_i$ transversally, and
            \item the boundary points of the strings (if they have any) lie in $\partial D_T\cup\bigcup_{D_i\in\mathfrak{D}_T}\partial D_i$,
        \end{enumerate} 
        \item A choice of a component of $\partial D\setminus\bigcup\mathfrak{S}_T$ for each disk $D\in\mathfrak{D}_T\cup\{D_T\}$ called the \textit{marked interval} of $D$, which is marked by the symbol $\star$.
    \end{enumerate}
    (See Figure \ref{planar tangle example} for an example.)
    \begin{itemize}
        \item A \textit{loop} in a planar tangle $T$ is a string that is a simple closed curve.
        \item A \textit{region} of a planar tangle $T$ is a connected component of 
        $\text{int}(D_T)\setminus \left(\bigcup\mathfrak{D}_T \cup\bigcup\mathfrak{S}_T\right)$. The set of regions of $T$ will be denoted as $\mathfrak{R}_T$.
        \item The points where the strings intersect with a disk $D\in\mathfrak{D}_T\cup\{D_T\}$ are called the \textit{marked points} of the disk $D$. The marked points of all $D\in\mathfrak{D}_T\cup\{D_T\}$ are called the marked points of $T$.
        \item For a $D\in\mathfrak{D}_T\cup\{D_T\}$ a connected component of the complement of marked points of $D$ in $\partial D$ is called an \textit{interval} of $D$. Note that if $D$ does not have a marked point, then the entire $\partial D$ is an interval.
    \end{itemize}
\end{defn}

\begin{defn}\label{defn_composition}
    Let $T_1$ and $T_2$ be two planar tangles such that $D_{T_2}=D\in\mathfrak{D}_{T_1}$ and the marked points and marked intervals of $D_{T_2}$ and $D$ coincide. We define the \textit{composition} $T_1\circ_D T_2$ of $T_1$ and $T_2$ at the disk $D$ as follows:
    \begin{enumerate}
        \item $D_{T_1\circ_D T_2}=D_{T_1}$,
        \item $\mathfrak{D}_{T_1\circ_D T_2}=(\mathfrak{D}_{T_1}\setminus\{D\})\cup\mathfrak{D}_{T_2}$,
        \item $\mathfrak{S}_{T_1\circ_D T_2}$ is obtained as follows:
        \begin{enumerate}[1)]
            \item Take the union $\mathfrak{S}_{T_1}\cup\mathfrak{S}_{T_2}$.
            \item If there are strings in $\mathfrak{S}_{T_1}$ and $\mathfrak{S}_{T_2}$ that meet at the common marked points of $D$, then replace those strings by their concatenation.
            \item Smoothen the concatenated curves in $D_{T_1\circ_D T_2}\setminus\bigcup_{D_i\in \mathfrak{D}_{T_1\circ_D T_2}}\text{int}(D_i)$ via an isotopy of $D_{T_1\circ_{D}T_2}$ that fixes $\partial D_{T_1\circ_D T_2}\cup\bigcup\mathfrak{D}_{T_1\circ_D T_2}$.
        \end{enumerate}
        \item The marked interval of the disk $D'\in \mathfrak{D}_{T_1\circ_D T_2}\cup\{D_{T_1\circ_D T_2}\}$ is that of $D'$ from $T_1$ or $T_2$.
    \end{enumerate}
    (See Figure \ref{planar tangle example} for an example.) If the disk $D$ at which we compose $T_1$ and $T_2$ are clear from the context, we omit the subscript $D$ and write $T_1\circ T_2$.
\end{defn}

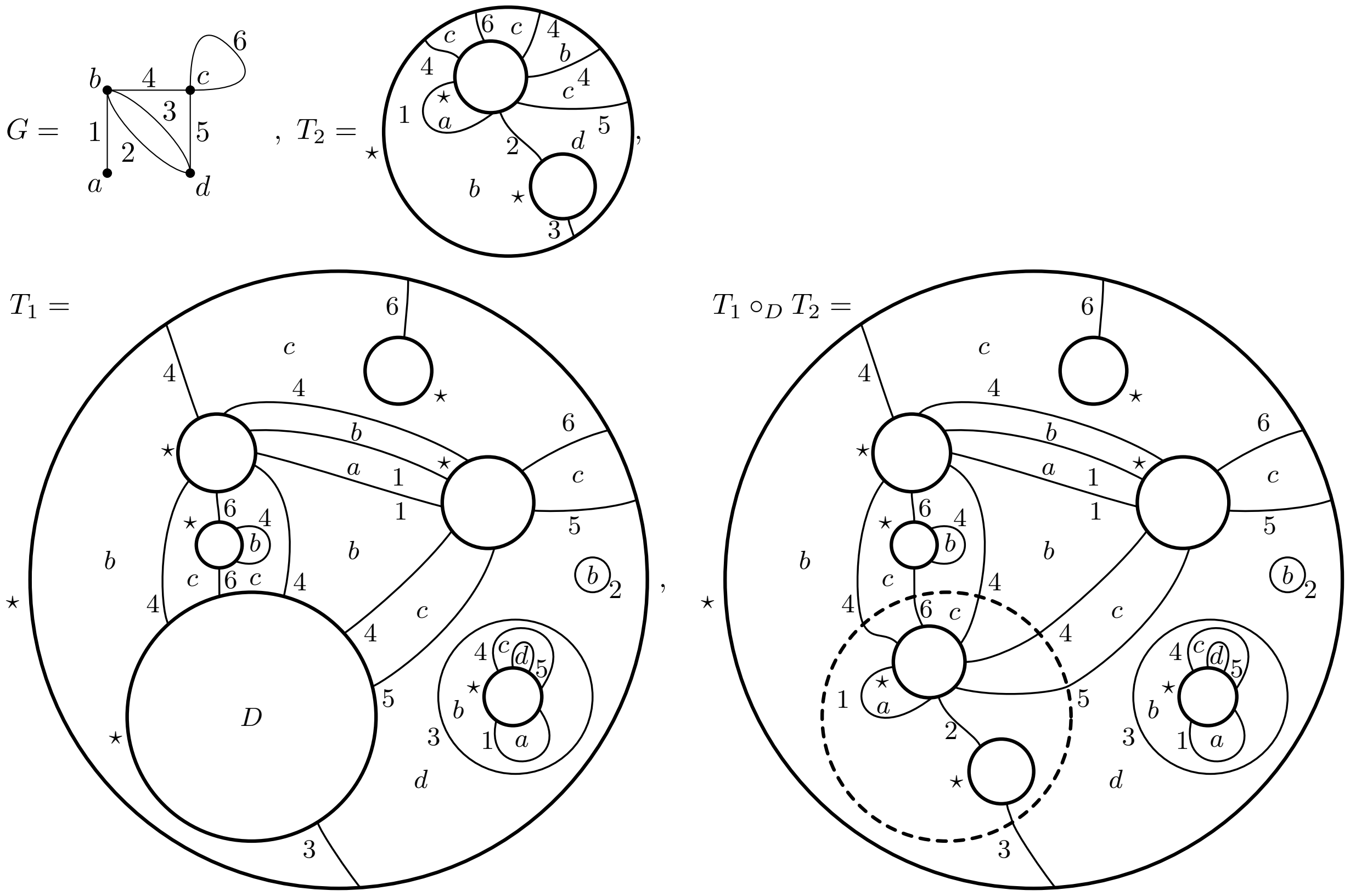
\begin{figure}[H]
\begin{align*}
    &
    G=\ \begin{tikzpicture}
    \draw (0.5,0.5) -- (-0.5,0.5);
    \draw (-0.5,0.5) -- (-0.5,-0.5);
    \draw (0.5,0.5) -- (0.5,-0.5);
    \draw (-0.5,0.5) ..controls (-.2,0.5) and (0.5,-0.2) .. (0.5,-0.5);
    \draw (-0.5,0.5) ..controls (-.5,0.2) and (0.2,-0.5) .. (0.5,-0.5);
    \draw (0.5,0.5) ..controls (0.5,0.7) and (.5,1.5) .. (1,1)
    ..controls (1.5,0.5) and (0.7,0.5) .. (0.5,0.5);
    \filldraw[fill=black] (0.5,0.5) circle (0.05);
    \filldraw[fill=black] (-0.5,0.5) circle (0.05);
    \filldraw[fill=black] (-0.5,-0.5) circle (0.05);
    \filldraw[fill=black] (0.5,-0.5) circle (0.05);

    \node at (-0.65,0) {$1$};
    \node at (-0.25,-0.25) {$2$};
    \node at (0.25,0.25) {$3$};
    \node at (0,0.65) {$4$};
    \node at (0.65,0) {$5$};
    \node at (1.1,1.1) {$6$};
    
    \node at (-0.65,-0.65) {$a$};
    \node at (-0.65,0.65) {$b$};
    \node at (0.65,0.65) {$c$};
    \node at (0.65,-0.65) {$d$};
\end{tikzpicture},\ T_2=\begin{tikzpicture}[x=0.6cm,y=0.6cm,line width=.65pt,
  line cap=round,line join=round,
  every node/.style={font=\small,inner sep=0pt,outer sep=0pt}, shift={(1.75,2.75)}]
  \coordinate (L) at (-2.1,-1.65); \def\rL{0.72}
  \coordinate (B) at (-0.65,-3.85); \def\rB{0.65}
  \coordinate (C) at (-1.75,-2.75); \def\rC{2.5}
  \coordinate (P1) at ($(C)+(132:\rC)$); \coordinate (v1) at (0.18,-0.35);
  \coordinate (P2) at ($(C)+(105:\rC)$); \coordinate (v2) at (0,-0.2);
  \coordinate (P3) at ($(C)+(75:\rC)$); \coordinate (v3) at (-0.06,-0.25);
  \coordinate (P4) at ($(C)+(42:\rC)$); \coordinate (v4) at (-0.33,-0.23);
  \coordinate (P5) at ($(C)+(14:\rC)$); \coordinate (v5) at (-0.34,-0.15);
  \coordinate (P6) at ($(C)+(302:\rC)$); \coordinate (v6) at (0.07,-0.22);

  \draw[very thick] (L) circle[radius=\rL];
  \draw[very thick] (B) circle[radius=\rB];
  
  \draw (P1)
    .. controls ($(P1)+(v1)$) and (-2.98,-1.02) .. ($(L)+(150:\rL)$);
  \draw (P2)
    .. controls ($(P2)+(v2)$) and (-2.34,-0.72) .. ($(L)+(100:\rL)$);
  \draw (P3)
    .. controls ($(P3)+(v3)$) and (-1.26,-1.02) .. ($(L)+(30:\rL)$);
  \draw (P4)
    .. controls ($(P4)+(v4)$) and (-0.92,-1.65) .. ($(L)+(0:\rL)$);
  \draw (P5)
    .. controls ($(P5)+(v5)$) and (-0.84,-2.38) .. ($(L)+(315:\rL)$);
  \draw ($(B)+(280:\rB)$)
    .. controls (-0.53,-4.61) and ($(P6)-(v6)$) .. (P6);
  \draw ($(L)+(188:\rL)$)
    .. controls (-3.95,-1.89) and (-3.53,-3.51) .. ($(L)+(275:\rL)$);
  \draw ($(L)+(285:\rL)$)
    .. controls (-1.75,-2.85) and (-1.2,-3.06) .. ($(B)+(130:\rB)$);

  \node at (-3.38,-1.43) {$4$};
  \node at (-2.93,-0.84) {$c$};
  \node at (-2.16,-0.58) {$6$};
  \node at (-1.59,-0.68) {$c$};
  \node at (-0.84,-0.69) {$4$};
  \node at (-0.61,-1.16) {$b$};
  \node at (-0.23,-1.65) {$4$};
  \node at (-0.55,-1.97) {$c$};
  \node at (0.18,-2.61) {$5$};
  \node at (-0.35,-2.91) {$d$};
  \node at (-3.83,-2.4) {$1$};
  \node at (-3.02,-2.57) {$a$};
  \node at (-3.04,-2.05) {$\star$};
  \node at (-1.66,-3.03) {$2$};
  \node at (-2.43,-3.88) {$b$};
  \node at (-1.55,-4.06) {$\star$};
  \node at (-0.82,-4.72) {$3$};
  \node at (-4.48,-3.18) {$\star$};
  \draw[very thick] (C) circle[radius=\rC]; 
\end{tikzpicture},\\
    &\begin{tikzpicture}[x=0.6cm,y=0.6cm,line width=.65pt,
  line cap=round,line join=round,
  every node/.style={font=\small,inner sep=0pt,outer sep=0pt}]
  \coordinate (O) at (0,0); \def\rO{6.2}
  \coordinate (A) at (-2.45,2.55); \def\rA{0.78}
  \coordinate (T) at (1.2,4.2); \def\rT{0.67}
  \coordinate (R) at (3,1.55); \def\rR{0.92}
  \coordinate (M) at (-2.4,0.7); \def\rM{0.46}
  \coordinate (L) at (-2.1,-1.65); \def\rL{0.72}
  \coordinate (B) at (-0.65,-3.85); \def\rB{0.65}
  \coordinate (I) at (5.1,0.1); \def\rI{0.35}
  \coordinate (F) at (3.55,-2.35); \def\rF{1.55}
  \coordinate (S) at (3.5,-2.35); \def\rS{0.58}
  \coordinate (C) at (-1.75,-2.75); \def\rC{2.5}
  \coordinate (P1) at ($(C)+(132:\rC)$); \coordinate (v1) at (0.18,-0.35);
  \coordinate (P2) at ($(C)+(105:\rC)$); \coordinate (v2) at (0,-0.2);
  \coordinate (P3) at ($(C)+(75:\rC)$); \coordinate (v3) at (-0.06,-0.25);
  \coordinate (P4) at ($(C)+(42:\rC)$); \coordinate (v4) at (-0.33,-0.23);
  \coordinate (P5) at ($(C)+(14:\rC)$); \coordinate (v5) at (-0.34,-0.15);
  \coordinate (P6) at ($(C)+(302:\rC)$); \coordinate (v6) at (0.07,-0.22);
  \draw[very thick] (O) circle[radius=\rO];
  \draw[very thick] (A) circle[radius=\rA];
  \draw[very thick] (T) circle[radius=\rT];
  \draw[very thick] (R) circle[radius=\rR];
  \draw[very thick] (M) circle[radius=\rM];
  \draw (I) circle[radius=\rI];
  \draw (F) circle[radius=\rF];
  \draw[very thick] (S) circle[radius=\rS];

  
  \draw ($(O)+(124:\rO)$)
    .. controls (-3.27,4.6) and (-2.99,3.68) .. ($(A)+(118:\rA)$);
  \draw ($(O)+(77:\rO)$)
    .. controls (1.4,5.63) and (1.34,5.2) .. ($(T)+(80:\rT)$);
  \draw ($(R)+(43:\rR)$)
    .. controls (4.2,2.55) and (4.9,2.88) .. ($(O)+(29:\rO)$);
  \draw ($(R)+(350:\rR)$)
    .. controls (4.45,1.36) and (5.42,1.4) .. ($(O)+(15:\rO)$);
  \draw ($(A)+(80:\rA)$)
    .. controls (-1.8,3.95) and (1.2,3.3) .. ($(R)+(115:\rR)$);
  \draw ($(A)+(35:\rA)$)
    .. controls (-0.6,3.08) and (1,2.65) .. ($(R)+(150:\rR)$);
  \draw ($(A)+(0:\rA)$)
    .. controls (-0.5,2.27) and (1,1.75) .. ($(R)+(185:\rR)$);
  \draw ($(A)+(270:\rA)$)
    .. controls (-2.45,1.53) and (-2.4,1.4) .. ($(M)+(90:\rM)$);
  \draw ($(M)+(45:\rM)$)
    .. controls (-1.15,1.35) and (-1.15,0.05) .. ($(M)+(315:\rM)$);
  \draw ($(A)+(225:\rA)$)
    .. controls (-3.65,1.2) and ($(P1)-(v1)$) .. (P1);
  \draw ($(M)+(270:\rM)$)
    .. controls (-2.4,0.03) and ($(P2)-(v2)$) .. (P2);
  \draw ($(A)+(342:\rA)$)
    .. controls (-0.65,1.75) and ($(P3)-(v3)$) .. (P3);
  \draw ($(R)+(218:\rR)$)
    .. controls (1.65,0.15) and ($(P4)-(v4)$) .. (P4);
  \draw ($(R)+(278:\rR)$)
    .. controls (2.7,-0.82) and ($(P5)-(v5)$) .. (P5);
  \draw (P6)
    .. controls ($(P6)+(v6)$) and (0.18,-5.87) .. ($(O)+(274:\rO)$);
  \draw ($(S)+(120:\rS)$)
    .. controls (2.55,-0.56) and (5.1,-0.7) .. ($(S)+(15:\rS)$);
  \draw ($(S)+(90:\rS)$)
    .. controls (3.38,-1.02) and (4.18,-1.12) .. ($(S)+(57:\rS)$);
  \draw ($(S)+(235:\rS)$)
    .. controls (2.86,-4.11) and (4.87,-3.78) .. ($(S)+(335:\rS)$);

  \node at (-6,5.5) {\normalsize $T_1=$};
  \node at (-6.55,-0.45) {$\star$};
  \node at (-4.6,0.4) {$b$};
  \node at (-1,4.65) {$c$};
  \node at (-3.4,4.16) {$4$};
  \node at (1.08,5.5) {$6$};
  \node at (2.05,3.69) {$\star$};
  \node at (-3.43,2.6) {$\star$};
  \node at (-0.8,3.86) {$4$};
  \node at (0.35,2.98) {$b$};
  \node at (0.3,2.23) {$a$};
  \node at (1.2,2.06) {$1$};
  \node at (1.25,1.38) {$1$};
  \node at (2.12,2.35) {$\star$};
  \node at (4.62,3.17) {$6$};
  \node at (4.8,2.07) {$c$};
  \node at (4.74,1.09) {$5$};
  \node at (5.1,0.1) {$b$};
  \node at (5.56,-0.2) {$2$};
  \node at (-2.18,1.45) {$6$};
  \node at (-2.98,1.15) {$\star$};
  \node at (-1.68,0.75) {$b$};
  \node at (-1.48,1.25) {$4$};
  \node at (-3.73,-0.48) {$4$};
  \node at (-2.94,-0.01) {$c$};
  \node at (-2.17,0) {$6$};
  \node at (-1.68,0.015) {$c$};
  \node at (-0.78,-0.04) {$4$};
  \node at (0.3,0.6) {$b$};
  \node at (0.64,-1.07) {$4$};
  \node at (1.67,-0.65) {$c$};
  \node at (1,-2.38) {$5$};
  \node at (-0.59,-5.41) {$3$};
  \node at (1.65,-4) {$d$};
  \node at (1.91,-3.15) {$3$};
  \node at (2.4,-2.6) {$b$};
  \node at (2.71,-2.16) {$\star$};
  \node at (2.85,-1.44) {$4$};
  \node at (3.31,-1.35) {$c$};
  \node at (3.67,-1.51) {$d$};
  \node at (4.08,-1.78) {$5$};
  \node at (2.99,-3.23) {$1$};
  \node at (3.68,-3.24) {$a$};
  \node at (-4.48,-3.18) {$\star$};
  \node at (C) {$D$};
  \draw[very thick] (C) circle[radius=\rC]; 
\end{tikzpicture}\ ,\ \ \     \begin{tikzpicture}[x=0.6cm,y=0.6cm,line width=.65pt,
  line cap=round,line join=round,
  every node/.style={font=\small,inner sep=0pt,outer sep=0pt}]
  \coordinate (O) at (0,0); \def\rO{6.2}
  \coordinate (A) at (-2.45,2.55); \def\rA{0.78}
  \coordinate (T) at (1.2,4.2); \def\rT{0.67}
  \coordinate (R) at (3,1.55); \def\rR{0.92}
  \coordinate (M) at (-2.4,0.7); \def\rM{0.46}
  \coordinate (L) at (-2.1,-1.65); \def\rL{0.72}
  \coordinate (B) at (-0.65,-3.85); \def\rB{0.65}
  \coordinate (I) at (5.1,0.1); \def\rI{0.35}
  \coordinate (F) at (3.55,-2.35); \def\rF{1.55}
  \coordinate (S) at (3.5,-2.35); \def\rS{0.58}
  \coordinate (C) at (-1.75,-2.75); \def\rC{2.5}
  \coordinate (P1) at ($(C)+(132:\rC)$); \coordinate (v1) at (0.18,-0.35);
  \coordinate (P2) at ($(C)+(105:\rC)$); \coordinate (v2) at (0,-0.2);
  \coordinate (P3) at ($(C)+(75:\rC)$); \coordinate (v3) at (-0.06,-0.25);
  \coordinate (P4) at ($(C)+(42:\rC)$); \coordinate (v4) at (-0.33,-0.23);
  \coordinate (P5) at ($(C)+(14:\rC)$); \coordinate (v5) at (-0.34,-0.15);
  \coordinate (P6) at ($(C)+(302:\rC)$); \coordinate (v6) at (0.07,-0.22);
  \draw[very thick] (O) circle[radius=\rO];
  \draw[very thick] (A) circle[radius=\rA];
  \draw[very thick] (T) circle[radius=\rT];
  \draw[very thick] (R) circle[radius=\rR];
  \draw[very thick] (M) circle[radius=\rM];
  \draw (I) circle[radius=\rI];
  \draw (F) circle[radius=\rF];
  \draw[very thick] (S) circle[radius=\rS];

  
  \draw ($(O)+(124:\rO)$)
    .. controls (-3.27,4.6) and (-2.99,3.68) .. ($(A)+(118:\rA)$);
  \draw ($(O)+(77:\rO)$)
    .. controls (1.4,5.63) and (1.34,5.2) .. ($(T)+(80:\rT)$);
  \draw ($(R)+(43:\rR)$)
    .. controls (4.2,2.55) and (4.9,2.88) .. ($(O)+(29:\rO)$);
  \draw ($(R)+(350:\rR)$)
    .. controls (4.45,1.36) and (5.42,1.4) .. ($(O)+(15:\rO)$);
  \draw ($(A)+(80:\rA)$)
    .. controls (-1.8,3.95) and (1.2,3.3) .. ($(R)+(115:\rR)$);
  \draw ($(A)+(35:\rA)$)
    .. controls (-0.6,3.08) and (1,2.65) .. ($(R)+(150:\rR)$);
  \draw ($(A)+(0:\rA)$)
    .. controls (-0.5,2.27) and (1,1.75) .. ($(R)+(185:\rR)$);
  \draw ($(A)+(270:\rA)$)
    .. controls (-2.45,1.53) and (-2.4,1.4) .. ($(M)+(90:\rM)$);
  \draw ($(M)+(45:\rM)$)
    .. controls (-1.15,1.35) and (-1.15,0.05) .. ($(M)+(315:\rM)$);
  \draw ($(A)+(225:\rA)$)
    .. controls (-3.65,1.2) and ($(P1)-(v1)$) .. (P1);
  \draw ($(M)+(270:\rM)$)
    .. controls (-2.4,0.03) and ($(P2)-(v2)$) .. (P2);
  \draw ($(A)+(342:\rA)$)
    .. controls (-0.65,1.75) and ($(P3)-(v3)$) .. (P3);
  \draw ($(R)+(218:\rR)$)
    .. controls (1.65,0.15) and ($(P4)-(v4)$) .. (P4);
  \draw ($(R)+(278:\rR)$)
    .. controls (2.7,-0.82) and ($(P5)-(v5)$) .. (P5);
  \draw (P6)
    .. controls ($(P6)+(v6)$) and (0.18,-5.87) .. ($(O)+(274:\rO)$);
  \draw ($(S)+(120:\rS)$)
    .. controls (2.55,-0.56) and (5.1,-0.7) .. ($(S)+(15:\rS)$);
  \draw ($(S)+(90:\rS)$)
    .. controls (3.38,-1.02) and (4.18,-1.12) .. ($(S)+(57:\rS)$);
  \draw ($(S)+(235:\rS)$)
    .. controls (2.86,-4.11) and (4.87,-3.78) .. ($(S)+(335:\rS)$);

  \node at (-5.05,5.5) {\normalsize $T_1\circ_D T_2=$};
  \node at (-6.55,-0.45) {$\star$};
  \node at (-4.6,0.4) {$b$};
  \node at (-1,4.65) {$c$};
  \node at (-3.4,4.16) {$4$};
  \node at (1.08,5.5) {$6$};
  \node at (2.05,3.69) {$\star$};
  \node at (-3.43,2.6) {$\star$};
  \node at (-0.8,3.86) {$4$};
  \node at (0.35,2.98) {$b$};
  \node at (0.3,2.23) {$a$};
  \node at (1.2,2.06) {$1$};
  \node at (1.25,1.38) {$1$};
  \node at (2.12,2.35) {$\star$};
  \node at (4.62,3.17) {$6$};
  \node at (4.8,2.07) {$c$};
  \node at (4.74,1.09) {$5$};
  \node at (5.1,0.1) {$b$};
  \node at (5.56,-0.2) {$2$};
  \node at (-2.18,1.45) {$6$};
  \node at (-2.98,1.15) {$\star$};
  \node at (-1.68,0.75) {$b$};
  \node at (-1.48,1.25) {$4$};
  \node at (-3.73,-0.48) {$4$};
  \node at (-2.94,-0.01) {$c$};
  \node at (-0.78,-0.04) {$4$};
  \node at (0.3,0.6) {$b$};
  \node at (0.64,-1.07) {$4$};
  \node at (1.67,-0.65) {$c$};
  \node at (1,-2.38) {$5$};
  \node at (-0.59,-5.41) {$3$};
  \node at (1.65,-4) {$d$};
  \node at (1.91,-3.15) {$3$};
  \node at (2.4,-2.6) {$b$};
  \node at (2.71,-2.16) {$\star$};
  \node at (2.85,-1.44) {$4$};
  \node at (3.31,-1.35) {$c$};
  \node at (3.67,-1.51) {$d$};
  \node at (4.08,-1.78) {$5$};
  \node at (2.99,-3.23) {$1$};
  \node at (3.68,-3.24) {$a$};
  \draw[very thick] (L) circle[radius=\rL];
  \draw[very thick] (B) circle[radius=\rB];


  \draw (P1)
    .. controls ($(P1)+(v1)$) and (-2.98,-1.02) .. ($(L)+(150:\rL)$);
  \draw (P2)
    .. controls ($(P2)+(v2)$) and (-2.34,-0.72) .. ($(L)+(100:\rL)$);
  \draw (P3)
    .. controls ($(P3)+(v3)$) and (-1.26,-1.02) .. ($(L)+(30:\rL)$);
  \draw (P4)
    .. controls ($(P4)+(v4)$) and (-0.92,-1.65) .. ($(L)+(0:\rL)$);
  \draw (P5)
    .. controls ($(P5)+(v5)$) and (-0.84,-2.38) .. ($(L)+(315:\rL)$);
  \draw ($(B)+(280:\rB)$)
    .. controls (-0.53,-4.61) and ($(P6)-(v6)$) .. (P6);
  \draw ($(L)+(188:\rL)$)
    .. controls (-3.95,-1.89) and (-3.53,-3.51) .. ($(L)+(275:\rL)$);
  \draw ($(L)+(285:\rL)$)
    .. controls (-1.75,-2.85) and (-1.2,-3.06) .. ($(B)+(130:\rB)$);

  \node at (-2.16,-0.58) {$6$};
  \node at (-1.59,-0.68) {$c$};
  \node at (-3.83,-2.4) {$1$};
  \node at (-3.02,-2.57) {$a$};
  \node at (-3.04,-2.05) {$\star$};
  \node at (-1.66,-3.03) {$2$};
  \node at (-1.55,-4.06) {$\star$};
  \draw[very thick, dashed] (C) circle[radius=\rC]; 
\end{tikzpicture}
\end{align*}
\caption{An example of composition of $G$-tangles (The labels of states are marked on the regions and the strings.)\label{tangle composition}}
\end{figure}

\begin{defn}
    Let $G$ be a graph and $T$ be a planar tangle. A \textit{$G$-state} $\sigma:\mathfrak{R}_T\cup \mathfrak{S}_T\rightarrow V^G\cup E^G$ on $T$ is a function such that
    \begin{enumerate}
        \item $\sigma(\mathfrak{R}_T)\subseteq V^G$ and $\sigma(\mathfrak{S}_T)\subseteq E^G$, and
        \item if $R_1,R_2\in\mathfrak{R}_T$ are the regions on the two local sides of a string $s\in \mathfrak{S}$, then we have 
        $\sigma(R_1)\stackrel{\sigma(s)}{\sim}\sigma(R_2)$.
    \end{enumerate}    
    A \textit{$G$-planar tangle} $(T,\sigma)$ is a planar tangle $T$ together with a $G$-state on $T$. (See Figure \ref{tangle composition} for an example.) By a slight abuse of notation, we often omit the $G$-state $\sigma$ when we refer to a $G$-planar tangle.
    The $G$-state values of the regions and the strings of $T$ are called the \textit{labels}. The labels of the regions and the strings of $T$ induce the label of the intervals and the marked points of the disks of $T$:    
    For a disk $D\in\mathfrak{D}_T\cup\{D_T\}$ we define the \textit{label} of an interval of $D$ by the vertex-label of the unique region whose closure contains the interval. We define the \textit{label} of a marked point by the edge-label of the unique string that contains the marked point.
\end{defn}

For a fixed graph $G$ not every planar tangle admits a $G$-state. For instance, if $G$ is a bipartite, a planar tangle with an odd number of marked points on any of the disks does not admit a $G$-state, since every cycle is of even length.

For simplicity, we will often express parallel strings labeled by the edges of a path $l$ from the left to the right as a single thick line segment with the label $l$. This also determines the labels of the regions in between. In addition, we will sometimes use rectangles with ``smooth corners" for disks, since they are diffeomorphic. For instance, if $l=v_0e_1v_1\cdots v_{n-1}e_nv_n$ is a path, we express as 
$$
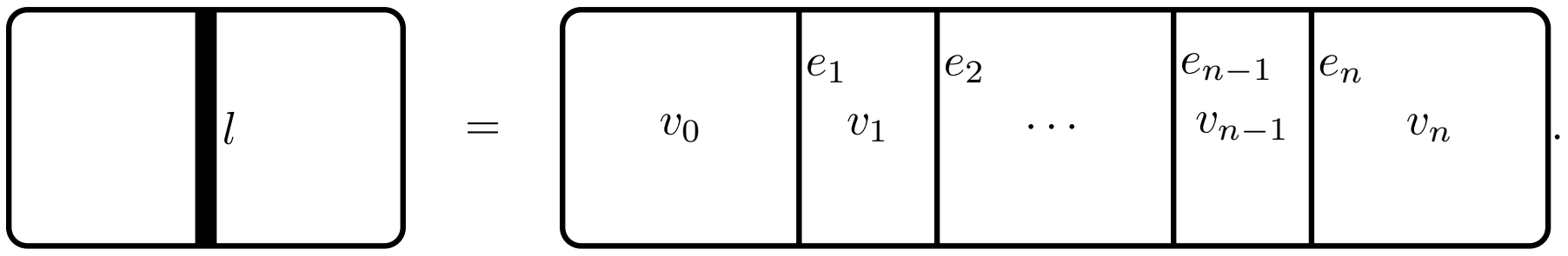
\begin{tikzpicture}[scale=1.5]
    
    \draw[very thick, rounded corners] (-1,-0.6)rectangle(1,0.6);
    \filldraw[fill=black] (-.05,0.6) rectangle (.05,-0.6);
    \draw (0,0) node[anchor=west]{$l$};

\end{tikzpicture}\ \ \ =\ \ \ \begin{tikzpicture}[scale=1.5]
    
    \draw[very thick, rounded corners] (-2.5,-0.6)rectangle(2.5,0.6);
    \draw (-1.9,0) node[anchor=center]{$v_0$};
    \draw[very thick] (-1.3,0.6)--(-1.3,-0.6);
    \draw (-1.35,0.3) node[anchor=west]{$e_1$};
    \draw (-0.95,0) node[anchor=center]{$v_1$};
    \draw[very thick] (-0.6,0.6)--(-0.6,-0.6);
    \draw (-0.65,0.3) node[anchor=west]{$e_2$};
    \draw (0,0) node[anchor=center]{$\cdots$};
    \draw[very thick] (0.6,0.6)--(0.6,-0.6);
    \draw (0.55,0.3) node[anchor=west]{$e_{n-1}$};
    \draw (0.95,0) node[anchor=center]{$v_{n-1}$};
    \draw[very thick] (1.3,0.6)--(1.3,-0.6);
    \draw (1.25,0.3) node[anchor=west]{$e_n$};
    \draw (1.9,0) node[anchor=center]{$v_{n}$};

\end{tikzpicture}.
$$
The labels of the intervals and marked points of a disk $D$ of a $G$-planar tangle induces a cycle: Starting from the marked interval of $D$ of a $G$-planar tangle $(T,\sigma)$, we read the vertex labels and the edge labels around $D$ in clockwise order.\footnote{In \cite{MW10}, they read labels counterclockwise.} The cycle induced by the labels around the output disk $D_T$ (resp. input disk $D_i$) will be denoted by $l_{T,\sigma}$ (resp. $l_{i}(T,\sigma)$), or simply $l_T$ (resp. $l_i$).

\begin{defn}
    Let $(T_1,\sigma_1)$ and $(T_2,\sigma_2)$ be $G$-planar tangles. Suppose that $D_{T_2}=D$ for some $D\in\mathfrak{D}_{T_1}$ and the marked points, marked intervals, and the labels around $D$ in $T_1$ and $D_{T_2}$ in $T_2$ coincide. Then the \textit{composition} $T_1\circ_{D}T_2$ of $T_1$ and $T_2$ is the planar tangle composition $T_1\circ_{D}T_2$ of $T_1$ and $T_2$ together with a $G$-state $\sigma:\mathfrak{R}_T\cup\mathfrak{S}_T\rightarrow V^G\cup E^G$ given by
    \begin{align*}
        \sigma(R)&=\sigma_i(R') \text{ where $R'\in\mathfrak{R}_{T_i}$ for some $i=1,2$ and $R'\subseteq H(R,0)$}, & R\in\mathfrak{R}_{T_1\circ_{D}T_2},\\
        \sigma(s)&=\sigma_i(s') \text{ where $s'\in\mathfrak{S}_{T_i}$ for some $i=1,2$ and $s'\subseteq H(s,0)$}, & s\in\mathfrak{S}_{T_1\circ_{D}T_2},
    \end{align*}
    where $H: D_{T_1\circ_{D}T_2}\times[0,1]\rightarrow D_{T_1\circ_{D_i}T_2}$ is the smoothening isotopy with $H(-,1)=\id_{D_{T_1\circ_{D}T_2}}$ in Definition \ref{defn_composition}. (See Figure \ref{tangle composition} for an example.) As in Definition \ref{defn_composition}, we omit the subscript $D$ in $\circ_D$ if it does not cause any confusion.
\end{defn}

\begin{prop}\label{gentangle}
    Every $G$-planar tangle can be constructed by composing the following four fundamental tangles:
    \begin{description}
        \item[Empty Tangle]
        $$
        \begin{tikzpicture}
    \draw[very thick](0,0) circle (.8);
    \draw (0,0) node[anchor=center]{$v$};
    \draw (-.8,0) node[anchor=east]{$\star$};
\end{tikzpicture}
        $$
        \item[Identity]
        $$
        \begin{tikzpicture}
    \draw[very thick](0,0) circle (.8);
    \draw[very thick](0,-.8)--(0,.8);
    \draw (0,0.3) node[anchor=west]{$e$};
    \draw (0.2,-0.2) node[anchor=west]{$w$};
    \draw (-0.2,-0.2) node[anchor=east]{$v$};
    \draw (-.8,0) node[anchor=east]{$\star$};
\end{tikzpicture}
        $$
        \item[Tensor Product]
        $$
        \begin{tikzpicture}
    \draw[very thick, rounded corners] (-1.5,-.9)rectangle(1.5,.9);
    \draw (-1.5,0) node[anchor=east]{$\star$};
    
    \draw[very thick] (-.6,0) circle (.4);
    
    \filldraw[fill=black] (-.65,0.4) rectangle (-.55,.9);
    \draw (-.6,0.65) node[anchor=west]{$l^1$};
    \filldraw[fill=black] (-.65,-0.4) rectangle (-.55,-.9);
    \draw (-.6,-0.65) node[anchor=west]{$l^4$};
    \draw (-1,0) node[anchor=east]{$\star$};
    
    \draw[very thick] (.8,0) circle (.4);
    
    \filldraw[fill=black] (.85,0.4) rectangle (.75,.9);
    \draw (.8,0.65) node[anchor=west]{$l^2$};
    \filldraw[fill=black] (.85,-0.4) rectangle (.75,-.9);
    \draw (.8,-0.65) node[anchor=west]{$l^3$};
    \draw (.4,0) node[anchor=east]{$\star$};
\end{tikzpicture}
        $$
        \item[Multiplication]
        $$
        \begin{tikzpicture}
    \draw[very thick, rounded corners] (-1,-1.55)rectangle(1,1.55);
    \draw (-1,0) node[anchor=east]{$\star$};

    \filldraw[fill=black] (-.05,1.05) rectangle (.05,1.55);
    \draw (0,1.3) node[anchor=west]{$l^1$};
    
    \draw[very thick] (0,0.65) circle (.4);
    
    \draw (-.4,0.65) node[anchor=east]{$\star$};
    
    \filldraw[fill=black] (-.05,-0.25) rectangle (.05,.25);
    \draw (0,0) node[anchor=west]{$l^2$};
    
    \draw[very thick] (0,-0.65) circle (.4);
    
    \draw (-.4,-.65) node[anchor=east]{$\star$};
    
    \filldraw[fill=black] (-.05,-1.05) rectangle (.05,-1.55);
    \draw (0,-1.3) node[anchor=west]{$l^3$};
    
\end{tikzpicture}
        $$
    \end{description}
    Here, $l^i$ in the tensor product and the multiplication tangles are arbitrary (or even of length $0$) as long as the labelling makes sense.
\end{prop}
\begin{proof}
    We construct classes of tangles in the following order:
    \begin{description}
        \item[Temperley-Lieb] Using the tensor product and identity tangles, we can construct arbitrary Temperley-Lieb $G$-tangle, i.e. a $G$-tangle without an input disk or a loop.
        \item[Rotation] Using the tensor product and identity tangles, we can add vertical strings on the left and the right of an empty input disk. Inserting this tangle and Temperley-Lieb tangles into multiplication tangles, we obtain a rotation tangle.
        \item[General tangles] By using rotation tangle, tensor product, Temperley-Lieb tangles and multiplication, we can connect strings from two distinct input disks. Using the rotation, the multiplication and the Temperley-Lieb tangles, we can cap the input disk. We can surround a closed diagram with a loop by using tensor product, multiplication, and identity tangles. Using these operations, we can form the innermost region of the tangle and then extend it to the entire tangle. This way, we can generate all the tangles. \qedhere
    \end{description}
\end{proof}

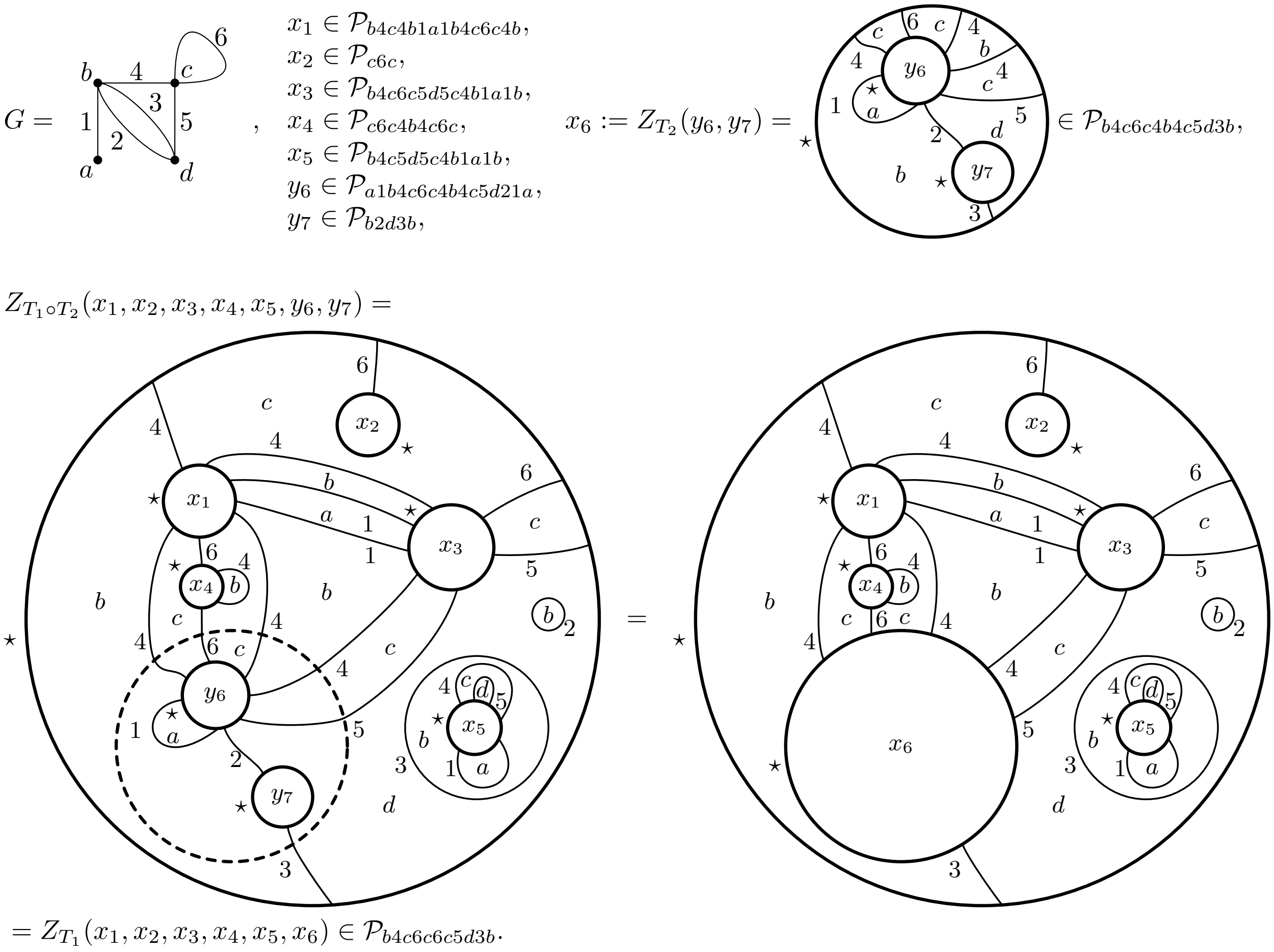
\begin{figure}[H]
\begin{align*}
    &
    G=\ \begin{tikzpicture}
    \draw (0.5,0.5) -- (-0.5,0.5);
    \draw (-0.5,0.5) -- (-0.5,-0.5);
    \draw (0.5,0.5) -- (0.5,-0.5);
    \draw (-0.5,0.5) ..controls (-.2,0.5) and (0.5,-0.2) .. (0.5,-0.5);
    \draw (-0.5,0.5) ..controls (-.5,0.2) and (0.2,-0.5) .. (0.5,-0.5);
    \draw (0.5,0.5) ..controls (0.5,0.7) and (.5,1.5) .. (1,1)
    ..controls (1.5,0.5) and (0.7,0.5) .. (0.5,0.5);
    \filldraw[fill=black] (0.5,0.5) circle (0.05);
    \filldraw[fill=black] (-0.5,0.5) circle (0.05);
    \filldraw[fill=black] (-0.5,-0.5) circle (0.05);
    \filldraw[fill=black] (0.5,-0.5) circle (0.05);

    \node at (-0.65,0) {$1$};
    \node at (-0.25,-0.25) {$2$};
    \node at (0.25,0.25) {$3$};
    \node at (0,0.65) {$4$};
    \node at (0.65,0) {$5$};
    \node at (1.1,1.1) {$6$};
    
    \node at (-0.65,-0.65) {$a$};
    \node at (-0.65,0.65) {$b$};
    \node at (0.65,0.65) {$c$};
    \node at (0.65,-0.65) {$d$};
\end{tikzpicture},\ \begin{array}{l}
         x_{1}\in \mathcal{P}_{b4c4b1a1b4c6c4b},  \\
         x_{2}\in \mathcal{P}_{c6c},  \\
         x_{3}\in \mathcal{P}_{b4c6c5d5c4b1a1b},  \\
         x_{4}\in \mathcal{P}_{c6c4b4c6c},  \\
         x_{5}\in \mathcal{P}_{b4c5d5c4b1a1b},\\
         y_{6}\in \mathcal{P}_{a1b4c6c4b4c5d21a},\\
         y_{7}\in \mathcal{P}_{b2d3b},         
    \end{array}\ x_6:=Z_{T_2}(y_{6}, y_7)=\begin{tikzpicture}[x=0.6cm,y=0.6cm,line width=.65pt,
  line cap=round,line join=round,
  every node/.style={font=\small,inner sep=0pt,outer sep=0pt}, shift={(1.75,2.75)}]
  \coordinate (L) at (-2.1,-1.65); \def\rL{0.72}
  \coordinate (B) at (-0.65,-3.85); \def\rB{0.65}
  \coordinate (C) at (-1.75,-2.75); \def\rC{2.5}
  \coordinate (P1) at ($(C)+(132:\rC)$); \coordinate (v1) at (0.18,-0.35);
  \coordinate (P2) at ($(C)+(105:\rC)$); \coordinate (v2) at (0,-0.2);
  \coordinate (P3) at ($(C)+(75:\rC)$); \coordinate (v3) at (-0.06,-0.25);
  \coordinate (P4) at ($(C)+(42:\rC)$); \coordinate (v4) at (-0.33,-0.23);
  \coordinate (P5) at ($(C)+(14:\rC)$); \coordinate (v5) at (-0.34,-0.15);
  \coordinate (P6) at ($(C)+(302:\rC)$); \coordinate (v6) at (0.07,-0.22);

  \draw[very thick] (L) circle[radius=\rL];
  \draw[very thick] (B) circle[radius=\rB];
  
  \node at (L) {$y_6$};
  \node at (B) {$y_7$};
  \draw (P1)
    .. controls ($(P1)+(v1)$) and (-2.98,-1.02) .. ($(L)+(150:\rL)$);
  \draw (P2)
    .. controls ($(P2)+(v2)$) and (-2.34,-0.72) .. ($(L)+(100:\rL)$);
  \draw (P3)
    .. controls ($(P3)+(v3)$) and (-1.26,-1.02) .. ($(L)+(30:\rL)$);
  \draw (P4)
    .. controls ($(P4)+(v4)$) and (-0.92,-1.65) .. ($(L)+(0:\rL)$);
  \draw (P5)
    .. controls ($(P5)+(v5)$) and (-0.84,-2.38) .. ($(L)+(315:\rL)$);
  \draw ($(B)+(280:\rB)$)
    .. controls (-0.53,-4.61) and ($(P6)-(v6)$) .. (P6);
  \draw ($(L)+(188:\rL)$)
    .. controls (-3.95,-1.89) and (-3.53,-3.51) .. ($(L)+(275:\rL)$);
  \draw ($(L)+(285:\rL)$)
    .. controls (-1.75,-2.85) and (-1.2,-3.06) .. ($(B)+(130:\rB)$);

  \node at (-3.38,-1.43) {$4$};
  \node at (-2.93,-0.84) {$c$};
  \node at (-2.16,-0.58) {$6$};
  \node at (-1.59,-0.68) {$c$};
  \node at (-0.84,-0.69) {$4$};
  \node at (-0.61,-1.16) {$b$};
  \node at (-0.23,-1.65) {$4$};
  \node at (-0.55,-1.97) {$c$};
  \node at (0.18,-2.61) {$5$};
  \node at (-0.35,-2.91) {$d$};
  \node at (-3.83,-2.4) {$1$};
  \node at (-3.02,-2.57) {$a$};
  \node at (-3.04,-2.05) {$\star$};
  \node at (-1.66,-3.03) {$2$};
  \node at (-2.43,-3.88) {$b$};
  \node at (-1.55,-4.06) {$\star$};
  \node at (-0.82,-4.72) {$3$};
  \node at (-4.48,-3.18) {$\star$};
  \draw[very thick] (C) circle[radius=\rC]; 
\end{tikzpicture}\in \mathcal{P}_{b4c6c4b4c5d3b},\\
    \\
    &Z_{T_1\circ T_2}(x_1,x_2,x_3,x_4,x_5,y_6,y_7)=\\
    &\begin{tikzpicture}[x=0.6cm,y=0.6cm,line width=.65pt,
  line cap=round,line join=round,
  every node/.style={font=\small,inner sep=0pt,outer sep=0pt}]
  \coordinate (O) at (0,0); \def\rO{6.2}
  \coordinate (A) at (-2.45,2.55); \def\rA{0.78}
  \coordinate (T) at (1.2,4.2); \def\rT{0.67}
  \coordinate (R) at (3,1.55); \def\rR{0.92}
  \coordinate (M) at (-2.4,0.7); \def\rM{0.46}
  \coordinate (L) at (-2.1,-1.65); \def\rL{0.72}
  \coordinate (B) at (-0.65,-3.85); \def\rB{0.65}
  \coordinate (I) at (5.1,0.1); \def\rI{0.35}
  \coordinate (F) at (3.55,-2.35); \def\rF{1.55}
  \coordinate (S) at (3.5,-2.35); \def\rS{0.58}
  \coordinate (C) at (-1.75,-2.75); \def\rC{2.5}
  \coordinate (P1) at ($(C)+(132:\rC)$); \coordinate (v1) at (0.18,-0.35);
  \coordinate (P2) at ($(C)+(105:\rC)$); \coordinate (v2) at (0,-0.2);
  \coordinate (P3) at ($(C)+(75:\rC)$); \coordinate (v3) at (-0.06,-0.25);
  \coordinate (P4) at ($(C)+(42:\rC)$); \coordinate (v4) at (-0.33,-0.23);
  \coordinate (P5) at ($(C)+(14:\rC)$); \coordinate (v5) at (-0.34,-0.15);
  \coordinate (P6) at ($(C)+(302:\rC)$); \coordinate (v6) at (0.07,-0.22);
  \draw[very thick] (O) circle[radius=\rO];
  \draw[very thick] (A) circle[radius=\rA];
  \draw[very thick] (T) circle[radius=\rT];
  \draw[very thick] (R) circle[radius=\rR];
  \draw[very thick] (M) circle[radius=\rM];
  \draw (I) circle[radius=\rI];
  \draw (F) circle[radius=\rF];
  \draw[very thick] (S) circle[radius=\rS];

  \node at (A) {$x_1$};
  \node at (T) {$x_2$};
  \node at (R) {$x_3$};
  \node at (M) {$x_4$};
  \node at (S) {$x_5$};
  
  \draw ($(O)+(124:\rO)$)
    .. controls (-3.27,4.6) and (-2.99,3.68) .. ($(A)+(118:\rA)$);
  \draw ($(O)+(77:\rO)$)
    .. controls (1.4,5.63) and (1.34,5.2) .. ($(T)+(80:\rT)$);
  \draw ($(R)+(43:\rR)$)
    .. controls (4.2,2.55) and (4.9,2.88) .. ($(O)+(29:\rO)$);
  \draw ($(R)+(350:\rR)$)
    .. controls (4.45,1.36) and (5.42,1.4) .. ($(O)+(15:\rO)$);
  \draw ($(A)+(80:\rA)$)
    .. controls (-1.8,3.95) and (1.2,3.3) .. ($(R)+(115:\rR)$);
  \draw ($(A)+(35:\rA)$)
    .. controls (-0.6,3.08) and (1,2.65) .. ($(R)+(150:\rR)$);
  \draw ($(A)+(0:\rA)$)
    .. controls (-0.5,2.27) and (1,1.75) .. ($(R)+(185:\rR)$);
  \draw ($(A)+(270:\rA)$)
    .. controls (-2.45,1.53) and (-2.4,1.4) .. ($(M)+(90:\rM)$);
  \draw ($(M)+(45:\rM)$)
    .. controls (-1.15,1.35) and (-1.15,0.05) .. ($(M)+(315:\rM)$);
  \draw ($(A)+(225:\rA)$)
    .. controls (-3.65,1.2) and ($(P1)-(v1)$) .. (P1);
  \draw ($(M)+(270:\rM)$)
    .. controls (-2.4,0.03) and ($(P2)-(v2)$) .. (P2);
  \draw ($(A)+(342:\rA)$)
    .. controls (-0.65,1.75) and ($(P3)-(v3)$) .. (P3);
  \draw ($(R)+(218:\rR)$)
    .. controls (1.65,0.15) and ($(P4)-(v4)$) .. (P4);
  \draw ($(R)+(278:\rR)$)
    .. controls (2.7,-0.82) and ($(P5)-(v5)$) .. (P5);
  \draw (P6)
    .. controls ($(P6)+(v6)$) and (0.18,-5.87) .. ($(O)+(274:\rO)$);
  \draw ($(S)+(120:\rS)$)
    .. controls (2.55,-0.56) and (5.1,-0.7) .. ($(S)+(15:\rS)$);
  \draw ($(S)+(90:\rS)$)
    .. controls (3.38,-1.02) and (4.18,-1.12) .. ($(S)+(57:\rS)$);
  \draw ($(S)+(235:\rS)$)
    .. controls (2.86,-4.11) and (4.87,-3.78) .. ($(S)+(335:\rS)$);

  \node at (-6.55,-0.45) {$\star$};
  \node at (-4.6,0.4) {$b$};
  \node at (-1,4.65) {$c$};
  \node at (-3.4,4.16) {$4$};
  \node at (1.08,5.5) {$6$};
  \node at (2.05,3.69) {$\star$};
  \node at (-3.43,2.6) {$\star$};
  \node at (-0.8,3.86) {$4$};
  \node at (0.35,2.98) {$b$};
  \node at (0.3,2.23) {$a$};
  \node at (1.2,2.06) {$1$};
  \node at (1.25,1.38) {$1$};
  \node at (2.12,2.35) {$\star$};
  \node at (4.62,3.17) {$6$};
  \node at (4.8,2.07) {$c$};
  \node at (4.74,1.09) {$5$};
  \node at (5.1,0.1) {$b$};
  \node at (5.56,-0.2) {$2$};
  \node at (-2.18,1.45) {$6$};
  \node at (-2.98,1.15) {$\star$};
  \node at (-1.68,0.75) {$b$};
  \node at (-1.48,1.25) {$4$};
  \node at (-3.73,-0.48) {$4$};
  \node at (-2.94,-0.01) {$c$};
  \node at (-0.78,-0.04) {$4$};
  \node at (0.3,0.6) {$b$};
  \node at (0.64,-1.07) {$4$};
  \node at (1.67,-0.65) {$c$};
  \node at (1,-2.38) {$5$};
  \node at (-0.59,-5.41) {$3$};
  \node at (1.65,-4) {$d$};
  \node at (1.91,-3.15) {$3$};
  \node at (2.4,-2.6) {$b$};
  \node at (2.71,-2.16) {$\star$};
  \node at (2.85,-1.44) {$4$};
  \node at (3.31,-1.35) {$c$};
  \node at (3.67,-1.51) {$d$};
  \node at (4.08,-1.78) {$5$};
  \node at (2.99,-3.23) {$1$};
  \node at (3.68,-3.24) {$a$};
  \draw[very thick] (L) circle[radius=\rL];
  \draw[very thick] (B) circle[radius=\rB];

  \node at (L) {$y_6$};
  \node at (B) {$y_7$};

  \draw (P1)
    .. controls ($(P1)+(v1)$) and (-2.98,-1.02) .. ($(L)+(150:\rL)$);
  \draw (P2)
    .. controls ($(P2)+(v2)$) and (-2.34,-0.72) .. ($(L)+(100:\rL)$);
  \draw (P3)
    .. controls ($(P3)+(v3)$) and (-1.26,-1.02) .. ($(L)+(30:\rL)$);
  \draw (P4)
    .. controls ($(P4)+(v4)$) and (-0.92,-1.65) .. ($(L)+(0:\rL)$);
  \draw (P5)
    .. controls ($(P5)+(v5)$) and (-0.84,-2.38) .. ($(L)+(315:\rL)$);
  \draw ($(B)+(280:\rB)$)
    .. controls (-0.53,-4.61) and ($(P6)-(v6)$) .. (P6);
  \draw ($(L)+(188:\rL)$)
    .. controls (-3.95,-1.89) and (-3.53,-3.51) .. ($(L)+(275:\rL)$);
  \draw ($(L)+(285:\rL)$)
    .. controls (-1.75,-2.85) and (-1.2,-3.06) .. ($(B)+(130:\rB)$);

  \node at (-2.16,-0.58) {$6$};
  \node at (-1.59,-0.68) {$c$};
  \node at (-3.83,-2.4) {$1$};
  \node at (-3.02,-2.57) {$a$};
  \node at (-3.04,-2.05) {$\star$};
  \node at (-1.66,-3.03) {$2$};
  \node at (-1.55,-4.06) {$\star$};
  \draw[very thick, dashed] (C) circle[radius=\rC]; 
\end{tikzpicture}\ \ =\ \ \begin{tikzpicture}[x=0.6cm,y=0.6cm,line width=.65pt,
  line cap=round,line join=round,
  every node/.style={font=\small,inner sep=0pt,outer sep=0pt}]
  \coordinate (O) at (0,0); \def\rO{6.2}
  \coordinate (A) at (-2.45,2.55); \def\rA{0.78}
  \coordinate (T) at (1.2,4.2); \def\rT{0.67}
  \coordinate (R) at (3,1.55); \def\rR{0.92}
  \coordinate (M) at (-2.4,0.7); \def\rM{0.46}
  \coordinate (L) at (-2.1,-1.65); \def\rL{0.72}
  \coordinate (B) at (-0.65,-3.85); \def\rB{0.65}
  \coordinate (I) at (5.1,0.1); \def\rI{0.35}
  \coordinate (F) at (3.55,-2.35); \def\rF{1.55}
  \coordinate (S) at (3.5,-2.35); \def\rS{0.58}
  \coordinate (C) at (-1.75,-2.75); \def\rC{2.5}
  \coordinate (P1) at ($(C)+(132:\rC)$); \coordinate (v1) at (0.18,-0.35);
  \coordinate (P2) at ($(C)+(105:\rC)$); \coordinate (v2) at (0,-0.2);
  \coordinate (P3) at ($(C)+(75:\rC)$); \coordinate (v3) at (-0.06,-0.25);
  \coordinate (P4) at ($(C)+(42:\rC)$); \coordinate (v4) at (-0.33,-0.23);
  \coordinate (P5) at ($(C)+(14:\rC)$); \coordinate (v5) at (-0.34,-0.15);
  \coordinate (P6) at ($(C)+(302:\rC)$); \coordinate (v6) at (0.07,-0.22);
  \draw[very thick] (O) circle[radius=\rO];
  \draw[very thick] (A) circle[radius=\rA];
  \draw[very thick] (T) circle[radius=\rT];
  \draw[very thick] (R) circle[radius=\rR];
  \draw[very thick] (M) circle[radius=\rM];
  \draw (I) circle[radius=\rI];
  \draw (F) circle[radius=\rF];
  \draw[very thick] (S) circle[radius=\rS];

  \node at (A) {$x_1$};
  \node at (T) {$x_2$};
  \node at (R) {$x_3$};
  \node at (M) {$x_4$};
  \node at (S) {$x_5$};
  
  \draw ($(O)+(124:\rO)$)
    .. controls (-3.27,4.6) and (-2.99,3.68) .. ($(A)+(118:\rA)$);
  \draw ($(O)+(77:\rO)$)
    .. controls (1.4,5.63) and (1.34,5.2) .. ($(T)+(80:\rT)$);
  \draw ($(R)+(43:\rR)$)
    .. controls (4.2,2.55) and (4.9,2.88) .. ($(O)+(29:\rO)$);
  \draw ($(R)+(350:\rR)$)
    .. controls (4.45,1.36) and (5.42,1.4) .. ($(O)+(15:\rO)$);
  \draw ($(A)+(80:\rA)$)
    .. controls (-1.8,3.95) and (1.2,3.3) .. ($(R)+(115:\rR)$);
  \draw ($(A)+(35:\rA)$)
    .. controls (-0.6,3.08) and (1,2.65) .. ($(R)+(150:\rR)$);
  \draw ($(A)+(0:\rA)$)
    .. controls (-0.5,2.27) and (1,1.75) .. ($(R)+(185:\rR)$);
  \draw ($(A)+(270:\rA)$)
    .. controls (-2.45,1.53) and (-2.4,1.4) .. ($(M)+(90:\rM)$);
  \draw ($(M)+(45:\rM)$)
    .. controls (-1.15,1.35) and (-1.15,0.05) .. ($(M)+(315:\rM)$);
  \draw ($(A)+(225:\rA)$)
    .. controls (-3.65,1.2) and ($(P1)-(v1)$) .. (P1);
  \draw ($(M)+(270:\rM)$)
    .. controls (-2.4,0.03) and ($(P2)-(v2)$) .. (P2);
  \draw ($(A)+(342:\rA)$)
    .. controls (-0.65,1.75) and ($(P3)-(v3)$) .. (P3);
  \draw ($(R)+(218:\rR)$)
    .. controls (1.65,0.15) and ($(P4)-(v4)$) .. (P4);
  \draw ($(R)+(278:\rR)$)
    .. controls (2.7,-0.82) and ($(P5)-(v5)$) .. (P5);
  \draw (P6)
    .. controls ($(P6)+(v6)$) and (0.18,-5.87) .. ($(O)+(274:\rO)$);
  \draw ($(S)+(120:\rS)$)
    .. controls (2.55,-0.56) and (5.1,-0.7) .. ($(S)+(15:\rS)$);
  \draw ($(S)+(90:\rS)$)
    .. controls (3.38,-1.02) and (4.18,-1.12) .. ($(S)+(57:\rS)$);
  \draw ($(S)+(235:\rS)$)
    .. controls (2.86,-4.11) and (4.87,-3.78) .. ($(S)+(335:\rS)$);

  \node at (-6.55,-0.45) {$\star$};
  \node at (-4.6,0.4) {$b$};
  \node at (-1,4.65) {$c$};
  \node at (-3.4,4.16) {$4$};
  \node at (1.08,5.5) {$6$};
  \node at (2.05,3.69) {$\star$};
  \node at (-3.43,2.6) {$\star$};
  \node at (-0.8,3.86) {$4$};
  \node at (0.35,2.98) {$b$};
  \node at (0.3,2.23) {$a$};
  \node at (1.2,2.06) {$1$};
  \node at (1.25,1.38) {$1$};
  \node at (2.12,2.35) {$\star$};
  \node at (4.62,3.17) {$6$};
  \node at (4.8,2.07) {$c$};
  \node at (4.74,1.09) {$5$};
  \node at (5.1,0.1) {$b$};
  \node at (5.56,-0.2) {$2$};
  \node at (-2.18,1.45) {$6$};
  \node at (-2.98,1.15) {$\star$};
  \node at (-1.68,0.75) {$b$};
  \node at (-1.48,1.25) {$4$};
  \node at (-3.73,-0.48) {$4$};
  \node at (-2.94,-0.01) {$c$};
  \node at (-2.17,0) {$6$};
  \node at (-1.68,0.015) {$c$};
  \node at (-0.78,-0.04) {$4$};
  \node at (0.3,0.6) {$b$};
  \node at (0.64,-1.07) {$4$};
  \node at (1.67,-0.65) {$c$};
  \node at (1,-2.38) {$5$};
  \node at (-0.59,-5.41) {$3$};
  \node at (1.65,-4) {$d$};
  \node at (1.91,-3.15) {$3$};
  \node at (2.4,-2.6) {$b$};
  \node at (2.71,-2.16) {$\star$};
  \node at (2.85,-1.44) {$4$};
  \node at (3.31,-1.35) {$c$};
  \node at (3.67,-1.51) {$d$};
  \node at (4.08,-1.78) {$5$};
  \node at (2.99,-3.23) {$1$};
  \node at (3.68,-3.24) {$a$};
  \node at (-4.48,-3.18) {$\star$};
  \node at (C) {$x_6$};
  \draw[very thick] (C) circle[radius=\rC]; 
\end{tikzpicture}\\
    &=Z_{T_1}(x_1,x_2,x_3,x_4,x_5,x_6)\in \mathcal{P}_{b4c6c6c5d3b}.
\end{align*}
\caption{An example of composition of tangle actions ($T_1$ and $T_2$ are given as in Figure \ref{tangle composition}.)\label{planar algebra composition}}
\end{figure}

\begin{defn}
    Let $G$ be a graph. Let $T=(T,\sigma)$ be a $G$-planar tangle and $\Theta$ be a diffeomorphism from $D_T$ onto some smooth disk $\Theta(D_T)$ in $\mathbb{R}^2$. Define $\Theta(T)=(\Theta(T), \sigma\Theta^{-1})$ by the $G$-planar tangle such that
    \begin{enumerate}
        \item $D_{\Theta(T)}=\Theta(D_T)$,
        \item $\mathfrak{D}_{\Theta(T)}=\{\Theta(D): D\in\mathfrak{D}_T\}$,
        \item $\mathfrak{S}_{\Theta(T)}=\{\Theta(s):s\in\mathfrak{S}_{T}\}$,
        \item the marked interval of $\Theta(D)\in D_{\Theta(T)}$ is $\Theta(I)$ where $I$ is the marked interval of $D\in\mathfrak{D}_T$,
        \item $\mathfrak{R}_{\Theta(T)}=\{\Theta(R):R\in\mathfrak{R}_T\}$ and  $(\sigma\Theta^{-1})(\Theta(R))=\sigma(R)$ for all $\Theta(R)\in \mathfrak{R}_{\Theta(T)}$ and $(\sigma\Theta^{-1})(\Theta(s))=\sigma(s)$ for all $\Theta(s)\in \mathfrak{S}_{\Theta(T)}$
    \end{enumerate}
    A \textit{$G$-planar algebra} $\mathcal{P}$ consists of 
    \begin{enumerate}
        \item a $\mathbb{C}$-vector space $\mathcal{P}_l$ for each cycle $l$ in $G$,
        \item a multilinear map $Z_T:\prod_i \mathcal{P}_{l_i}\rightarrow \mathcal{P}_{l_T}$
        for each $G$-planar tangle $T$ satisfying the following:
        \begin{enumerate}
            \item For any orientation-preserving diffeomorphism $\Theta$ from $D_T$, $Z_T=Z_{\Theta(T)}$.
            \item For $T=
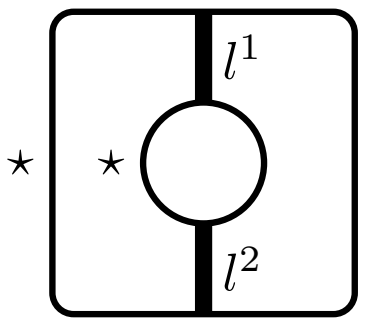
\begin{tikzpicture}
    \draw[very thick, rounded corners] (-1,-1)rectangle(1,1);
    \draw (-1,0) node[anchor=east]{$\star$};

    \filldraw[fill=black] (-.05,1) rectangle (.05,0.4);
    \draw (0,0.7) node[anchor=west]{$l^1$};
    
    \draw[very thick] (0,0) circle (.4);
    
    \draw (-.4,0) node[anchor=east]{$\star$};
    
    \filldraw[fill=black] (-.05,-1) rectangle (.05,-.4);
    \draw (0,-0.7) node[anchor=west]{$l^2$};
    
\end{tikzpicture}$ we have $Z_T=\id_{\mathcal{P}_{l^1\overline{l^2}}}$
            \item Let $T_1$ and $T_2$ be $G$-tangles with $\mathfrak{D}_{T_1}=\{D_i: 1\le i\le n-1\}\cup\{D_{T_2}\}$, $\mathfrak{D}_{T_2}=\{D_j: n\le j\le m\}$ such that $T_1\circ T_2$ is defined. If $x_i\in \mathcal{P}_{l_i}$ for $1\le i\le n-1$ and $y_j\in \mathcal{P}_{l_j}$ for $n\le j\le m$, then 
            \begin{align*}
                Z_{T_1\circ T_2}(x_1,\cdots,x_{n-1},y_n,\cdots y_m)=Z_{T_1}(x_1,\cdots, x_{n-1},Z_{T_2}(y_{n},\cdots, y_m)).
            \end{align*}
            (See Figure \ref{planar algebra composition} for a pictorial description. The input vectors are written in the corresponding disks.)
        \end{enumerate}
    \end{enumerate}

    A $G$-planar algebra $\mathcal{P}$ is said to be \textit{evaluable} if $\dim \mathcal{P}_v=1$ for all vertices $v$ of $G$. A $G$-planar algebra $\mathcal{P}$ is said to be \textit{finite dimensional} if $\dim\mathcal{P}_l<\infty$ for all cycles $l$ in $G$. A $G$-planar algebra $\mathcal{P}$ is said to be \textit{spherical} if 
    for any path $l$ in $G$ and $x\in\mathcal{P}_{l\overline{l}}$ there is $c\in\mathbb{C}$ such that 
    \begin{align*}
        \begin{tikzpicture}
    \draw[very thick, rounded corners] (-1.2,-1.2)rectangle(0.8,1.2);
    \draw (-1.2,0) node[anchor=east]{$\star$};
    
    \draw[very thick] (0,0) circle (.4);
    \draw[very thick] (0,0) node[anchor=center]{$x$};
    \draw[line width=3] (0,0.4) arc (0:180:0.4);
    \draw (0,0.65) node[anchor=west]{$l$};
    \draw[line width=3] (-0.8,0.4) -- (-0.8,-0.4);
    \draw (-0.8,0) node[anchor=east]{$\overline{l}$};
    
    \draw[line width=3] (0,-0.4) arc (360:180:0.4);
    \draw (0,-0.65) node[anchor=west]{$l$};
    \draw (-.4,0) node[anchor=east]{$\star$};

\end{tikzpicture}&=c\cdot\begin{tikzpicture}
    \draw[very thick, rounded corners] (-1.2,-1.2)rectangle(0.8,1.2);
    \draw (-0.8,0) node[anchor=east]{$\star$};
    \draw[very thick] (-0.2,0) node[anchor=center]{$r(l)$};

\end{tikzpicture}\ ,
        &\begin{tikzpicture}
    \draw[very thick, rounded corners] (-0.8,-1.2)rectangle(1.2,1.2);
    \draw (-0.8,0) node[anchor=east]{$\star$};
    
    \draw[very thick] (0,0) circle (.4);
    \draw[very thick] (0,0) node[anchor=center]{$x$};
    \draw[line width=3] (0,0.4) arc (180:0:0.4);
    \draw (0,0.65) node[anchor=east]{$l$};
    \draw[line width=3] (0.8,0.4) -- (0.8,-0.4);
    \draw (0.8,0) node[anchor=west]{$\overline{l}$};
    
    \draw[line width=3] (0,-0.4) arc (180:360:0.4);
    \draw (0,-0.65) node[anchor=east]{$l$};
    \draw (-.4,0) node[anchor=east]{$\star$};

\end{tikzpicture}&=c\cdot\begin{tikzpicture}
    \draw[very thick, rounded corners] (-0.8,-1.2)rectangle(1.2,1.2);
    \draw (-0.8,0) node[anchor=east]{$\star$};
    \draw[very thick] (0.2,0) node[anchor=center]{$s(l)$};

\end{tikzpicture}\ .
    \end{align*}
\end{defn}

\begin{ex}
\begin{enumerate} 
    \item An ordinary (vanilla) planar algebra is a 

\begin{tikzpicture}
    \draw (0,0.15) circle (0.15);
    \filldraw[fill=black] (0,0) circle (0.05);
    
\end{tikzpicture}-planar algebra.
    \item A shaded planar algebra is a \begin{tikzpicture}
    \draw (-0.25,0) -- (0.25,0);
    \filldraw[fill=black] (0.25,0) circle (0.05);
    \filldraw[fill=white] (-0.25,0) circle (0.05);
    
\end{tikzpicture}-planar algebra.
    \item The planar algebra associated to an intermediate subfactor is a \begin{tikzpicture}
    \draw (-0.5,0) -- (0.5,0);
    \filldraw[fill=black] (0.5,0) circle (0.05);
    \filldraw[fill=gray] (-0.05,-0.05) rectangle (0.05,0.05);
    \filldraw[fill=white] (-0.5,0) circle (0.05);
    
\end{tikzpicture}-planar algebra.
    \item The planar algebra associated to a quadrilateral inclusion is a 

\begin{tikzpicture}
    \draw (-0.25,0) -- (0,0.25)
    -- (0.25,0) -- (0,-0.25) -- (-0.25,0);
    \filldraw[fill=black] (0.25,0) circle (0.05);
    \filldraw[fill=white] (-0.25,0) circle (0.05);
    \filldraw[fill=gray] (-0.05,0.2) rectangle (0.05,0.3);
    \filldraw[fill=gray!30] (-0.05,-0.2) rectangle (0.05,-0.3);
\end{tikzpicture}-planar algebra.
\end{enumerate}
\end{ex}

\begin{ex}
(\textit{The action of the fundamental tangles})
Let $G$ be a graph and $\mathcal{P}$ be a $G$-planar algebra.
\begin{description}
    \item[Tensor Product] Let $l^1,l^2,l^3,l^4$ be paths in $G$ such that 
    \begin{eqnarray*}
        s(l^1)=s(l^4),& r(l^1)=s(l^2)=s(l^3)=r(l^4)=:v,& r(l^2)=r(l^3).
    \end{eqnarray*}
    For $x\in \mathcal{P}_{l^1\overline{l^4}}$ and $y\in \mathcal{P}_{l^2\overline{l^3}}$ the tensor product $x\otimes y$ over $v$ is defined by
    \begin{equation}
        x\otimes y=
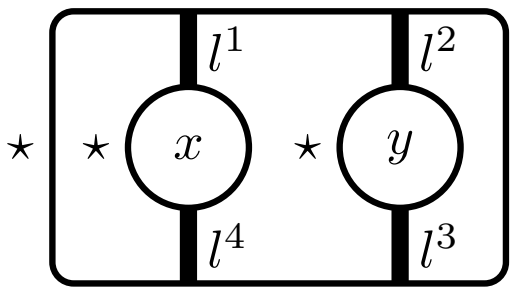
\begin{tikzpicture}
    \draw[very thick, rounded corners] (-1.5,-.9)rectangle(1.5,.9);
    \draw (-1.5,0) node[anchor=east]{$\star$};
    
    \draw[very thick] (-.6,0) circle (.4);
    \draw (-.6,0) node[anchor=center]{$x$};
    
    \filldraw[fill=black] (-.65,0.4) rectangle (-.55,.9);
    \draw (-.6,0.65) node[anchor=west]{$l^1$};
    \filldraw[fill=black] (-.65,-0.4) rectangle (-.55,-.9);
    \draw (-.6,-0.65) node[anchor=west]{$l^4$};
    \draw (-1,0) node[anchor=east]{$\star$};
    
    \draw[very thick] (.8,0) circle (.4);
    \draw (0.8,0) node[anchor=center]{$y$};
    
    \filldraw[fill=black] (.85,0.4) rectangle (.75,.9);
    \draw (.8,0.65) node[anchor=west]{$l^2$};
    \filldraw[fill=black] (.85,-0.4) rectangle (.75,-.9);
    \draw (.8,-0.65) node[anchor=west]{$l^3$};
    \draw (.4,0) node[anchor=east]{$\star$};
\end{tikzpicture}\ .\label{well-defined_tensor}
    \end{equation}

    \item[Multiplication] Let $l^1,l^2,l^3$ be paths in $G$ with the same source and the range. For $x\in \mathcal{P}_{l^1\overline{l^2}}$ and $y\in \mathcal{P}_{l^2\overline{l^3}}$ the product $xy$ along $l^2$ is defined by
    \begin{equation}\label{well-defined_product}
    xy=
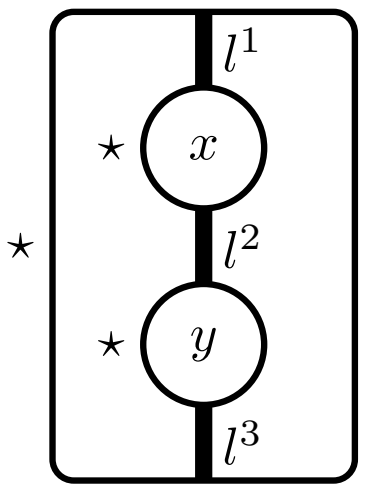
\begin{tikzpicture}
    \draw[very thick, rounded corners] (-1,-1.55)rectangle(1,1.55);
    \draw (-1,0) node[anchor=east]{$\star$};

    \filldraw[fill=black] (-.05,1.05) rectangle (.05,1.55);
    \draw (0,1.3) node[anchor=west]{$l^1$};
    
    \draw[very thick] (0,0.65) circle (.4);
    \draw (0,0.65) node[anchor=center]{$x$};
    \draw (-.4,0.65) node[anchor=east]{$\star$};
    
    \filldraw[fill=black] (-.05,-0.25) rectangle (.05,.25);
    \draw (0,0) node[anchor=west]{$l^2$};
    
    \draw[very thick] (0,-0.65) circle (.4);
    \draw (0,-0.65) node[anchor=center]{$y$};
    \draw (-.4,-.65) node[anchor=east]{$\star$};
    
    \filldraw[fill=black] (-.05,-1.05) rectangle (.05,-1.55);
    \draw (0,-1.3) node[anchor=west]{$l^3$};
    
\end{tikzpicture}\ .
    \end{equation}
\end{description}
There are multiple ways of decomposing cycles into the concatenation of two paths. Thus, the tensor product and the multiplication of vectors is defined only when we specify how we decompose the corresponding cycles. 
Therefore, for clarity, we use the notation $\mathcal{P}_{l^1,l^2}$ to denote $\mathcal{P}_{l^1\overline{l^2}}$, and always understand the tensor product $x\otimes y$ of $x\in \mathcal{P}_{l^1,l^4}$ and $y\in \mathcal{P}_{l^2,l^3}$ as (\ref{well-defined_tensor}), and 
the product $xy$ of $x\in\mathcal{P}_{l^1,l^2}$ and $y\in\mathcal{P}_{l^2,l^3}$ as (\ref{well-defined_product}). In Definition \ref{cstar}, we will assign norms $\|\cdot\|_{l^1,l^2}$ to $\mathcal{P}_{l^1,l^2}$ that depend on the decomposition of the cycle $l^1\overline{l^2}$.
\end{ex}

\begin{defn}\label{star pa}
    A $G$-planar algebra $\mathcal{P}$ is called a \textit{$G$-planar $*$-algebra} if there is an antilinear involution $*:\mathcal{P}_l\rightarrow \mathcal{P}_{\overline{l}}$ (or $*:\mathcal{P}_{l^1,l^2}\rightarrow \mathcal{P}_{l^2,l^1}$) such that
    for any $G$-planar tangle $T$ with the input disks $D_i$, an orientation-reversing diffeomorphism $\Theta:T\rightarrow \Theta(T)$, and $x_i\in \mathcal{P}_{l_i}$, we have
    $$
    Z_{\Theta(T)}((x_i^*)_i)=[Z_T((x_i)_i)]^*.
    $$
\end{defn}

\begin{defn}\label{cstar}
    A $G$-planar $*$-algebra $\mathcal{P}$ is called a \textit{$G$-C*-planar algebra}, if for any pair of paths $l^1,l^2$ with $s(l^1)=s(l^2)$ and $r(l^1)=r(l^2)$, the vector space $\mathcal{P}_{l^1,l^2}$ has a norm $\|-\|_{l^1,l^2}$ satisfying the following properties:
    \begin{enumerate}
        \item The pairs $(\mathcal{P}_{l^1,l^2},\|-\|_{l^1,l^2})$ are Banach spaces.
        \item For any triple $l^1,l^2,l^3$ of paths in $G$ with the same source and range, and any vectors $x\in \mathcal{P}_{l^1,l^2}$ and $y\in \mathcal{P}_{l^2,l^3}$, we have
        $$
        \|xy\|_{l^1,l^3}\le \|x\|_{l^1,l^2}\|y\|_{l^2,l^3}.
        $$
        \item For any pair $l^1$ and $l^2$ of paths in $G$ with the common source and range, and any vector $x\in \mathcal{P}_{l^1,l^2}$, we have
        $$
        \|x^*x\|_{l^2,l^2}=\|x\|_{l^1,l^2}^2.
        $$
        \item For any pair $l^1$ and $l^2$ of paths in $G$ with the common source and range, and any vector $x\in \mathcal{P}_{l^1,l^2}$, there exists $y\in \mathcal{P}_{l^2,l^2}$ such that
        $$
        x^*x=y^*y.
        $$
        \item For all $e\in E^G$ and a choice of orientation $s(e)=v_0$ and $r(e)=v_1$, we have $\begin{tikzpicture}
    \draw[very thick] (0,0) circle (.4);
    \draw[very thick] (-0.4,0) node[anchor=east]{$e$};
    \draw[very thick] (0,0) node[anchor=center]{\small $v_1$};
    \draw[very thick] (-0.5,0.5) node[anchor=center]{\small$v_0$};
\end{tikzpicture}\ne0$.
    \end{enumerate}
\end{defn}

\begin{lem}\label{tangle bilip}
    Let $\mathcal{P}$ be a $G$-C*-planar algebra, $(T,\sigma)$ be a $G$-tangle, and $l_i(T,\sigma)=l_i^1\overline{l_i^2}$ and $l_{T,\sigma}=l_T^1\overline{l_T^2}$ be decomposition of paths. Then there is a constant $C_T>0$ that depends on $T$ and the path decompositions satisfying for all $x_i\in \mathcal{P}_{l_i^1,l_i^2}$
    $$
    \|Z_T(x_1,x_2,\cdots, x_n)\|_{l_T^1,l_T^2}\le C_T\ \|x_1\|_{l_1^1,l_1^2}\ \|x_2\|_{l_2^1,l_2^2}\ \cdots\ \|x_n\|_{l_n^1,l_n^2}.
    $$
    In particular, there is a constant $C_T$ such that $\|x\|_{l_1^1,l_1^2}\le C_T\|x\|_{l_2^1,l_2^2}$ for any decomposition of a common cycle $l_1^1\overline{l_1^2}=l_2^1\overline{l_2^2}$ and any $x\in \mathcal{P}_{l_1^1\overline{l_1^2}}$.
\end{lem}
\begin{proof}
    By Proposition \ref{gentangle}, it suffices to show for fundamental $G$-planar tangle and decomposition of paths. For multiplication, we have $\|xy\|\le \|x\|\|y\|$ by definition. For tensor product, since
    $x\otimes y=(x\otimes 1_{l^2})(1_{l^4}\otimes y)$, it suffices to show $\|x\otimes 1_{l^2}\|\le \|x\|$ and $\|1_{l^4}\otimes y\|\le \|y\|$. We only prove the first inequality as proof for the second is similar. Let $x\in \mathcal{P}_{l^1,l^4}$ and $y\in \mathcal{P}_{l^2,l^3}$. By the definition of $G$-C*-planar algebra,
    \begin{align*}
        \|x\otimes 1_{l^2}\|_{l^1l^2,l^4l^2}^2=\|(x\otimes 1_{l^2})^*(x\otimes 1_{l^2})\|_{l^4l^2,l^4l^2}=\|(x^*x)\otimes 1_{l^2}\|_{l^4l^2,l^4l^2}.
    \end{align*}
    Since the map $\mathcal{P}_{l^4,l^4}\rightarrow \mathcal{P}_{l^4l^2,l^4l^2}$ given by $z\mapsto z\otimes 1_{l^2}$ is a $*$-homomorphism between C*-algebras, it is contractive. Hence, $\|x\otimes 1_{l^2}\|_{l^1l^2,l^4l^2}^2=\|(x^*x)\otimes 1_{l^2}\|_{l^4l^2,l^4l^2}\le \|x^*x\|_{l^4,l^4}=\|x\|_{l^1,l^4}^2$. Change of path decomposition is achieved by tensoring with a certain identity tangle on the right and multiplying by a certain Temperley-Lieb tangle. From this, we obtain the inequality with the constant $C_T$ being the norm of the Temperley-Lieb tangle. 
\end{proof}

\begin{cex}
    It is possible that $\|x\otimes y\|<\|x\otimes 1\|\|1\otimes y\|$. Let $\Gamma$ be a bipartite graph that is not complete, and $\pi:\Gamma \rightarrow \begin{tikzpicture}
    \draw (-0.25,0) -- (0.25,0);
    \filldraw[fill=black] (0.25,0) circle (0.05);
    \filldraw[fill=white] (-0.25,0) circle (0.05);
    
\end{tikzpicture}$ be a Perron-Frobenius homomorphism (See Definition \ref{PF data}). Consider $\mathcal{G}(\pi)$ in Definition \ref{pushforward}. If $v$ and $w$ are vertices of $\Gamma$ that are not adjacent and $v\otimes w$ makes sense, then $\|v\otimes w\|=0$ and $\|v\otimes 1\|=\|1\otimes w\|=1$. 
\end{cex}

\begin{cor}\label{closure}
    Let $\mathcal{P}$ be a $G$-C*-planar algebra and $\mathcal{Q}$ be a $G$-planar $*$-subalgebra of $\mathcal{P}$. The collection $\{\overline{\mathcal{Q}}_{l}^{\|\cdot\|}\}_{l:\text{ cycle in }G}$ of the norm closure of the vector spaces is closed under the tangle action of $\mathcal{P}$. i.e.  $\{\overline{\mathcal{Q}}_{l}^{\|\cdot\|}\}_{l}$ together with the restriction of the tangle action 
    is a $G$-C*-planar subalgebra of $\mathcal{P}$. Such a planar algebra will be denoted by $\overline{\mathcal{Q}}^{\|\cdot\|}$.
\end{cor}
\begin{proof}
    By Lemma \ref{tangle bilip}, the norm-closure $\overline{\mathcal{Q}}_l^{\|\cdot\|}$ is independent of decomposition of cycles, and $\overline{\mathcal{Q}}_l^{\|\cdot\|}$ is closed under the tangle action.
\end{proof}

\begin{defn}
    A $G$-planar algebra is called a \textit{subfactor $G$-planar algebra} if it is evaluable and spherical $G$-C*-planar algebra.
\end{defn}

\begin{rmk}
    Subfactor $G$-planar algebras are named after subfactor planar algebras in \cite{jones1999planaralgebrasi,MR4374438,Jon19}, as their graph structure generalizes the shaded structure. However, not all subfactor $G$-planar algebras arise from lattices of (extremal) subfactors. The graph $G$ induced by the lattice structure has special properties.
    
    Given a finite index (extremal) subfactor $N\subseteq M$, the lattice of the intermediate subfactors $N\subseteq P_i\subseteq M$, induce a subfactor $G$-planar algebra in the following way: The vertex set $V^{G}$ is given by $V^{G}=\{P_i\}_i$. An unordered pair $\{P_i,P_j\}$ is in $E^G$ if and only if $P_i$ and $P_j$ are comparable and there is no intermediate subfactor between $P_i$ and $P_j$. The resulting graph $G$ is simple and connected. Moreover, the lattice of the intermediate subfactors induces the lattice structure on $V^G$, and it naturally gives rise to the notion of \textit{increasing path}. For any two increasing paths $P=P_{i_0}\subset P_{i_1}\subset \cdots \subset P_{i_{m-1}}\subset P_{i_m}=Q$ and $P=P_{j_0}\subset P_{j_1}\subset \cdots \subset P_{j_{n-1}}\subset P_{j_n}=Q$ with the same initial and terminal vertices, the modulus of these paths given by $\prod_{k=1}^m \delta_{\{P_{i_k},P_{i_{k-1}}\}}$ and $\prod_{k=1}^n \delta_{\{P_{j_k},P_{j_{k-1}}\}}$ must be equal. (See Section \ref{PF data} for the definition of modulus.) Since not all graphs satisfy these properties, there are subfactor $G$-planar algebras that do not arise from lattices of subfactors.
\end{rmk}

\begin{defn}
    A $G$-planar algebra $\mathcal{Q}$ is a \textit{$G$-planar subalgebra} of a $G$-planar algebra $\mathcal{P}$ and denoted by $\mathcal{Q}\subseteq \mathcal{P}$ if for all cycle $l$ in $G$ $\mathcal{Q}_l\subseteq\mathcal{P}_l$ and for all $G$-tangle $(T,\sigma)$ and $x_i\in\mathcal{Q}_{l_i}$ we have $Z_{T,\sigma}^{\mathcal{P}}(x_1,\cdots, x_n)=Z_{T,\sigma}^{\mathcal{Q}}(x_1,\cdots, x_n)$. A $G$-planar subalgebra $\mathcal{Q}$ of a $G$-planar $*$-algebra $\mathcal{P}$ is called a $G$-planar $*$-subalgebra if the $*$-operations of $\mathcal{P}$ and $\mathcal{Q}$ coincide. 
\end{defn}

\begin{defn}
    Let $\mathcal{P}$ and $\mathcal{Q}$ be two $G$-planar algebras with the tangle actions $Z^{\mathcal{P}}$ and $Z^{\mathcal{Q}}$. A \textit{homomorphism} $\Phi:\mathcal{P}\rightarrow \mathcal{Q}$ from $\mathcal{P}$ to $\mathcal{Q}$ is a collection of linear maps $\Phi_l:\mathcal{P}_l\rightarrow \mathcal{Q}_l$ where $l$ are the cycles in $G$ that satisfy $Z_{T,\sigma}^{\mathcal{Q}}(\Phi_{l_1}(x_1),\Phi_{l_2}(x_2),\cdots, \Phi_{l_n}(x_n))=\Phi_{l_{T,\sigma}}(Z_{T,\sigma}^{\mathcal{P}}(x_1,x_2,\cdots, x_n))$ for all $G$-planar tangle $(T,\sigma)$ and $x_i\in\mathcal{P}_{l_i}$. A homomorphism $\Phi$ is called a \textit{$*$-homomorphism} if $\Phi(x^*)=\Phi(x)^*$. The \textit{kernel} $\ker\Phi$ of a homomorphism $\Phi$ is a collection of $\{\ker\Phi_l\}_l$ for all cycle $l$ in $G$.
\end{defn}

\subsection{Translation Between 2-categories and Planar Algebras}
In this section, we give translation between C*-2-categories and $G$-planar algebras. This allows one to move freely between two perspectives.
\subsubsection{From 2-categories to Planar Algebras}
Let $\mathcal{C}$ be an evaluable strictly pivotal, and spherical C*-2-category.
Let $\mathcal{X}$ be a collection of $1$-morphisms of $\mathcal{C}$ such that 
\begin{enumerate}
    \item $\mathcal{X}$ generates $\mathcal{C}$ by taking horizontal compositions, duals, and subobjects,
    \item any pair of distinct $1$-morphisms in $\mathcal{X}$ are not isomorphic,
    \item if the domain and the codomain of a $1$-morphism $X\in\mathcal{X}$ are the same, then $X=\overline{X}$, and
    \item if the domain and the codomain of a $1$-morphism $X\in\mathcal{X}$ are not the same, then $\overline{X}\notin \mathcal{X}$.
\end{enumerate}
\begin{defn}
    The graph $G(\mathcal{X})$ has the following data:
    \begin{description}
        \item[Vertices] the domains and the codomains of the $1$-morphisms in $\mathcal{X}$, i.e. the objects of $\mathcal{C}$,
        \item[Edges] the $1$-morphisms in $\mathcal{X}$ each of which is incident to its domain and codomain.
    \end{description}
    A path in $G(\mathcal{X})$ is a horizontal composition of finitely many $1$-morphisms in $\mathcal{X}\cup\overline{\mathcal{X}}$ where $\overline{\mathcal{X}}$ consists of the duals of the $1$-morphisms in $\mathcal{X}$.
\end{defn}

\begin{defn}
    The \textit{$\mathcal{X}$-planar algebra} $\mathcal{P}(\mathcal{C},\mathcal{X})$ is a $G(\mathcal{X})$-planar algebra whose vector space for a cycle $l$ is $\Hom(s(l),l)$ and the tangle action is given by the graphical calculus for $\mathcal{C}$.
\end{defn}

\subsubsection{From Planar Algebras to 2-categories}

\begin{defn}\label{patocat}
    Given a $G$-C*-planar algebra $\mathcal{P}$ the $2$-category $\mathcal{C}(\mathcal{P})$ has the following data:
    \begin{description}
        \item[Objects] the vertices of $G$
        \item[1-morphisms] the paths in $G$
        \item[2-morphisms] $\Hom_{\mathcal{C}(\mathcal{P})}(l^2,l^1)=\mathcal{P}_{l^1,l^2}$
        \item[Horizontal Composition] Given two paths $l^1$ and $l^2$ with $r(l^1)=s(l^2)$, their horizontal composition is the concatenation $l^1l^2$. Given two $2$-morphisms $x\in \Hom_{\mathcal{C}(\mathcal{P})}(l^4,l^1)$ and $y\in \Hom_{\mathcal{C}(\mathcal{P})}(l^3,l^2)$, their horizontal composition is defined as
        $$
        
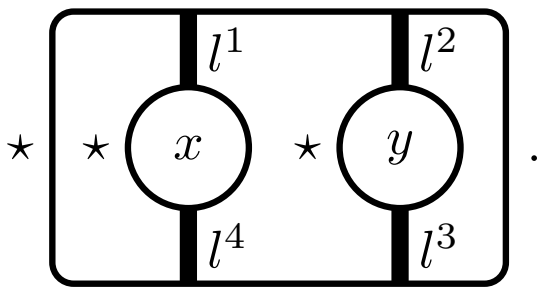
\begin{tikzpicture}
    \draw[very thick, rounded corners] (-1.5,-.9)rectangle(1.5,.9);
    \draw (-1.5,0) node[anchor=east]{$\star$};
    
    \draw[very thick] (-.6,0) circle (.4);
    \draw[very thick] (-.6,0) node[anchor=center]{$x$};
    \filldraw[fill=black] (-.65,0.4) rectangle (-.55,.9);
    \draw (-.6,0.65) node[anchor=west]{$l^1$};
    \filldraw[fill=black] (-.65,-0.4) rectangle (-.55,-.9);
    \draw (-.6,-0.65) node[anchor=west]{$l^4$};
    \draw (-1,0) node[anchor=east]{$\star$};
    
    \draw[very thick] (.8,0) circle (.4);
    \draw (.8,0) node[anchor=center]{$y$};
    \filldraw[fill=black] (.85,0.4) rectangle (.75,.9);
    \draw (.8,0.65) node[anchor=west]{$l^2$};
    \filldraw[fill=black] (.85,-0.4) rectangle (.75,-.9);
    \draw (.8,-0.65) node[anchor=west]{$l^3$};
    \draw (.4,0) node[anchor=east]{$\star$};
\end{tikzpicture}\ .
        $$
        \item[Vertical Composition] Given two $2$-morphisms $x\in \Hom_{\mathcal{C}(\mathcal{P})}(l^2,l^1)$ and $y\in \Hom_{\mathcal{C}(\mathcal{P})}(l^3,l^2)$, their vertical composition $xy$ is defined as
        $$
        
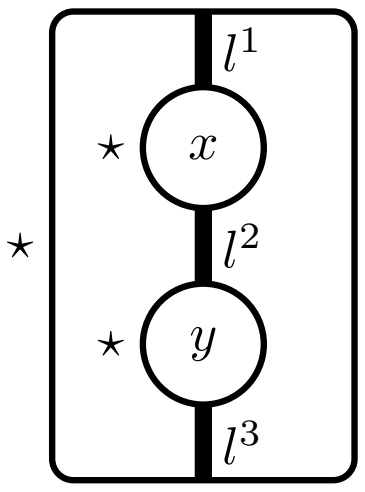
\begin{tikzpicture}
    \draw[very thick, rounded corners] (-1,-1.55)rectangle(1,1.55);
    \draw (-1,0) node[anchor=east]{$\star$};

    \filldraw[fill=black] (-.05,1.05) rectangle (.05,1.55);
    \draw (0,1.3) node[anchor=west]{$l^1$};
    
    \draw[very thick] (0,0.65) circle (.4);
    \draw (0,0.65) node[anchor=center]{$x$};
    \draw (-.4,0.65) node[anchor=east]{$\star$};
    
    \filldraw[fill=black] (-.05,-0.25) rectangle (.05,.25);
    \draw (0,0) node[anchor=west]{$l^2$};
    
    \draw[very thick] (0,-0.65) circle (.4);
    \draw (0,-.65) node[anchor=center]{$y$};
    \draw (-.4,-.65) node[anchor=east]{$\star$};
    
    \filldraw[fill=black] (-.05,-1.05) rectangle (.05,-1.55);
    \draw (0,-1.3) node[anchor=west]{$l^3$};
    
\end{tikzpicture}
        $$
        \item[$*$-Operation] We define the dagger $*:\Hom_{\mathcal{C}(\mathcal{P})}(l^2,l^1)\mapsto\Hom_{\mathcal{C}(\mathcal{P})}(l^1,l^2)$ by
        $$
        *:
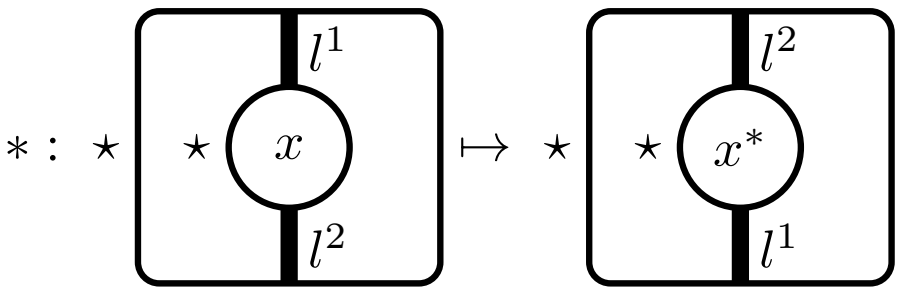
\begin{tikzpicture}
    \draw[very thick, rounded corners] (-1,-.9)rectangle(1,.9);
    \draw (-1,0) node[anchor=east]{$\star$};
    
    \draw[very thick] (0,0) circle (.4);
    \draw[very thick] (0,0) node[anchor=center]{$x$};
    \filldraw[fill=black] (-.05,0.4) rectangle (.05,.9);
    \draw (0,0.65) node[anchor=west]{$l^1$};
    \filldraw[fill=black] (-.05,-0.4) rectangle (.05,-.9);
    \draw (0,-0.65) node[anchor=west]{$l^2$};
    \draw (-.4,0) node[anchor=east]{$\star$};

\end{tikzpicture}\mapsto\begin{tikzpicture}
    \draw[very thick, rounded corners] (-1,-.9)rectangle(1,.9);
    \draw (-1,0) node[anchor=east]{$\star$};
    
    \draw[very thick] (0,0) circle (.4);
    \draw[very thick] (0,0) node[anchor=center]{$x^*$};
    \filldraw[fill=black] (-.05,0.4) rectangle (.05,.9);
    \draw (0,0.65) node[anchor=west]{$l^2$};
    \filldraw[fill=black] (-.05,-0.4) rectangle (.05,-.9);
    \draw (0,-0.65) node[anchor=west]{$l^1$};
    \draw (-.4,0) node[anchor=east]{$\star$};

\end{tikzpicture}
        $$
        \item[Dual Functor] The contravariant dual functor $\overline{\ \cdot\ }$ on the objects is defined by taking the reverse path. The dual functor $\overline{\ \cdot\ }:\Hom_{\mathcal{C}(\mathcal{P})}(l^2,l^1)\rightarrow\Hom_{\mathcal{C}(\mathcal{P})}(\overline{l^1},\overline{l^2})$ is defined by
        $$
        
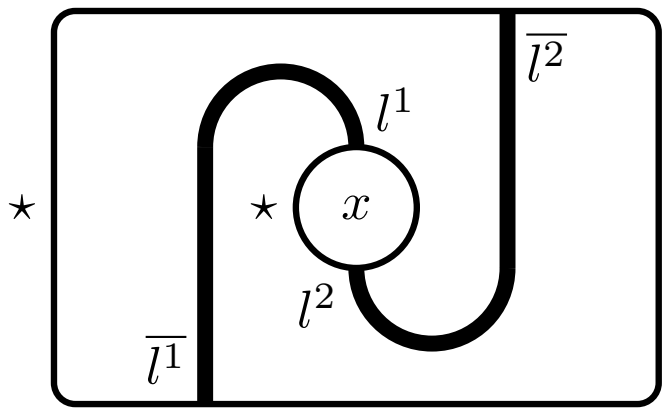
\begin{tikzpicture}
    \draw[very thick, rounded corners] (-2,-1.3)rectangle(2,1.3);
    \draw (-2,0) node[anchor=east]{$\star$};
    
    \draw[very thick] (0,0) circle (.4);
    \draw[very thick] (0,0) node[anchor=center]{$x$};
    \draw[line width=3] (0,0.4) arc (0:180:0.5);
    \draw (0,0.65) node[anchor=west]{$l^1$};
    \draw[line width=3] (-1,00.4) -- (-1,-1.3);
    \draw (-1,-1) node[anchor=east]{$\overline{l^1}$};
    
    \draw[line width=3] (0,-0.4) arc (180:360:0.5);
    \draw (0,-0.65) node[anchor=east]{$l^2$};
    \draw[line width=3] (1,-0.4) -- (1,1.3);
    \draw (1,1) node[anchor=west]{$\overline{l^2}$};
    
    \draw (-.4,0) node[anchor=east]{$\star$};

\end{tikzpicture}
        $$
        It follows from the definition that $\mathcal{C}(\mathcal{P})$ is strictly pivotal.
    \end{description}
\end{defn}

\begin{cor}
    Let $G$ be a graph. Every subfactor $G$-planar algebra is finite dimensional.
\end{cor}
\begin{proof}
    This follows directly from Definition \ref{patocat} together with Corollary \ref{findimcor}.
\end{proof}

\section{Trivial Graph Planar Algebras}

\subsection{Perron-Frobenius Homomorphisms}

\begin{defn}\label{PF data}
    Let $\Gamma=(V^\Gamma, E^\Gamma)$ and $G=(V^G,E^G)$ be graphs, and $\pi:\Gamma\rightarrow G$ be a surjective graph homomorphism. A \textit{modulus data} on $G$ is a map $\delta:E^G\rightarrow \mathbb{R}_{>0}$. The modulus of an edge $e\in E^G$ is denoted by $\delta_e$. For an edge $e\in G$ the subgraph $\pi^{-1}(e)=(V^{\pi^{-1}(e)}, E^{\pi^{-1}(e)})$ of $\Gamma$ is defined by $V^{\pi^{-1}(e)}=\{v\in V^{\Gamma}: \pi(v)\text{ is incident with }e\}$ and $E^{\pi^{-1}(e)}=\{f\in E^{\Gamma}: \pi(f)=e\}$.
    The \textit{Perron-Frobenius dimension data} $d:V^\Gamma\rightarrow \mathbb{R}_{>0}$ for $(\pi,\delta)$ is a map such that for each edge $e\in E^G$ and a vertex $v\in V^{\pi^{-1}(e)}$
    \begin{align}
        \delta_e d_v=\sum_{f:v\stackrel{f}{\sim}w\in \pi^{-1}(e)}d_w.\label{PF condition}
    \end{align}
    Here, the sum is taken over all edges $f$ of $\pi^{-1}(e)$ that are incident with $v$. Each loop is counted once in the summation. Given a path $l=v_0e_1v_1e_2\cdots e_nv_n$ in $G$ we define
    $$
    \delta_{l}=\prod_{i=1}^n \delta_{e_i}.
    $$
    The triple $(\pi,\delta,d)$ is called a \textit{Perron-Frobenius homomorphism} from $\Gamma$ to $G$. By a slight abuse of notation, we will call $\pi$ a Perron-Frobenius homomorphism assuming that the modulus and Perron-Frobenius data are specified and always denote them $\delta$ and $d$, respectively. A pair $(\Gamma, d)$ is a \textit{graph with Perron-Frobenius data} if $d$ is a Perron-Frobenius data from some Perron-Frobenius homomorphism from $\Gamma$. 
\end{defn}

\begin{ex}
    The following example is the Perron-Frobenius weight of the principal graph of the $D_6$ subfactor. Here, $\varphi=\frac{1+\sqrt{5}}{2}$ and $\varphi^2=\varphi+1$.
    $$
    
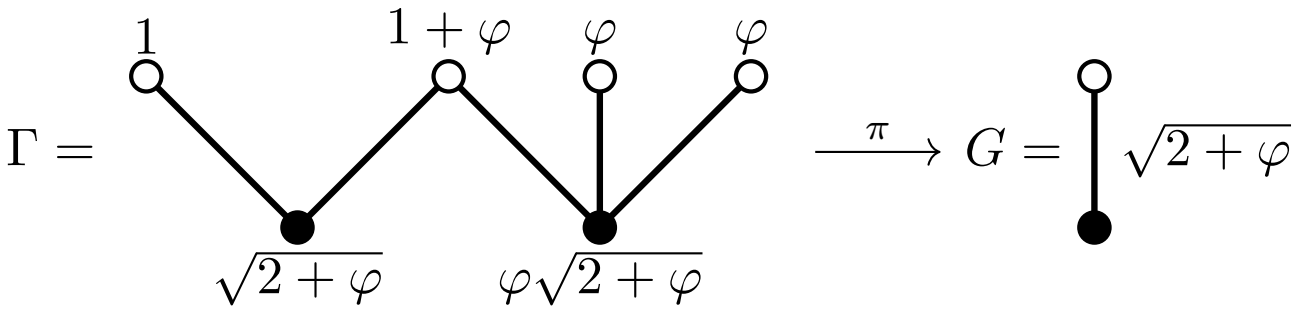
\begin{tikzcd}
    \Gamma=\begin{tikzpicture}
    
    \draw[very thick] (-2,0.5) -- (-1,-0.5) -- (0,0.5) --(1,-0.5) -- (2,0.5);
    \draw[very thick] (1,-0.5) -- (1,0.5);
    \filldraw[thick, black, fill=white] (-2,0.5) circle (0.1);
    \draw[very thick] (-2,0.5) node[anchor=south]{$1$};
    \filldraw[thick, black, fill=white] (0,0.5) circle (0.1);
    \draw[very thick] (0,0.5) node[anchor=south]{$1+\varphi$};
    \filldraw[thick, black, fill=white] (1,0.5) circle (0.1);
    \draw[very thick] (1,0.5) node[anchor=south]{$\varphi$}; 
    \filldraw[thick, black, fill=white] (2,0.5) circle (0.1);
    \draw[very thick] (2,0.5) node[anchor=south]{$\varphi$};
    
    \filldraw[thick, black, fill=black] (-1,-0.5) circle (0.1);
    \draw[very thick] (-1,-0.5) node[anchor=north]{$\sqrt{2+\varphi}$};
    \filldraw[thick, black, fill=black] (1,-0.5) circle (0.1);
    \draw[very thick] (1,-0.5) node[anchor=north]{$\varphi\sqrt{2+\varphi}$};
\end{tikzpicture}\arrow[r,"\pi"]&G=\begin{tikzpicture}
    
    \draw[very thick] (0,0.5) -- (0,-0.5);

    \filldraw[thick, black, fill=white] (0,0.5) circle (0.1);
    \filldraw[thick, black, fill=black] (0,-0.5) circle (0.1);
    
    \draw[very thick] (0,0) node[anchor=west]{$\sqrt{2+\varphi}$};
    
\end{tikzpicture}
    \end{tikzcd}
    $$
\end{ex}

A priori, the number of summands in \eqref{PF condition} could be infinite. However, we show in Lemma \ref{bdd_deg} that this is always a finite sum.

\begin{lem}\label{deg1}
    Let $\pi:\Gamma\rightarrow G$ be a Perron-Frobenius homomorphism. For every edge $e\in E^G$ and a vertex $v\in V^{\pi^{-1}(e)}$ we have $\deg_{\pi^{-1}(e)}(v)\ge1$.
\end{lem}
\begin{proof}
    If $\deg_{\pi^{-1}(e)}(v)=0$ then the right-hand side of \eqref{PF condition} is $0$ whereas the left-hand side is positive.
\end{proof}
\begin{prop}\label{component}
    Let $\pi:\Gamma\rightarrow G$ be a Perron-Frobenius homomorphism. The image of every component of $\Gamma$ under $\pi$ is a component of $G$. 
\end{prop}
\begin{proof}
    Let $\Gamma_0\subseteq \Gamma$ be a component. Then $\pi(\Gamma_0)\subseteq G_0$ for some component $G_0$ of $G$. If $\pi(\Gamma_0)\subsetneq G_0$, then there is an edge $e$ in $G$ such that $\pi|_{\Gamma_0}^{-1}(e)$ has a nonempty vertex set and an empty edge set. This contradicts Lemma \ref{deg1}.
\end{proof}

\begin{lem}\label{bdd_deg}
    Let $\Gamma$ and $G$ be graphs, $\pi:\Gamma\rightarrow G$ be a Perron-Frobenius homomorphism. For each edge $e$ of $G$ and  a vertex $v$ of $\pi^{-1}(e)$
    $$
    \deg_{\pi^{-1}(e)}(v)\le\delta_e^2.
    $$
    Therefore, $\pi^{-1}(e)$ is locally finite, and if $G$ is locally finite, then $\Gamma$ is locally finite.
\end{lem}
\begin{proof}
    Let $v$ be a vertex in the preimage $\pi^{-1}(e)$. Then 
    \begin{align*}
        \delta_e^2 d_v=\sum_{f:w\stackrel{f}{\sim} v}\delta_e d_w=\sum_{f:w\stackrel{f}{\sim} v}\sum_{f':w'\stackrel{f'}{\sim}w} d_{w'}\ge \sum_{f:w\stackrel{f}{\sim} v} d_{v}=\deg_{\pi^{-1}(e)}(v)d_v
    \end{align*}
    We used the positivity of the dimension data in the above inequality. Thus, again by the positivity of the dimension data, we obtain
    $\delta_e^2\ge \deg_{\pi^{-1}(e)}$.\qedhere
\end{proof}

\begin{cor}\label{bdd_deg_cor}
    Let $\Gamma$ and $G$ be graphs, $\pi:\Gamma\rightarrow G$ be a Perron-Frobenius homomorphism. For each path $l=v_0e_1v_1e_2\cdots e_nv_n$ in $G$, and for each vertex $w\in\pi^{-1}(v_0)$
    $$
    \left|\left\{\gamma:\ \gamma\text{ is a path in $\Gamma$ such that $s(\gamma)=w$ and $\pi(\gamma)=l$}\right\}\right|\le \delta_{l}^2.
    $$
\end{cor}

\begin{lem}
    Let $\pi:\Gamma\rightarrow G$ be a Perron-Frobenius homomorphism. For each directed edge $e$ in $\Gamma$
    $$
    \max\left\{\frac{d_{s(e)}}{d_{r(e)}},\frac{d_{r(e)}}{d_{s(e)}}\right\}\le \delta_{\pi(e)}.
    $$
\end{lem}
\begin{proof}
    By the definition of the Perron-Frobenius dimension data,
    \begin{align*}
        \frac{d_{s(e)}}{ d_{r(e)}}\le\frac{\sum_{\substack{f:w\stackrel{f} {\sim}r(e),\\ \pi(f)=\pi(e)}}d_w}{d_{r(e)}}=\frac{\delta_{\pi(e)}d_{r(e)}}{d_{r(e)}}=\delta_{\pi(e)}.
    \end{align*}
    The proof of $\frac{d_{r(e)}}{d_{s(e)}}\le \delta_{\pi(e)}$ is similar.
\end{proof}

\begin{cor}\label{bdd_ratio_cor}
    Let $\pi:\Gamma\rightarrow G$ be a Perron-Frobenius homomorphism. For each path $\gamma$ in $\Gamma$
    $$
    \max\left\{\frac{d_{s(\gamma)}}{d_{r(\gamma)}},\frac{d_{r(\gamma)}}{d_{s(\gamma)}}\right\}\le \delta_{\pi(\gamma)}.
    $$
\end{cor}

\subsection{Trivial 2-categories Associated to Graphs}
\begin{defn}
    Let $\Gamma$ be a graph. A pair $l^{\diamond}=(l^1,l^2)$ of paths in $\Gamma$ is called a \textit{bypass} if $s(l^1)=s(l^2)$ and $r(l^1)=r(l^2)$. We define the \textit{source} $s(l^{\diamond})$ and the \textit{range} $r(l^{\diamond})$ of a bypass $l^{\diamond}$ by
    $$
    s(l^{\diamond})=s(l^1)=s(l^2)\ \ \ \text{ and }\ \ \ r(l^{\diamond})=r(l^1)=r(l^2).
    $$
    If $l^1$ is a cycle and $l^2$ is a vertex, then we identify the bypass $l^{\diamond}$ with $l^1$.
\end{defn}

\begin{defn}\label{trivial bicat}
    Let $\Gamma=(V^\Gamma, E^\Gamma)$ be a graph and $d:V^\Gamma\rightarrow \mathbb{R}_{>0}$ be a Perron-Frobenius dimension data of some Perron-Frobenius homomorphism from $\Gamma$.
    We define the \textit{trivial $\Gamma$-2-category} $\mathcal{C}^\Gamma=\mathcal{C}^{\Gamma,d}$ as follows:
\begin{description}
    \item[Objects] The set of objects is the vertex set $V^\Gamma$.
    \item[1-morphisms] Given two vertices $v$ and $w$, the 1-morphisms from $v$ to $w$ are the paths from $v$ to $w$ in $\Gamma$.
    \item[2-morphisms] Given two paths $l^1$ and $l^2$, the $2$-morphism space $\Hom_{\mathcal{C}^{\Gamma}}(l^2\Rightarrow l^1)$ is the $1$-dimensional $\mathbb{C}$-vector space $\mathbb{C}l$ spanned by the bypass $l^{\diamond}=(l^1,l^2)$. The $2$-morphism spaces have norms given by 
    $$
    \|c\cdot l^{\diamond}\|=|c|.
    $$
    \item[Horizontal Composition] Given two paths $l^1$ and $l^3$ with $r(l^1)=s(l^3)$, their horizontal composition $l^1\otimes l^3$ is defined by
    $$
    l^1\otimes l^3=l^1l^3
    $$
    where the right hand side is the concatenation of $l^1$ and $l^3$. Given two bypasses $l_1^{\diamond}=(l^1,l^2)$ and $l_2^{\diamond}=(l^3,l^4)$ with $r(l_1^{\diamond})=s(l_2^{\diamond})$ we define their horizontal composition by
    $$
    l_1^{\diamond}\otimes l_2^{\diamond}=(l^1l^3,l^2l^4)
    $$
    and we extend this bilinearly to the horizontal composition of the $2$-morphisms.
    \item[Vertical Composition] The vertical composition of two bypasses $(l^1,l^2)$ and $(l^2,l^3)$ are defined by 
    $$
    (l^1,l^2)\circ(l^2,l^3)=(l^1,l^3)
    $$
    and we extend this bilinearly to the vertical composition of the $2$-morphisms.
\end{description}
The identity of a $1$-morphism $l$ is the bypass $(l,l)$. The unit $1$-morphism from a vertex $v$ to itself is the length-$0$ path $v$, i.e. the vertex. The associators and the unitors are the identity $2$-morphisms.
\begin{description}
    \item[$*$-Operation] We define the dagger operation $*:\Hom(l^2,l^1)\rightarrow \Hom(l^1,l^2)$ by
    $$
    [c\cdot(l^1,l^2)]^*=\overline{c}\cdot (l^2,l^1).
    $$
    where $\overline{c}$ is the complex conjugate of the coefficient $c$.
    \item[Dual Functor] The dual of a $1$-morphism $l$ is the reverse path $\overline{l}$ together with
    \begin{align*}
        \ev_{l}&=\sqrt{\frac{d_{s(l)}}{d_{r(l)}}}\cdot(r(l),\ \overline{l}l),&
        \coev_{l}&=\sqrt{\frac{d_{r(l)}}{d_{s(l)}}}(l\overline{l},\ s(l)).
    \end{align*}
    This choice of dual induces a contravariant dual functor $\overline{\ \cdot\ }$ on $\mathcal{C}^\Gamma$ given by 
    $$    
    \overline{c\cdot (l^1,l^2)}=c\cdot (\overline{l^2},\overline{l^1}),
    $$
    which reverses the horizontal compositions. The tensorator and the unitor of the dual functor are the identities.
\end{description}
This ends the definition. 
\end{defn}

\begin{thm}\label{C*-cat}
    The 2-category $\mathcal{C}^\Gamma$ in Definition \ref{trivial bicat} is an evaluable strictly pivotal C*-2-category. 
\end{thm}
\begin{proof}
    This is straightforward from the definition.
\end{proof}

\subsection{Planar Algebras Associated to Graphs}
Let $(\Gamma,d)$ be a graph with Perron-Frobenius dimension data. Let $l^{\diamond}=(l^1,l^2)$ be a bypass in $\Gamma$ given by $l^1=v_0e_1v_1e_2\cdots e_kv_k$ and $l^2=v_ne_nv_{n-1}e_{n-1}\cdots e_{k+1}v_k$ where $v_0=v_n$. Set 
\begin{align*}
    \mu(l^{\diamond})=d_{v_0}d_{v_k}\ \ \ \text{ and }\ \ \ \lambda(l^{\diamond})=\prod_{i=1}^n d_{v_i}.
\end{align*}
In particular, if $v_0$ is a length-$0$ path, i.e. a vertex, and $l^{\diamond}=(v_0,v_0)$ then $\mu(l^{\diamond})=(d_{v_0})^2$ and $\lambda(l^{\diamond})=1$. If $l$ is a loop, i.e. a length-$1$ path, based at $v_0$, then $\mu(l,v_0)=\mu(v_0,l)=(d_{v_0})^2$ and $\lambda(l,v_0)=\lambda(v_0,l)=d_{v_0}$.

Given a $\Gamma$-planar tangle $(T,\sigma)$ we define the rotation number $\Rot(R)$ of a region $R$ of $T$ as follows: 
\begin{enumerate}
    \item Double the strings of $T$ so that the boundary of $R$ is a disjoint union of simple closed piecewise smooth curves.
    \item Positively orient the region $R$. The orientation on $R$ induces the orientation on its boundary components. 
    \item Let $n_+(R)$ (resp. $n_-(R)$) be the number of positively (negatively) oriented boundary component of $R$.
    The rotation number $\Rot(R)$ is defined by 
    $$
    \Rot(R)=n_+(R)-n_-(R).
    $$
\end{enumerate}
For instance, if a region $R$ has the boundary components oriented as below, then $\Rot(R)=1-2=-1$.
$$
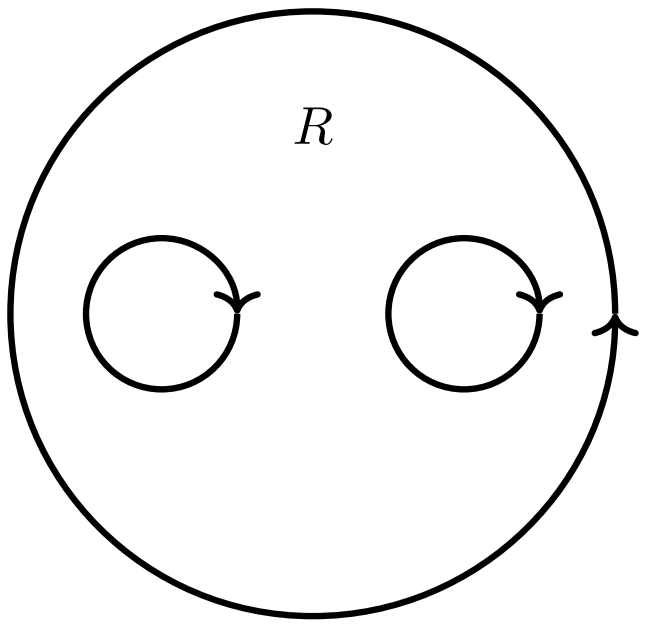
\begin{tikzpicture}
    \draw[very thick,->] (2,0) arc (0:360:2);
    \draw[very thick,->] (1.5,0) arc (360:0:.5);
    \draw[very thick,->] (-0.5,0) arc (360:0:.5);
    \draw (0,1) node[anchor=south]{$R$};
\end{tikzpicture}
$$
We define the \textit{rotation number} $\Rot(T)=\Rot(T,\sigma)$ of the $\Gamma$-planar tangle $(T,\sigma)$ by
$$
\Rot(T)=\prod_{R\in\mathfrak{R}_T} (d_{\sigma(R)})^{\Rot(R)}.
$$

\begin{defn}\label{trivialpa}
    Let $(\Gamma,d)$ be a graph with Perron-Frobenius dimension data. We define the \textit{trivial $\Gamma$-planar algebra} $\mathcal{G}(\Gamma)=\mathcal{G}(\Gamma,d)$ as follows:
    \begin{description}
        \item[Box Spaces] Let $l=v_0e_1v_1e_2\cdots e_nv_n$ be a cycle in $\Gamma$. Here, $v_n=v_0$. We define the $l$-box space $\mathcal{G}(\Gamma)_l$ by 
        $$
        \mathcal{G}(\Gamma)_l=\Hom_{\mathcal{C}^{\Gamma}}(v_0\Rightarrow l).
        $$
        \item[Tangle Action] Given a $\Gamma$-planar tangle $T$ we define the multilinear action $Z_T:\prod_{i}\mathcal{G}(\Gamma)_{l_i}\rightarrow \mathcal{G}(\Gamma)_{l_T}$ by
        \begin{equation}
            Z_T\left( (l_i)_i\right)=\left(\prod_i\sqrt{\frac{\mu(l_i)}{\lambda(l_i)}}\right)\frac{\Rot(T)}{\sqrt{\lambda(l_T)\mu(l_T)}}\ l_T.\label{tangle action}
        \end{equation}
        The proof that $Z_T$ is a tangle action will be given in Theorem \ref{gpathm}.   
        
    \end{description}
\end{defn}
\begin{rmk}\label{bypass identification}
    Let $l$ be a cycle as in Definition \ref{trivialpa}. For $0\le j\le n$ let 
    \begin{align*}
        l_j^1&=v_0e_1v_1e_2\cdots e_jv_j,\\
        l_j^2&=v_ne_nv_{n-1}e_{n-1}\cdots e_{j+1}v_j.
    \end{align*}
    We can identify $\Hom(l_j^2\Rightarrow l_j^1)$ with $\Hom(l_k^2\Rightarrow l_k^1)$ via the isomorphism
    \begin{eqnarray}
        \Hom(l_j^2,l_j^1)&\rightarrow& \Hom(l_k^2,l_k^1)\nonumber\\
        (l_j^1,l_j^2)&\mapsto& \sqrt{\frac{d_{v_j}}{d_{v_k}}}\cdot(l_k^1,l_k^2)\label{identification1}
    \end{eqnarray}
    In particular, we can identify $\mathcal{G}(\Gamma)_l$ with $\Hom(l_k^2\Rightarrow l_k^1)$ via the above isomorphism by setting $j=n$. 
    Note that (\ref{identification1}) is given by 
    \begin{eqnarray*}
        &\left[(l_j^1,l_j^2)\otimes \id_{v_je_{j+1}\cdots e_{k}v_k}\right]\circ\left[\id_{l_k^2}\otimes \coev_{v_ke_{k}\cdots e_{j+1}v_j}\right],& j\le k,\\
        &\left[\id_{l_k^1}\otimes \ev_{v_je_{j}\cdots e_{k+1}v_k}\right]\circ\left[(l_j^1,l_j^2)\otimes \id_{v_je_{j}\cdots e_{k+1}v_k}\right],& j\ge k.
    \end{eqnarray*}
    Note also that the tangle action (\ref{tangle action}) is independent of the choice of the representative. Indeed, for $l_j^{\diamond}=(l_j^1,l_j^2)$
    \begin{align*}
        \sqrt{\frac{\mu\left(l_j^{\diamond}\right)}{\lambda\left(l_j^{\diamond}\right)}}=\sqrt{\frac{d_{v_j}}{d_{v_k}}}\sqrt{\frac{\mu\left(l_k^{\diamond}\right)}{\lambda\left(l_k^{\diamond}\right)}}.
    \end{align*}
    Thus, altering the choice of an input bypass does not change the result. Furthermore,
    \begin{align*}
        \frac{\Rot(T)}{\sqrt{\lambda\left((l_T)_j^{\diamond}\right)\mu\left((l_T)_j^{\diamond}\right)}}\ (l_T)_j^{\diamond}
        &=\left(\sqrt{\frac{d_{v_k}}{d_{v_j}}}\frac{\Rot(T)}{\sqrt{\lambda\left((l_T)_k^{\diamond}\right)\mu\left((l_T)_k^{\diamond}\right)}}\right) \left( \sqrt{\frac{d_{v_j}}{d_{v_k}}}(l_T)_k^{\diamond}\right)\\
        &=\frac{\Rot(T)}{\sqrt{\lambda\left((l_T)_k^{\diamond}\right)\mu\left((l_T)_k^{\diamond}\right)}}\ (l_T)_k^{\diamond}.
    \end{align*}
    Thus, altering the choice of the output bypass does not affect the result either.
\end{rmk}

\begin{lem}[{\cite[Theorem 3.12.5]{Jon19}}]
Let $S,T_1,T_2$ be $\Gamma$-planar tangles satisfying $S=T_1\circ T_2$. Then
\begin{equation}\label{rotformula}
\Rot(S)=\frac{\Rot(T_1)\Rot(T_2)}{\lambda(l_{T_2})}.
\end{equation}
\end{lem}
\begin{proof}
    Let $R_S$ be a region of $S$ and let $\{R_{1,1},\cdots R_{1,n_1}\}$ and $\{R_{2,1},\cdots, R_{2,n_2}\}$ be the collection of the regions of $T_1$ and $T_2$ that are contained in $R_S$, respectively. Then either 1) the boundary $\partial{D_{T_2}}$ of the output disk $D_{T_2}$ is entirely contained in $R_S$, or 2) there are intervals $I_1,I_2,\cdots, I_m$ of the output disk $D_{T_2}$ of $T_2$ such that 
    $$
    R_S=\bigcup_{i=1}^{n_1}R_{1,i}\ \cup\  \bigcup_{j=1}^{n_2}R_{2,j}\ \cup\ \bigcup_{k=1}^m I_k.
    $$ 
    
    In case 1), we have $\lambda(l_{T_2})=1$ and $R_S$ is simply a union of some regions $R_1$ of $T_1$ and $R_2$ of $T_2$ and the boundary $\partial D_{T_2}$ of $D_{T_2}$. Note that $\partial D_{T_2}$ has contribution of $-1$ and $+1$ in $\Rot(R_1)$ and $\Rot(R_2)$, respectively. Thus, $\partial D_{T_2}$ has no contribution in $\Rot(T_1)\Rot(T_2)$. Thus, we have (\ref{rotformula}). 
    
    In case 2), note that $R_S$, and all the regions $R_{1,i}$ and $R_{2,j}$ are labeled with the same vertex. We claim that
    $$
    \Rot(R_S)=\sum_{i=1}^{n_1}\Rot(R_{1,i})+\sum_{j=1}^{n_2}\Rot(R_{2,j})-m.
    $$
    Note that the rotation number of a region $R$ with piecewise smooth boundary with $n$ junction points can be computed as
    $$
    \Rot(R)=\frac{1}{2\pi}\int_{\partial R}d\theta+\frac{1}{2\pi}\sum_{i=1}^n \theta_i
    $$
    where $\theta_i$ is the angle between the left and the right hand limits of the tangent vector at the $i$-th junction point. For simplicity we assume that all the endpoints of $I_k$ are junction points of $\partial R_S$ by allowing the angle at the junction points to be equal to $0$.
    Suppose $R_{1,i}$ and $R_{2,j}$ can be glued via adding $I_k$ as in the figure below. Gluing these two regions replaces the angles $\theta_{1,1}+\theta_{2,1}$ and $\theta_{1,2}+\theta_{2,2}$ at the endpoints of $I_k$ by $\theta_{1,1}+\theta_{2,1}-\pi$ and $\theta_{1,2}+\theta_{2,2}-\pi$, respectively. Thus, each interval $I_k$ contained in $R_S$ contributes $\frac{-\pi-\pi}{2\pi}=-1$ to the rotation number $\Rot(R_S)$ of $R_S$. Moreover, the rotation number is preserved under smoothening isotopy. Thus, we have (\ref{rotformula}).
    
    $$
    \begin{tikzpicture}
	\begin{pgfonlayer}{nodelayer}
		\node [style=none] (0) at (-6, -2) {};
		\node [style=none] (1) at (6, -2) {};
		\node [style=none] (2) at (-2, 0.25) {};
		\node [style=none] (3) at (2, 0.25) {};
		\node [style=none] (4) at (-2.75, 2.5) {};
		\node [style=none] (6) at (2.75, 2.5) {};
		\node [style=none] (7) at (-2.5, -1) {};
		\node [style=none] (8) at (2.5, -1) {};
		\node [style=none] (9) at (-6, -0.75) {};
		\node [style=none] (10) at (0, 0.75) {};
		\node [style=none] (11) at (6, -0.75) {};
		\node [style=none] (12) at (-2.75, 1) {};
		\node [style=none] (13) at (2.75, 1) {};
		\node [style=none] (14) at (-1.5, 1) {};
		\node [style=none] (15) at (1.5, 1) {};
		\node [style=none] (16) at (-1.25, -0.5) {};
		\node [style=none] (17) at (1.25, -0.5) {};
		\node [style=none] (18) at (-3, -1) {};
		\node [style=none] (19) at (3, -1) {};
	\end{pgfonlayer}
	\begin{pgfonlayer}{edgelayer}
		\draw [ultra thick,bend left=45] (0.center) to (1.center);
		\draw [very thick,in=135, out=-90] (4.center) to (2.center);
		\draw [very thick,in=45, out=-75, looseness=0.75] (6.center) to (3.center);
		\draw [very thick,bend left=15] (7.center) to (2.center);
		\draw [very thick,bend left=15] (3.center) to (8.center);
		\draw[dashed] (9.center) to (-1,.55);
		\draw[dashed] (1,.55) to (11.center);
		\draw[dashed] (14.center) to (18.center);
		\draw[dashed] (12.center) to (16.center);
		\draw[dashed] (15.center) to (19.center);
		\draw[dashed] (13.center) to (17.center);
  \draw (0,-1) node[anchor=center]{\large $r_{2,j}$};
  \draw (0,1.5) node[anchor=center]{\large $r_{1,i}$};
  \draw (0,0) node[anchor=center]{\large $I_k$};
  \draw (-1.3,0) node[anchor=center]{\large $\theta_{1,1}$};
  \draw (-3.1,-.5) node[anchor=center]{\large $\theta_{2,1}$};
  \draw (2.7,.4) node[anchor=center]{\large $\theta_{1,2}$};
  \draw (1.3,.75) node[anchor=center]{\large $\theta_{2,2}$};
  \draw (4,-1.5) node[anchor=center]{\large $T_2$};
  \draw (4,.5) node[anchor=center]{\large $T_1$};
	\end{pgfonlayer}
\end{tikzpicture}

    $$
\end{proof}

\begin{thm}[{\cite[Theorem 3.12.5]{Jon19}}]\label{gpathm}
    The map (\ref{tangle action}) is a planar tangle action.
\end{thm}
\begin{proof}
    The formula (\ref{tangle action}) only depends on the combinatorial data of the tangle. Hence, it is invariant under the orientation preserving diffeomorphism.
    Let $S,T_1,T_2$ be $\Gamma$-planar tangles satisfying $S=T_1\circ T_2$. Then
    \begin{align*}
        &Z_{T_1}(Z_{T_2}(l_1, \cdots , l_{n}), l_{n+1},\cdots, l_m)=Z_{T_1}\left(\prod_{i=1}^n \sqrt{\frac{\mu(l_i)}{\lambda(l_i)}}\cdot\frac{\Rot(T_2)}{\sqrt{\lambda(l_{T_2})\mu(l_{T_2})}}\ l_{T_2},
        \ l_{n+1}, \cdots, l_m\right)\\
        &=\prod_{i=1}^n \sqrt{\frac{\mu(l_i)}{\lambda(l_i)}}\cdot\frac{\Rot(T_2)}{\sqrt{\lambda(l_{T_2})\mu(l_{T_2})}}\cdot\prod_{i=n+1}^m \sqrt{\frac{\mu(l_i)}{\lambda(l_i)}}\cdot\sqrt{\frac{\mu(l_{T_2})}{\lambda(l_{T_2})}}\cdot\frac{\Rot(T_1)}{\sqrt{\lambda(l_{T_1})\mu(l_{T_1})}}\ l_{T_1}\\
        &=\prod_{i=1}^m \sqrt{\frac{\mu(l_i)}{\lambda(l_i)}}\cdot\frac{\frac{\Rot(T_1)\Rot(T_2)}{\lambda(l_{T_2})}}{\sqrt{\lambda(l_{S})\mu(l_{S})}}\ l_{S}=\prod_{i=1}^m \sqrt{\frac{\mu(l_i)}{\lambda(l_i)}}\cdot\frac{\Rot(S)}{\sqrt{\lambda(l_{S})\mu(l_{S})}}\ l_{S}=Z_S(l_1, \cdots, l_m).
    \end{align*}
    Therefore, (\ref{tangle action}) is a tangle action.
\end{proof}

\begin{cor}\label{matrix units}
    Let us identify $\mathcal{G}(\Gamma)_{l^1,l^2}=\mathbb{C}(l^1,l^2)$ as in Remark \ref{bypass identification}. Then from \eqref{tangle action} we obtain the following:
    \begin{enumerate}
        \item $
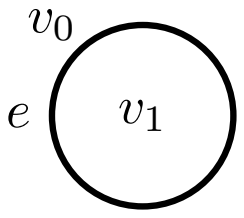
\begin{tikzpicture}
    \draw[very thick] (0,0) circle (.6);
    \draw[very thick] (-0.6,0) node[anchor=east]{$e$};
    \draw[very thick] (0,0) node[anchor=center]{$v_1$};
    \draw[very thick] (-0.6,0.6) node[anchor=center]{$v_0$};
\end{tikzpicture}= \frac{d_{v_1}}{d_{v_0}}$. In particular, $\mathcal{G}(\Gamma)$ is not spherical in general.
        \item The multiplicative identity of $\mathcal{G}(\Gamma)_{l^1,l^1}$ is $(l^1,l^1)$.
        \item For $(l^1,l^4)\in\mathcal{G}(\Gamma)_{l^1,l^4}$ and $(l^2,l^3)\in\mathcal{G}(\Gamma)_{l^2,l^3}$ we have $(l^1,l^4)\otimes (l^2,l^3)=(l^1l^2,l^4l^3)$.
        \item For $(l^1,l^2)\in\mathcal{G}(\Gamma)_{l^1,l^2}$ and $(l^2,l^3)\in\mathcal{G}(\Gamma)_{l^2,l^3}$ we have $(l^1,l^2)(l^2,l^3)=(l^1,l^3)$.
    \end{enumerate}
\end{cor}

From Theorem \ref{C*-cat} we obtain the following corollary:
\begin{cor}
    The planar algebra $\mathcal{G}(\Gamma)$ is a C*-planar algebra.
\end{cor}

\subsection{Planar Algebras Associated to Graph Homomorphisms}

Let $G$ and $\Gamma$ be graphs, $\pi:\Gamma\rightarrow G$ be a Perron-Frobenius homomorphism. For a pair of vertices $v,w\in V^\Gamma$ and a bypass $l^{\diamond}=(l^1,l^2)$ in $G$ such that $s(l^{\diamond})=\pi(v)$ and $r(l^{\diamond})=\pi(w)$, we define the vector space $\mathcal{G}(\pi)_{l^1,l^2,v,w}=\mathcal{G}(\pi,\delta, d)_{l^1,l^2,v,w}$ by
\begin{equation}
\mathcal{G}(\pi)_{l^1,l^2,v,w}=\bigoplus_{\substack{\gamma^2: s(\gamma^2)=v, r(\gamma^2)=w,\\ \pi(\gamma^2)=l^2}}\bigoplus_{\substack{\gamma^1: s(\gamma^1)=v, r(\gamma^1)=w,\\ \pi(\gamma^1)=l^1}}\Hom_{\mathcal{C}^{\Gamma}}\left(\gamma^2\Rightarrow \gamma^1\right).\label{vw}
\end{equation}
\begin{prop}
    The direct sums in \eqref{vw} are finite and
        \begin{equation}\label{dimbound}
            \dim\mathcal{G}(\pi)_{l^1,l^2,v,w}\le \delta_{l^1\overline{l^2}}^2.
        \end{equation}
\end{prop}
\begin{proof}
    Corollary \ref{bdd_deg_cor} implies that the number of the direct summand is finite and the dimension of $\mathcal{G}(\pi)_{l^1,l^2,v,w}$ satisfy (\ref{dimbound})
\end{proof}
By the above proposition, we have the following matrix representation for the elements $x\in\mathcal{G}(\pi)_{l^1,l^2,v,w}$.
\begin{align*}
    \begin{array}{lcccr}
        x=\displaystyle\bigoplus_{\substack{\gamma^{\diamond}: s\left(\gamma^{\diamond}\right)=v, r\left(\gamma^{\diamond}\right)=w,\\ \pi\left(\gamma^{\diamond}\right)=l^{\diamond}}}x_{\gamma}\cdot\gamma^{\diamond} &&\longleftrightarrow& &(x_{\gamma})_{\gamma^1,\gamma^2}.
    \end{array}
\end{align*}
\begin{defn}
   For each $i=1,2$ let $\mathcal{H}_{l^i,v,w}=\bigoplus_{\substack{\gamma^i:s(\gamma^i)=v,r(\gamma^i)=w\\
    \pi(\gamma^i)=l^i}}\mathbb{C}\gamma^i$ be a finite dimensional Hilbert space having $\{\gamma^i\}$ as an orthonormal basis, and regard $x$ as a linear operator
    $\mathcal{H}_{l^2,v,w}\rightarrow \mathcal{H}_{l^1,v,w}$, whose $(\gamma^1,\gamma^2)$-entry is $x_\gamma$. We define $\|x\|$ as the operator norm of this map. We define $*:\mathcal{G}(\pi)_{l^1,l^2,v,w}\rightarrow \mathcal{G}(\pi)_{l^2,l^1,v,w}$ by $\left(x_{\gamma}\right)_{\gamma^1,\gamma^2}^*=\left(\overline{x_{\gamma}}\right)_{\gamma^2,\gamma^1}$, i.e. the adjoint of $x$ as a linear operator $\mathcal{H}_{l^2,v,w}\rightarrow \mathcal{H}_{l^1,v,w}$.
\end{defn}
\begin{lem}
    Let $x\in \mathcal{G}(\pi)_{l^1,l^2,v,w}$ and $x_{\gamma^1,\gamma^2}\in\mathbb{C}$ be the coefficient of the bypass $(\gamma^1,\gamma^2)$ in $x$. Then 
    \begin{eqnarray}
        |x_{\gamma^1,\gamma^2}|\le \|x\|\ \text{ for all }(\gamma^1,\gamma^2),&\text{ and }\ &\|x\|\le \delta_{l^1\overline{l^2}}^2 \sup_{(\gamma^1,\gamma^2)}|x_{\gamma^1,\gamma^2}|\label{bilip}
    \end{eqnarray}
    where the supremum is taken over $(\gamma^1,\gamma^2)\in \pi^{-1}(l^1,l^2)$ such that $s(\gamma^1)=v,\ r(\gamma^1)=w$.
\end{lem}
\begin{proof}
    Let $\xi$ be the standard unit vector in the summand $\mathbb{C}\gamma^2\subseteq \mathcal{H}_{l^2,v,w}$.
    $$
    |x_{\gamma^1,\gamma^2}|\|\xi\|=\|x_{\gamma^1,\gamma^2}(\gamma^1,\gamma^2)\xi\|\le\|x\xi\|\le \|x\|\|\xi\|. 
    $$
    The first identity follows from the fact that $(\gamma^1,\gamma^2)|_{\mathbb{C}\gamma^2}$ is an isometry.
    This proves the first inequality in (\ref{bilip}). 

    Next, we show the second inequality. Let $c=\sup_{(\gamma^1,\gamma^2)}|x_{\gamma^1,\gamma^2}|$. By the triangle inequality and (\ref{dimbound})
    \begin{align*}
        &\|x\|\le \sum_{(\gamma^1,\gamma^2)}\|x_{\gamma^1,\gamma^2}(\gamma^1,\gamma^2)\|=\sum_{(\gamma^1,\gamma^2)}|x_{\gamma^1,\gamma^2}|\le \sum_{(\gamma^1,\gamma^2)}c\le\delta_{l^1\overline{l^2}}^2c.\qedhere 
    \end{align*}
\end{proof}
For a bypass $l^{\diamond}=(l^1,l^2)$, define the vector space $\mathcal{G}(\pi)_{l^1,l^2}$ by
$$
\mathcal{G}(\pi)_{l^1,l^2}=\left\{(x_{v,w})_{v,w}\in\prod_{\substack{v\in \pi^{-1}(s(l^{\diamond})),\\w\in \pi^{-1}(r(l^{\diamond}))}}\mathcal{G}(\pi)_{l^1,l^2,v,w}:\ \sup_{\substack{v\in \pi^{-1}(s(l^{\diamond})),\\w\in \pi^{-1}(r(l^{\diamond}))}}\|x_{v,w}\|_{\mathcal{G}(\pi)_{l^1,l^2,v,w}}<\infty\right\}
$$
where $\mathcal{G}(\pi)_{l^1,l^2,v,w}$ in the above direct product is $0$ if there is no bypass $\gamma^{\diamond}=(\gamma^1,\gamma^2)\in\pi^{-1}(l^1,l^2)$ such that $s(\gamma^{\diamond})=v$ and $r(\gamma^{\diamond})=w$.

\begin{defn}\label{hilbert}
    For $i=1,2$ let $\mathcal{H}_{l^i}=\bigoplus_{\substack{v\in \pi^{-1}(s(l^i)),\\w\in \pi^{-1}(r(l^i))}}\mathcal{H}_{l^i,v,w}=\bigoplus\limits_{\gamma^i\in\pi^{-1}(l^i)}\mathbb{C}\gamma^i$. 
    The norm $\|x \|_{\mathcal{G}(\pi)_{l^1,l^2}}$ of $x\in \mathcal{G}(\pi)_{l^1,l^2}$ is defined by
    \begin{equation}
    \|(x_{v,w})_{v,w} \|_{\mathcal{G}(\pi)_{l^1,l^2}}=\sup_{\substack{v\in \pi^{-1}(s(l^1)),\\w\in \pi^{-1}(r(l^1))}}\|x_{v,w}\|_{\mathcal{G}(\pi)_{l^1,l^2,v,w}}.\label{supnorm}
    \end{equation}
    For $x=(x_{v,w})_{v,w}\in\mathcal{G}(\pi)_{l^1,l^2}$ we define $x^*$ by
    $$
    x^*=(x_{v,w}^*)_{v,w}\in\mathcal{G}(\pi)_{l^2,l^1}.
    $$
    Note that the norm $\|x\|$ and the adjoint $x^*$ coincide with their counterparts for a linear operator $\mathcal{H}_{l^2}\rightarrow \mathcal{H}_{l^1}$ induced by $x$.
\end{defn}

\begin{prop}\label{banach}
    The vector space $\mathcal{G}(\pi)_{l^1,l^2}$ is a Banach space with respect to the norm $\|\cdot \|_{\mathcal{G}(\pi)_{l^1,l^2}}$.
\end{prop}

The Banach space $\mathcal{G}(\pi)_{l^1,l^2}$ can be viewed as a linear subspace of 
$$
\prod_{(\gamma^1,\gamma^2)\in\pi^{-1}(l^1,l^2)}\Hom_{\mathcal{C}^\Gamma}(\gamma^2\Rightarrow \gamma^1).
$$
Thus, we can also write the element $x\in \mathcal{G}(\pi)_{l^1,l^2}$ as
$$
x=(x_{\gamma^1,\gamma^2})_{\gamma^1,\gamma^2}
$$
where $x_{\gamma^1,\gamma^2}\in \mathbb{C}$ is the coefficient of $(\gamma^1,\gamma^2)\in\pi^{-1}(l^1,l^2)$.

\begin{prop}\label{banach iso}
    Let $l_1^{\diamond}=(l_1^1,l_1^2)$ and $l_2^{\diamond}=(l_2^1,l_2^2)$ be a pair of bypasses in $G$ such that $l_1^1\overline{l_1^2}=l_2^1\overline{l_2^2}$. Define the map $\psi_{l_1^{\diamond},l_2^{\diamond}}:\mathcal{G}(\pi)_{l_1^1,l_1^2}\rightarrow \mathcal{G}(\pi)_{l_2^1,l_2^2}$ by
    \begin{align}\label{identification2}
        \psi_{l_1^{\diamond},l_2^{\diamond}}(x)_{\gamma_2^1,\gamma_2^2}&=\sqrt{\frac{d_{r(\gamma_1)}}{d_{r(\gamma_2)}}}x_{\gamma_1^1,\gamma_1^2}
        &\text{for }\gamma_2^{\diamond}=(\gamma_2^{1},\gamma_2^2)\in\pi^{-1}(l_2^{\diamond}).
    \end{align}
    where $\gamma_1^{\diamond}=(\gamma_1^1,\gamma_1^2)\in \pi^{-1}(l_1^{\diamond})$ is the unique bypass satisfying $\gamma_1^1\overline{\gamma_1^2}=\gamma_2^1\overline{\gamma_2^2}$. Then $\psi_{l_1^{\diamond},l_2^{\diamond}}$ is an isomorphism of Banach spaces, in the sense that both $\psi_{l_1^{\diamond},l_2^{\diamond}}$ and $\psi_{l_1^{\diamond},l_2^{\diamond}}^{-1}$ are bounded. Therefore, $\mathcal{G}(\pi)_{l_1^1,l_1^2}\cong\mathcal{G}(\pi)_{l_2^1,l_2^2}$ as vector spaces.
\end{prop}
\begin{proof}
    It suffices to consider the case where $l_2^{\diamond}=(l_1^1\overline{l_1^2},s(l_1))$. Let $l_2^1=l_1^1\overline{l_1^2}$. We first show that $\psi_{l_1^{\diamond},l_2^{\diamond}}$ is bounded. By the first inequality of (\ref{bilip}) and Corollary \ref{bdd_ratio_cor} 
    \begin{align*}
        \left|\psi_{l_1^{\diamond},l_2^{\diamond}}(x)_{\gamma_2^1,\gamma_2^2}\right|=\sqrt{\frac{d_{r(\gamma_1^1)}}{d_{r(\gamma_2^1)}}}\left|x_{\gamma_1^1,\gamma_1^2}\right|\le \sqrt{\frac{d_{r(\gamma_1^{\diamond})}}{d_{r(\gamma_2^{\diamond})}}}\left\|x_{s(\gamma_1^{\diamond}),r(\gamma_1^{\diamond})}\right\|\le \sqrt{\delta_{l_1^2}}\|x\|.
    \end{align*}
    Therefore, by the second inequality of  \eqref{bilip} and the above, for any $v\in \pi^{-1}(s(l_2))=\pi^{-1}(r(l_2))$
    $$
    \|\psi_{l_1^{\diamond},l_2^{\diamond}}(x)_{v,v}\|\le \delta_{l_2^1}^2\sup_{\substack{\gamma_2^{\diamond}:s(\gamma_2^1)=r(\gamma_2^1)=v,\\ \pi(\gamma_2^1)=l_2^1}}|\psi_{l_1^{\diamond},l_2^{\diamond}}(x)_{\gamma_2}|\le  \delta_{l_2^1}^2\sqrt{\delta_{l_1^2}}\|x\|.
    $$
    Thus,
    $$
    \|\psi_{l_1^{\diamond},l_2^{\diamond}}(x)\|=\sup_{v\in \pi^{-1}(s(l_2))}\|\psi_{l_1^{\diamond},l_2^{\diamond}}(x)_{v,v}\|\le\delta_{l^1\overline{l^2}}^2\sqrt{\delta_{l_1^2}}\|x\|.
    $$
    The proof for the boundedness of $\psi_{l_1^{\diamond},l_2^{\diamond}}^{-1}$ is similar.
\end{proof}

\begin{defn}
    Let $\Gamma, G$ be  graphs and $\pi:\Gamma\rightarrow G$ be a graph homomorphism. Given a $G$-planar tangle $(T,\sigma)$, a \textit{$\Gamma$-state} $\widetilde{\sigma}$ on $(T,\sigma)$ is a $\Gamma$-state on the tangle $T$ that lifts $\sigma$ to $\Gamma$, i.e. $\pi\circ\widetilde{\sigma}=\sigma$.
\end{defn}

\begin{defn}\label{pushforward}
    Let $\pi:\Gamma\rightarrow G$ be a Perron-Frobenius homomorphism. The $G$-planar algebra $\mathcal{G}(\pi)$ is defined as follows:
    \begin{description}
        \item[Box Spaces] For a cycle $l$ in $G$ the $l$-box space of $\mathcal{G}(\pi)$ is $\mathcal{G}(\pi)_{l,s(l)}$.
        \item[Tangle Action] For a $G$-tangle $(T,\sigma)$ the tangle action $Z_{T,\sigma}$ is defined by
        \begin{equation}
            Z_{T,\sigma}\left(\ (x_i)_{1\le i\le n}\ \right)
            =\sum_{\substack{
            \widetilde{\sigma}: \Gamma\text{-state on }(T,\sigma)
            }}
            Z_{T,\widetilde{\sigma}}\left(\ \left( (x_i)_{l_i(T,\widetilde{\sigma})}\right)_{1\le i\le n}\ \right)\label{tangle action2}
        \end{equation}        
        where $l_i(T,\widetilde{\sigma})$ is the cycle obtained by reading the labels of $\widetilde{\sigma}$ around the input disk $D_i$.
    \end{description}
\end{defn}
The summation above is taken entrywise in $\prod_{v\in\pi^{-1}(s(l))} \mathcal{G}(\pi)_{l,v,v,v}$  where $l=l_{T,\sigma}$. Note that for each vertex $v\in \pi^{-1}(s(l))$ the number of summands of the $v$-entry of (\ref{tangle action2}) is bounded above by Corollary \ref{bdd_deg_cor}. Indeed, we can choose a smooth path in the tangle $T$ that intersects all the strings transversally, does not inetersect the boundary of the disks, and has both endpoints in the region whose closure contains the marked interval of the output disk. Reading the label along this smooth path gives a path in the graph $G$. Corollary \ref{bdd_deg_cor} gives an upper bound of the number of the lifts of this path. This bound is greater than the number of possible $\Gamma$-states. Therefore, the summation in (\ref{tangle action2}) is well-defined as an operation in $\prod_{v\in\pi^{-1}(s(l))} \mathcal{G}(\pi)_{l,v,v,v}$.
\begin{thm}
    The planar algebra $\mathcal{G}(\pi)$ in Definition \ref{pushforward} is a $G$-C*-planar algebra.
\end{thm}
\begin{proof}
    First, we show the actions (\ref{tangle action2}) for the fundamental tangles in Proposition \ref{gentangle} are well-defined. Next, we show that the tangle action (\ref{tangle action2}) is well-defined. Lastly, we show that $\mathcal{G}(\pi)$ is a $G$-C*-planar algebra.

    For the first assertion, we need to show that the outcomes of the tangle operation have finite norm.
    \begin{description}
        \item[Empty Tangle] The empty tangle in $\mathcal{G}(\pi)$ corresponds to $((p,p))_{p\in\pi^{-1}(v)}$, which has norm $1$ when $\pi^{-1}(v)\ne\varnothing$ and $0$ otherwise.
        \item[Identity Tangle] The identity tangle in $\mathcal{G}(\pi)$ corresponds to $((\xi,\xi))_{\xi\in\pi^{-1}(e)}$, which has norm $1$ when $\pi^{-1}(e)\ne\varnothing$ and $0$ otherwise.
        \item[Multiplication] We consider the multiplication of $x=(x_{v,w})_{v,w}\in\mathcal{G}(\pi)_{l^1,l^2}$ and $y=(y_{v,w})_{v,w}\in\mathcal{G}(\pi)_{l^2,l^3}$. The tangle action (\ref{tangle action2}) for the multiplication tangle is given by 
        $$
        xy=(x_{v,w}y_{v,w})_{v,w}.
        $$
        Therefore, $\|xy\|\le \|x\|\|y\|$. This also shows the submutliplicativity.
        \item[Tensor product]
        The tensor product of two elements $x\in\mathcal{G}(\pi)_{l^1,l^4}$ and $y\in\mathcal{G}(\pi)_{l^2,l^3}$ can be viewed as
        $$
        x\otimes y= (x\otimes\id_{l^2})(\id_{l^4}\otimes y).
        $$
        Thus, 
        $$
        \|x\otimes y\|= \|(x\otimes\id_{l^2})(\id_{l^4}\otimes y)\|\le \|x\otimes\id_{l^2}\|\|\id_{l^4}\otimes y\|.
        $$
        Hence, it suffices to show that the norm of $x\otimes\id_{l^2}$ and $\id_{l^4}\otimes y$ are bounded. 
        Observe that for $x=(x_{v_0,v_1})_{v_0,v_1}\in \mathcal{G}(\pi)_{l^1,l^4}$, $(x\otimes \id_{l^2})_{v_0,v_2}$ is a block diagonal matrix having $x_{v_0,v_1}$ as diagonal blocks with multiplicity $\left|\{\gamma^2:\text{ $\gamma^2$ is a path from $v_1$ to $v_2$ in $\Gamma$, } \pi(\gamma^2)=l^2 \}\right|$ and the norm of $(x\otimes \id_{l^2})_{v_0,v_2}$ is the supremum of $\|x_{v_0,v_1}\|$ over those with nonzero multiplicity.
        Therefore, 
        $$
        \|x\|=\sup_{v_0,v_1}\|x_{v_0,v_1}\|=\sup_{v_0,v_1, \gamma^2}\|(x_{v_0,v_1}\otimes\id_{\gamma^2})\|=\sup_{v_0,v_2}\|(x\otimes\id_{l^2})_{v_0,v_2}\|=\|x\otimes\id_{l^2}\|
        $$
        where $v_0\in \pi^{-1}(s(l^1))$, $v_1\in\pi^{-1}(r(l^1))$, $\gamma^2\in \pi^{-1}(l^2)$ with $s(\gamma^2)=v_1$, $v_2\in \pi^{-1}(r(l^2))$. 
        A similar argument shows the boundedness of $\id_{l^4}\otimes y$.
    \end{description}

    Next, we show that (\ref{tangle action2}) satisfy the axioms of the tangle action. The formula (\ref{tangle action2}) only depends on the combinatorial structure of a $G$-tangle $(T,\sigma)$. This structure in invariant under the orientation preserving diffeomorphism. Thus, $Z_{T,\sigma}$ is invariant under the orientation preserving diffeomorphism. 

    Let $(T_1,\sigma_1)$ and $(T_2,\sigma_2)$ be $G$-planar tangles with $\mathfrak{D}_{T_1}=\{D_i\}_{i=1}^{n-1}\cup\{D_{T_2}\}$ and $\mathfrak{D}_{T_2}=\{D_i\}_{i=n}^m$ such that $(T_1,\sigma_1)\circ_{D_{T_2}}(T_2,\sigma_2)\ (=(T,\sigma))$ is defined. Then for $x_i\in\mathcal{G}(\pi)_{l_i}$
    \begin{align*}
        &Z_{T_1,\sigma_1}(x_1,\cdots , x_{n-1},Z_{T_2,\sigma_2}(x_n,\cdots, x_m))\\
        \\
        &=\sum_{\substack{\widetilde{\sigma}_1:\Gamma\text{-state on }(T_1,\sigma_1)
        }}\sum_{\substack{\widetilde{\sigma}_2:\Gamma\text{-state on }(T_2,\sigma_2),\\ l_{(T_2,\widetilde{\sigma_2)}}=l_{n}(T_1,\widetilde{\sigma}_1)}}Z_{(T_1,\widetilde{\sigma}_1)}\left(\left((x_i)_{l_i(T_1,\widetilde{\sigma_1})}\right)_{1\le i\le n-1},
        Z_{(T_2,\widetilde{\sigma}_2)}\left(\left((x_j)_{l_j(T_2,\widetilde{\sigma}_2)}\right)_{n\le j\le m}\right) \right)\\
        \\
        &=\sum_{\substack{\widetilde{\sigma}:\Gamma\text{-state on }(T,\sigma)
        }}Z_{(T,\widetilde{\sigma})}\left(\left((x_i)_{l_i(T,\widetilde{\sigma})}\right)_{1\le i\le m} \right)
        =Z_{T,\sigma}(x_1,\cdots , x_{n-1},x_n,\cdots, x_m).
    \end{align*}
    This result together with Proposition \ref{gentangle} and the first assertion implies that the norm of the output of the tangle action is bounded.

    Lastly, we show that $\mathcal{G}(\pi)$ is a $G$-C*-planar algebra. Let $(T,\sigma)$ be a $G$-planar tangle $\Theta:D_T\rightarrow \Theta(D_T)$ be an orientation-reversing diffeomorphism. Then 
    \begin{align*}
        &Z_{\Theta(T,\sigma)}\left(\left( x_i^*\right)_{1\le i\le n} \right)
        =\sum_{\substack{\widetilde{\sigma}: \Gamma\text{-state on }(T,\sigma),
        }}Z_{(\Theta(T),\widetilde{\sigma}\Theta^{-1})}\left(\left( (x_i^*)_{l_i(\Theta(T),\widetilde{\sigma}\Theta^{-1})}\right)_{1\le i\le n}\right)\\
        &=\sum_{\substack{\widetilde{\sigma}: \Gamma\text{-state on }(T,\sigma)
        }}Z_{(T,\widetilde{\sigma})}\left(\left( (x_i)_{l_i(T,\widetilde{\sigma})}\right)_{1\le i\le n} \right)^*
        =\left[Z_{T,\sigma}\left(\left( x_i\right)_{1\le i\le n}\right)\right]^*.
    \end{align*}
    Thus, $\mathcal{G}(\pi)$ is a $G$-planar $*$-algebra. Submulitiplicativity is already proved above. We have completeness by Proposition \ref{banach}. The other axioms of $G$-C*-planar algebra follow from Proposition \ref{banach iso} and the representation of $\mathcal{G}(\pi)_{l^1.l^2}$. on Hilbert spaces $\mathcal{H}_{l^i}$ as in Definition \ref{hilbert}.
\end{proof}

\begin{thm}\label{motivating thm}
    Let $\pi:\Gamma\rightarrow G$ be a Perron-Frobenius homomorphism, and $\mathcal{P}$ be a $G$-planar $*$-algebra. Suppose $\mathcal{P}$ is either evaluable or finite dimensional.
    If $\mathcal{P}$ admits an $*$-embedding into $\mathcal{G}(\pi)$, then $\mathcal{P}$ is a $G$-C*-planar algebra.
\end{thm}
\begin{proof}
    For convenience, assume that $\mathcal{P}\subseteq\mathcal{G}(\pi)$.
    Let $y\in\mathcal{P}_{l^1,l^2}$. We claim that $y^*y=x^*x$ for some $x\in \mathcal{P}_{l^2,l^2}$. Since $\mathcal{G}(\pi)$ is a C*-planar algebra, there is $x=(y^*y)^{1/2}\in \mathcal{G}(\pi)_{l^2,l^2}$. Since $y^*y\in\mathcal{P}_{l^2l^2}$ and $(y^*y)^{1/2}$ can be approximated in norm by polynomials in $y^*y$, $(y^*y)^{1/2}\in\overline{\mathcal{P}}_{l^2,l^2}^{\|\cdot\|}$. If $\mathcal{P}$ is finite dimensional, then $\overline{\mathcal{P}}_{l^2,l^2}^{\|\cdot\|}=\mathcal{P}_{l^2,l^2}$. If $\mathcal{P}$ is evaluable, the closure $\overline{\mathcal{P}}^{\|\cdot\|}$ is an evaluable C*-planar algebra by Corollary \ref{closure}. Thus, by Corollary \ref{findimcor}, $\overline{\mathcal{P}}^{\|\cdot\|}$ is finite dimensional. Being a dense subspace of a finite dimensional vector space, $\mathcal{P}=\overline{\mathcal{P}}^{\|\cdot\|}$. Therefore, $(y^*y)^{1/2}\in \mathcal{P}_{l^2,l^2}$ by the previous argument.
\end{proof}

Theorem \ref{motivating thm} is philosophically important in construction of subfactor planar algebras. The construction involves showing that a planar $*$-algebra $\mathcal{P}$ satisfies evaluabilty and C*-conditions. 
As the latter is an analytic condition, its proof is not straightforward from the tangle action itself. 
Thanks to Theorem \ref{motivating thm} one can prove C*-conditions by finding an embedding of $\mathcal{P}$ into some $\mathcal{G}(\pi)$. This motivates the following question: \textit{Which graph homomorphisms $\pi:\Gamma\rightarrow G$ admit such embeddings?} Several answers are given in \cite{MR2812459,MW10,MR4598730,BCgpa23}, and these results are called the \textit{graph planar algebra embedding theorem}. 
We discuss the version of Morrison and Walker \cite{MW10} in Section \ref{section gpa embedding}. by showing that there is an embedding when $\Gamma$ is the principal graph.

We end this section by noting that Theorem \ref{motivating thm} fails to hold without the evaluability or finite dimensionality assumption.
\begin{cex}
    Let $G=\begin{tikzpicture}
    \draw (-0.25,0) -- (0.25,0);
    \filldraw[fill=black] (0.25,0) circle (0.05);
    \filldraw[fill=white] (-0.25,0) circle (0.05);
    
\end{tikzpicture}$, $\Gamma=\bigsqcup_{n=1}^\infty G$, and $\pi:\Gamma\rightarrow G$ be a homomorphism defined by the identity on each component of $\Gamma$. Let $v$ be a vertex of $G$ and $\{v_n\}_n=\pi^{-1}(v)$. Define the $G$-planar $*$-subalgebra $\mathcal{P}$ by the planar subalgebra of $\mathcal{G}(\pi)$ algebraically generated by a $0$-box space element  $x=\sum_{n=1}^\infty \frac{1}{n}v_n$. The elements of $\mathcal{P}$ are linear combination of Temperley-Lieb elements over polynomials in $x$. In particular, $\mathcal{P}_v$ is isomorphic to the polynomial algebra $\mathbb{C}[x]$, and $\mathcal{P}_v$ is not closed since $\sqrt{x}\notin\mathcal{P}_v$.
\end{cex}
\section{The Principal Graph of Subfactor $G$-Planar Algebras}

Let $\mathcal{P}$ be a $G$-C*-planar algebra and $p\in \mathcal{P}_{l^1,l^1}$ and $q\in\mathcal{P}_{l^2,l^2}$ be projections. We say that $p$ and $q$ are \textit{equivalent} (or \textit{isomorphic}) if there is $u\in \mathcal{P}_{l^1,l^2}$ such that 
$$
p=
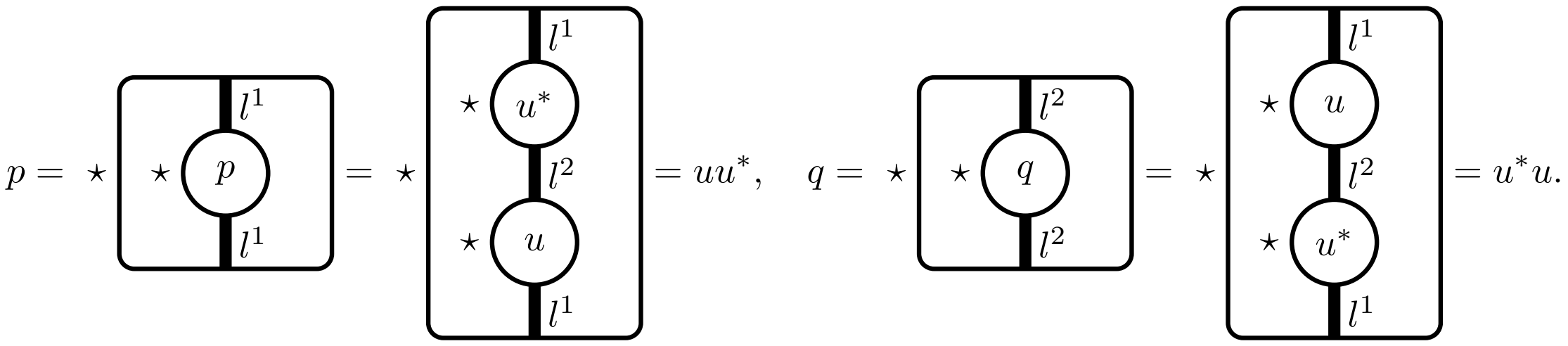
\begin{tikzpicture}
    \draw[very thick, rounded corners] (-1,-.9)rectangle(1,.9);
    \draw (-1,0) node[anchor=east]{$\star$};
    
    \draw[very thick] (0,0) circle (.4);
    \draw[very thick] (0,0) node[anchor=center]{$p$};
    \filldraw[fill=black] (-.05,0.4) rectangle (.05,.9);
    \draw (0,0.65) node[anchor=west]{$l^1$};
    \filldraw[fill=black] (-.05,-0.4) rectangle (.05,-.9);
    \draw (0,-0.65) node[anchor=west]{$l^1$};
    \draw (-.4,0) node[anchor=east]{$\star$};

\end{tikzpicture}=\begin{tikzpicture}
    \draw[very thick, rounded corners] (-1,-1.55)rectangle(1,1.55);
    \draw (-1,0) node[anchor=east]{$\star$};

    \filldraw[fill=black] (-.05,1.05) rectangle (.05,1.55);
    \draw (0,1.3) node[anchor=west]{$l^1$};
    
    \draw[very thick] (0,0.65) circle (.4);
    \draw (0,0.65) node[anchor=center]{$u^*$};
    \draw (-.4,0.65) node[anchor=east]{$\star$};
    
    \filldraw[fill=black] (-.05,-0.25) rectangle (.05,.25);
    \draw (0,0) node[anchor=west]{$l^2$};
    
    \draw[very thick] (0,-0.65) circle (.4);
    \draw (0,-.65) node[anchor=center]{$u$};
    \draw (-.4,-.65) node[anchor=east]{$\star$};
    
    \filldraw[fill=black] (-.05,-1.05) rectangle (.05,-1.55);
    \draw (0,-1.3) node[anchor=west]{$l^1$};
    
\end{tikzpicture}=uu^*,\ \ \  q=\begin{tikzpicture}
    \draw[very thick, rounded corners] (-1,-.9)rectangle(1,.9);
    \draw (-1,0) node[anchor=east]{$\star$};
    
    \draw[very thick] (0,0) circle (.4);
    \draw[very thick] (0,0) node[anchor=center]{$q$};
    \filldraw[fill=black] (-.05,0.4) rectangle (.05,.9);
    \draw (0,0.65) node[anchor=west]{$l^2$};
    \filldraw[fill=black] (-.05,-0.4) rectangle (.05,-.9);
    \draw (0,-0.65) node[anchor=west]{$l^2$};
    \draw (-.4,0) node[anchor=east]{$\star$};

\end{tikzpicture}=\begin{tikzpicture}
    \draw[very thick, rounded corners] (-1,-1.55)rectangle(1,1.55);
    \draw (-1,0) node[anchor=east]{$\star$};

    \filldraw[fill=black] (-.05,1.05) rectangle (.05,1.55);
    \draw (0,1.3) node[anchor=west]{$l^1$};
    
    \draw[very thick] (0,0.65) circle (.4);
    \draw (0,0.65) node[anchor=center]{$u$};
    \draw (-.4,0.65) node[anchor=east]{$\star$};
    
    \filldraw[fill=black] (-.05,-0.25) rectangle (.05,.25);
    \draw (0,0) node[anchor=west]{$l^2$};
    
    \draw[very thick] (0,-0.65) circle (.4);
    \draw (0,-.65) node[anchor=center]{$u^*$};
    \draw (-.4,-.65) node[anchor=east]{$\star$};
    
    \filldraw[fill=black] (-.05,-1.05) rectangle (.05,-1.55);
    \draw (0,-1.3) node[anchor=west]{$l^1$};
    
\end{tikzpicture}=u^*u.
$$
The equivalence (or isomorphism) of projections is an indeed an equivalence relation. \textit{Throughout, we will use a string labeled with $p$ to express the projection $p$ as follows:}
$$
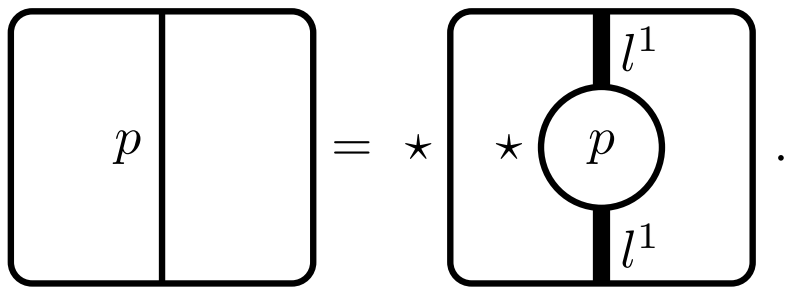
\begin{tikzpicture}
    \draw[very thick, rounded corners] (-1,-.9)rectangle(1,.9);

    \draw[very thick] (0,0) node[anchor=east]{$p$};
    \draw[very thick] (0,-0.9) -- (0,.9);

\end{tikzpicture}=\begin{tikzpicture}
    \draw[very thick, rounded corners] (-1,-.9)rectangle(1,.9);
    \draw (-1,0) node[anchor=east]{$\star$};
    
    \draw[very thick] (0,0) circle (.4);
    \draw[very thick] (0,0) node[anchor=center]{$p$};
    \filldraw[fill=black] (-.05,0.4) rectangle (.05,.9);
    \draw (0,0.65) node[anchor=west]{$l^1$};
    \filldraw[fill=black] (-.05,-0.4) rectangle (.05,-.9);
    \draw (0,-0.65) node[anchor=west]{$l^1$};
    \draw (-.4,0) node[anchor=east]{$\star$};

\end{tikzpicture}\ .
$$
Here, the label $p$ lies in the region whose closure contains the marked interval.

If $p\in \mathcal{P}_{l^1,l^1}$ and $q\in\mathcal{P}_{l^2,l^2}$ are minimal projections and $x\in \mathcal{P}_{l^3,l^3}$ is an arbitrary projection, we define the sesquilinear form $(\cdot, \cdot)_{p,q,x}:[(p\otimes x)(\mathcal{P}_{l^1l^3 ,l^2})q]\times [(p\otimes x)(\mathcal{P}_{l^1l^3 ,l^2})q]\rightarrow q\mathcal{P}_{l^2,l^2}q$ by
$$
(a,b)_{p,q,x}\cdot q=b^*a=
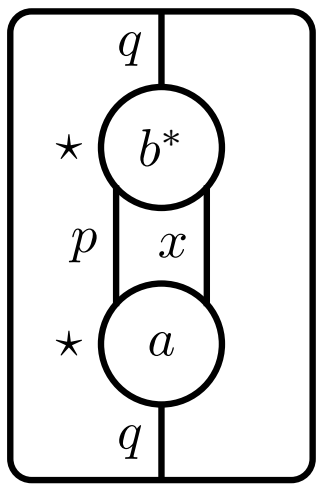
\begin{tikzpicture}
    \draw[very thick, rounded corners] (-1,-1.55)rectangle(1,1.55);
    \draw (-1,0) node[anchor=east]{$\star$};

    \draw[very thick] (0,1.05) -- (0,1.55);
    \draw (0,1.3) node[anchor=east]{$q$};
    
    \draw[very thick] (0,0.65) circle (.4);
    \draw (0,0.65) node[anchor=center]{$b^*$};
    \draw (-.4,0.65) node[anchor=east]{$\star$};
    
    \draw[very thick] (-.3,-0.4) -- (-0.3,.4);
    \draw (-0.3,0) node[anchor=east]{$p$};
    \draw[very thick] (.3,-0.4) -- (0.3,.4);
    \draw (0.3,0) node[anchor=east]{$x$};
    
    \draw[very thick] (0,-0.65) circle (.4);
    \draw (0,-.65) node[anchor=center]{$a$};
    \draw (-.4,-.65) node[anchor=east]{$\star$};
    
    \draw[very thick] (0,-1.05) -- (0,-1.55);
    \draw (0,-1.3) node[anchor=east]{$q$};
    
\end{tikzpicture}\ .
$$

\begin{defn}
    The \textit{principal graph} $\Gamma(\mathcal{P})$ of a subfactor $G$-planar algebra $\mathcal{P}$ is a graph with the following data:
    \begin{description}
        \item[Vertices] The vertices of $\Gamma(\mathcal{P})$ are the representatives from each isomorphism class of minimal projections in $\mathcal{P}$.
        \item[Edges] Let $p\in\mathcal{P}_{l^1,l^1}$ and $q\in\mathcal{P}_{l^2,l^2}$ be vertices with $s(l^1)=s(l^2)$ and $e$ be an edge of $G$ that is incident on $r(l^1)$ and $r(l^2)$.
        Let $\{\xi_{p,q,e,i}\}_i$ be a choice of orthonormal basis of $(p\otimes \id_e)(\mathcal{P}_{l^1 e ,l^2})q$. For the case where $p=q$ and $e$ is a loop, we further require that $\{\xi_{p,p,e,i}\}_i$ is an orthonormal basis of the real vector space $\left((p\otimes \id_e)(\mathcal{P}_{l^1 e ,l^1})p\right)_{sa}=\{\xi\in (p\otimes \id_e)(\mathcal{P}_{l^1 e ,l^1})p: \xi=\xi^*\}$.
        Let 
        $$
        \xi_{q,p,\overline{e},i}=\sqrt{\frac{d_p}{d_q}}\ \xi_{p,q,e,i}^*=:\overline{\xi}_{p,q,e,i}
        $$
        where $*$ is taken in the planar algebra $\mathcal{P}$ (See Definition \ref{star pa}.) and $d_p$ and $d_q$ are defined by
        \begin{align*}
            d_p&=
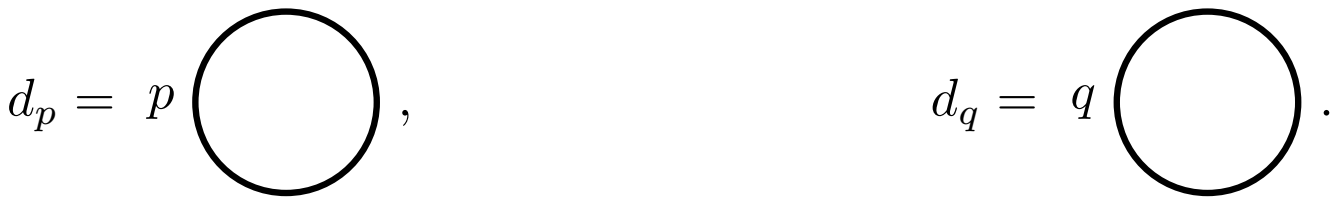
\begin{tikzpicture}
    \draw[very thick] (0,0) circle (.6);
    \draw[very thick] (-0.6,0) node[anchor=east]{$p$};
\end{tikzpicture}\ ,& d_q&=\begin{tikzpicture}
    \draw[very thick] (0,0) circle (.6);
    \draw[very thick] (-0.6,0) node[anchor=east]{$q$};
\end{tikzpicture}\ .
        \end{align*}
        The subset $\{\xi_{q,p,\overline{e},i}\}_i\subseteq(q\otimes \id_{\overline{e}})(\mathcal{P}_{l^2\overline{e},l^1})p$
        is an orthonormal basis. 
        The set of edges incident on $p$ and $q$ is the set of unordered pairs of basis elements 
        $$
        \bigcup_{e:r(l^1)\stackrel{e}{\sim}r(l^2)}\left\{\ \{\xi_{p,q,e,i}, \overline{\xi}_{p,q,e,i}\}\ \right\}_i
        $$
        The element $\xi_{p,q,e,i}$ will be later understood as directed edges from $p$ to $q$ when they appear in a path. Similarly, $\xi_{q,p,\overline{e},i}$ will be understood as reverse edges from $q$ to $p$.
    \end{description}
    The principal graph $\Gamma(\mathcal{P})$ has distinguished vertices that are the empty diagrams labeled with the vertices of $G$. These vertices correspond to the unit $1$-morphisms of the $2$-category. We require that these vertices have the Perron-Frobenius dimension $1$. The principal graph $\Gamma(\mathcal{P})$ is fibered over $G$. Indeed, $\pi_{\mathcal{P}}:\Gamma(\mathcal{P})\rightarrow G$ defined by 
    \begin{align*}
        \pi_{\mathcal{P}}(p)&=r(l^1),& \pi_{\mathcal{P}}(q)&=r(l^2),& \pi_{\mathcal{P}}(\xi_{p,q,e,i})&=e& \text{for }p\in\mathcal{P}_{l^1,l^1}, \ q\in\mathcal{P}_{l^2,l^2}, \ e: r(l^1)\stackrel{e}{\sim}_G r(l^2) 
    \end{align*}
    is a graph homomorphism.
\end{defn}

\begin{prop}
    Let $G$, $\mathcal{P}$, $\Gamma(\mathcal{P})$, $\pi_{\mathcal{P}}$, and $d_p$ be as above. The homomorphism $\pi_{\mathcal{P}}:\Gamma(\mathcal{P})\rightarrow G$ is a Perron-Frobenius homomorphism with $\delta_e:=

\begin{tikzpicture}
    \draw[very thick] (0,0) circle (.4);
    \draw[very thick] (-0.4,0) node[anchor=east]{$e$};
    \draw[very thick] (0,0) node[anchor=center]{\small $v_1$};
    \draw[very thick] (-0.5,0.5) node[anchor=center]{\small$v_0$};
\end{tikzpicture}$ .
\end{prop}
\begin{proof}
Let $e$ be an edge of $G$ and $p\in\mathcal{P}_{l^1,l^1}$, $q\in\mathcal{P}_{l^2,l^2}$ be vertices of $\Gamma(\mathcal{P})$ with $\pi_{\mathcal{P}}(p)\stackrel{e}{\sim}_G\pi_{\mathcal{P}}(q)$. Let $n_{p,q}=\dim(p\otimes \id_{e})(\mathcal{P}_{l^1e,l^2})q$. Observe that
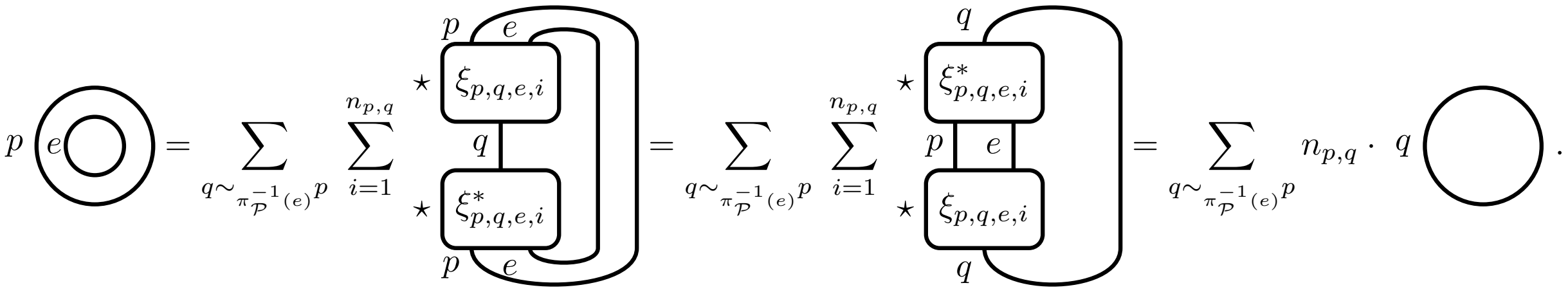
\begin{align*}
    \begin{tikzpicture}
    \draw[very thick] (0,0) circle (.6);
    \draw[very thick] (0,0) circle (.3);
    \draw[very thick] (-0.2,0) node[anchor=east]{$e$};
    \draw[very thick] (-0.6,0) node[anchor=east]{$p$};
\end{tikzpicture}
    =\sum_{q\sim_{\pi_{\mathcal{P}}^{-1}(e)} p}\ \sum_{i=1}^{n_{p,q}}\begin{tikzpicture}

    \draw[very thick] (-0.3,1.05) .. controls (-0.3,1.55) and (1.4,1.55).. (1.4,1.05)
    -- (1.4,-1.05)
    .. controls (1.4,-1.55) and (-0.3,-1.55) .. (-0.3,-1.05);
    \draw[very thick] (0.3,1.05) .. controls (0.3,1.25) and (1,1.25).. (1,1.05)
    -- (1,-1.05)
    .. controls (1,-1.25) and (0.3,-1.25) .. (0.3,-1.05);

    \draw[very thick, rounded corners] (-0.6,0.25)rectangle(0.6,1.05);
    
    \draw (0,0.65) node[anchor=center]{$\xi_{p,q,e,i}$};
    \draw (-.6,0.65) node[anchor=east]{$\star$};
    
    \draw (-0.3,1.2) node[anchor=east]{$p$};
    \draw (0.3,1.2) node[anchor=east]{$e$};
    \draw (-0.3,-1.25) node[anchor=east]{$p$};
    \draw (0.3,-1.25) node[anchor=east]{$e$};
    
    \draw[very thick, rounded corners] (-0.6,-0.25)rectangle(0.6,-1.05);
    
    \draw (0,-0.65) node[anchor=center]{$\xi_{p,q,e,i}^*$};
    \draw (-.6,-0.65) node[anchor=east]{$\star$};
    
    \draw (0,0) node[anchor=east]{$q$};
    \draw[very thick] (0,-0.25) -- (0,.25);
\end{tikzpicture}
    =\sum_{q\sim_{\pi_{\mathcal{P}}^{-1}(e)} p}\ \sum_{i=1}^{n_{p,q}}\begin{tikzpicture}

    \draw[very thick] (0,1.05) .. controls (0,1.55) and (1.4,1.55).. (1.4,1.05)
    -- (1.4,-1.05)
    .. controls (1.4,-1.55) and (0,-1.55) .. (0,-1.05);
    \draw (0,1.3) node[anchor=east]{$q$};

    \draw[very thick, rounded corners] (-0.6,0.25)rectangle(0.6,1.05);
    
    \draw (0,0.65) node[anchor=center]{$\xi_{p,q,e,i}^*$};
    \draw (-.6,0.65) node[anchor=east]{$\star$};
    
    \draw[very thick] (-.3,-0.25) -- (-0.3,.25);
    \draw (-0.3,0) node[anchor=east]{$p$};
    \draw[very thick] (.3,-0.25) -- (0.3,.25);
    \draw (0.3,0) node[anchor=east]{$e$};
    
    \draw[very thick, rounded corners] (-0.6,-0.25)rectangle(0.6,-1.05);
    
    \draw (0,-0.65) node[anchor=center]{$\xi_{p,q,e,i}$};
    \draw (-.6,-0.65) node[anchor=east]{$\star$};
    
    \draw (0,-1.3) node[anchor=east]{$q$};
    
\end{tikzpicture}=\sum_{q\sim_{\pi_{\mathcal{P}}^{-1}(e)} p}n_{p,q}\cdot \begin{tikzpicture}
    \draw[very thick] (0,0) circle (.6);
    \draw[very thick] (-0.6,0) node[anchor=east]{$q$};
\end{tikzpicture}\ .
\end{align*}    
By the finite dimensionality of $\mathcal{P}_{l^1e,l^1e}$, the sum $\sum_{q\sim_{\pi_{\mathcal{P}}^{-1}(e)} p}$ is finite. Therefore, $\delta_e d_p=\sum_{\xi} d_q$ where $\xi$ runs over the edges in $\pi_{\mathcal{P}}^{-1}(e)$ incident on $p$, and $q$ is the other endpoint of $\xi$.
\end{proof}

Let $v$ be a vertex of a graph $G$. Let $\Gamma(\mathcal{P})_v$ be the subgraph of $\Gamma(\mathcal{P})$ whose vertex set consists of the representative $p\in\mathcal{P}_{l^1,l^1}$ with $s(l^1)=v$ and the edge set consists of all edges connecting those vertices in $\Gamma(\mathcal{P})$. 

\begin{prop}
    For all vertices $v$ of $G$ the subgraph $\Gamma(\mathcal{P})_v$ is nonempty and connected. Moreover, the number of components of $\Gamma(\mathcal{P})$ is $|V^G|$. 
\end{prop}
\begin{proof}
    The subgraph $\Gamma(\mathcal{P})_v$ is nonempty for all $v\in V^G$, since the empty diagram $\id_v$ labeled by $v$ is a minimal projection. Let $p\in \mathcal{P}_{l,l}$ be a vertex of $\Gamma(\mathcal{P})_v$. We prove that $p$ is connected to the empty diagram $\id_v$ via a path. Let $l= v_0e_1v_1e_2\cdots e_nv_n$ and $l_i=v_0e_1v_1e_2\cdots e_iv_i$ for $0\le i\le n$ and $p_n=p$. Let $1\le i\le n$, and suppose a minimal projection $p_i\in \mathcal{P}_{l_i,l_{i}}$ is chosen. Then $(p_i\otimes \id_{\overline{e}_i})\mathcal{P}_{l_i\overline{e}_i,l_{i-1}}$ is nonzero, and there is a minimal projection $p_{i-1}\in \mathcal{P}_{l_{i-1},l_{i-1}}$ such that $(p_i\otimes \id_{e_i})(\mathcal{P}_{l_i\overline{e}_i,l_{i-1}})p_{i-1}\ne 0$. Continuing this until $i=0$ and replacing $p_i$'s with equivalent projections if necessary yields a path from $p=p_n$ to $\id_v=p_0$.

    Clearly, for $v\ne w$, $\Gamma(\mathcal{P})_v$ and $\Gamma(\mathcal{P})_w$ are not connected via path by the definition of the principal graph. Thus, the number of components in $\Gamma(\mathcal{P})$ is $|V^G|$.
\end{proof}

\section{The Graph Planar Algebra Embedding Theorem}
\label{section gpa embedding}
\begin{lem}\label{onb}
    Let $\mathcal{C}$ be a finite dimensional projection complete C*-2-category and let 
    \begin{itemize}
        \item $A_0,\cdots,A_3$ be objects of $\mathcal{C}$,
        \item $X_a\in\Hom(A_{a-1}\rightarrow A_a)$ be a $1$-morphism for $a=1,2,3$,
        \item $P_i\in \Hom(A_0\rightarrow A_2)$ be the representatives from each isomorphism classes of simple $1$-morphisms,  
        \item $Q\in\Hom(A_0\rightarrow A_3)$ be a simple $1$-morphism, and
        \item $\{\xi_{i,j}\}_j$ and $\{\eta_{i,k}\}_k$ are orthonormal bases for $\Hom(P_i\Rightarrow X_1\otimes X_2)$ and $\Hom(Q\Rightarrow P_i\otimes X_3)$, respectively.
    \end{itemize}
    Then $\{(\xi_{i,j}\otimes \id_{X_3})\circ\eta_{i,k}\}_{i,j,k}$ is an orthonormal basis for $\Hom(Q\Rightarrow(X_1\otimes X_2)\otimes X_3)$. 
\end{lem}
\begin{proof}
    Note that
    \begin{align*}
        \eta_{i_2,k_2}^*\circ(\xi_{i_2,j_2}^*\otimes \id_{X_3})\circ (\xi_{i_1,j_1}\otimes \id_{X_3})\circ\eta_{i_1,k_1}&=\delta_{(i_1,j_1)=(i_2,j_2)}\eta_{i_1,k_2}^*\circ(\id_{P_{i_1}}\otimes \id_{X_3})\circ\eta_{i_1,k_1}\\
        &=\delta_{(i_1,j_1,k_1)=(i_2,j_2,k_2)}\id_Q.
    \end{align*}
    The first identity follows from the Schur lemma and the orthogonality.
    Thus, we have the orthonormality. Let $x\in \Hom(Q\Rightarrow(X_1\otimes X_2)\otimes X_3)$. Then 
    \begin{align*}
        &\sum_{i,j,k}(\xi_{i,j}\otimes \id_{X_3})\eta_{i,k} (\eta_{i,k}^*(\xi_{i,j}^*\otimes \id_{X_3}) x)=\sum_{i,j}(\xi_{i,j}\otimes \id_{X_3})(\xi_{i,j}^*\otimes \id_{X_3}) x\\
        &=\sum_{i,j}(\xi_{i,j}\xi_{i,j}^*\otimes \id_{X_3}) x=(\id_{X_1\otimes X_2}\otimes \id_{X_3})x=x.
    \end{align*}
    In the first identity, we used orthonormality and the Schur lemma.
\end{proof}

\begin{rmk}
For a subfactor $G$-planar algebra $P$, the category $\mathcal{C}(P)$ need not be projection complete. Nevertheless, Lemma~6.1 applies to its projection completion $\widehat{\mathcal{C}(P)}$, whose 1-morphisms are pairs $(l,p)$ consisting of a path $l$ and a projection $p\in P_{l,l}$, with
$$
    \Hom_{\widehat{\mathcal{C}(P)}}((l_2,q)\Rightarrow(l_1,p))
    =pP_{l_1,l_2}q.
$$
Composition and the adjoint are inherited from $P$, the identity of $(l,p)$ is $p$, and the horizontal product is
$$
    (l,p)\otimes(m,q)=(lm,p\otimes q).
$$
This is a projection-complete C*-2-category with finite-dimensional 2-morphism spaces. The assignment $l\mapsto(l,\operatorname{id}_l)$ identifies $\mathcal{C}(P)$ with a full subcategory, and each minimal projection $p$ determines
a simple 1-morphism $(l,p)$. Thus, whenever Lemma \ref{onb} is applied to paths and minimal projections of $P$, we interpret them as
1-morphisms of $\widehat{\mathcal{C}(P)}$. This auxiliary completion does not change the definition of $\mathcal{C}(P)$ or the 2-morphism spaces between its original 1-morphisms.
\end{rmk}

Let $\mathcal{P}$ be a subfactor $G$-planar algebra, $\gamma$ be a cycle in $\Gamma(\mathcal{P})$, and $l$ be the image of $\gamma$ in $G$. Throughout, we fix the notation as follows: 
\begin{itemize}
    \item $p_i$ is the $i$-th \textbf{vertex} of $\gamma$. The base point of the cycle $\gamma$ is regarded as the $0$th vertex.
    \item $\xi_i$ is the \textbf{edge} between the $i-1$-th vertex and $i$-th vertex in $\gamma$.
    \item $v_i$ is the $i$-th \textbf{vertex} of $l$.
    \item $e_i$ is the \textbf{edge} from the $i-1$-th vertex to the $i$-th vertex in $l$.
\end{itemize}
Although $p_i$ are vertices and $e_i$ are edges in the corresponding graphs, they both represent $1$-morphisms (or projections) of $\mathcal{P}$.

\begin{defn}[{\cite[Definition 4.3]{MW10}}]
    Let $\mathcal{P}$ be a subfactor $G$-planar algebra. The graph planar algebra embedding $\iota:\mathcal{P}\hookrightarrow\mathcal{G}(\pi_{\mathcal{P}})$ is defined by
    \begin{align}
        \iota(x)_\gamma=\ \ \frac{1}{d_{p_0}}\cdot
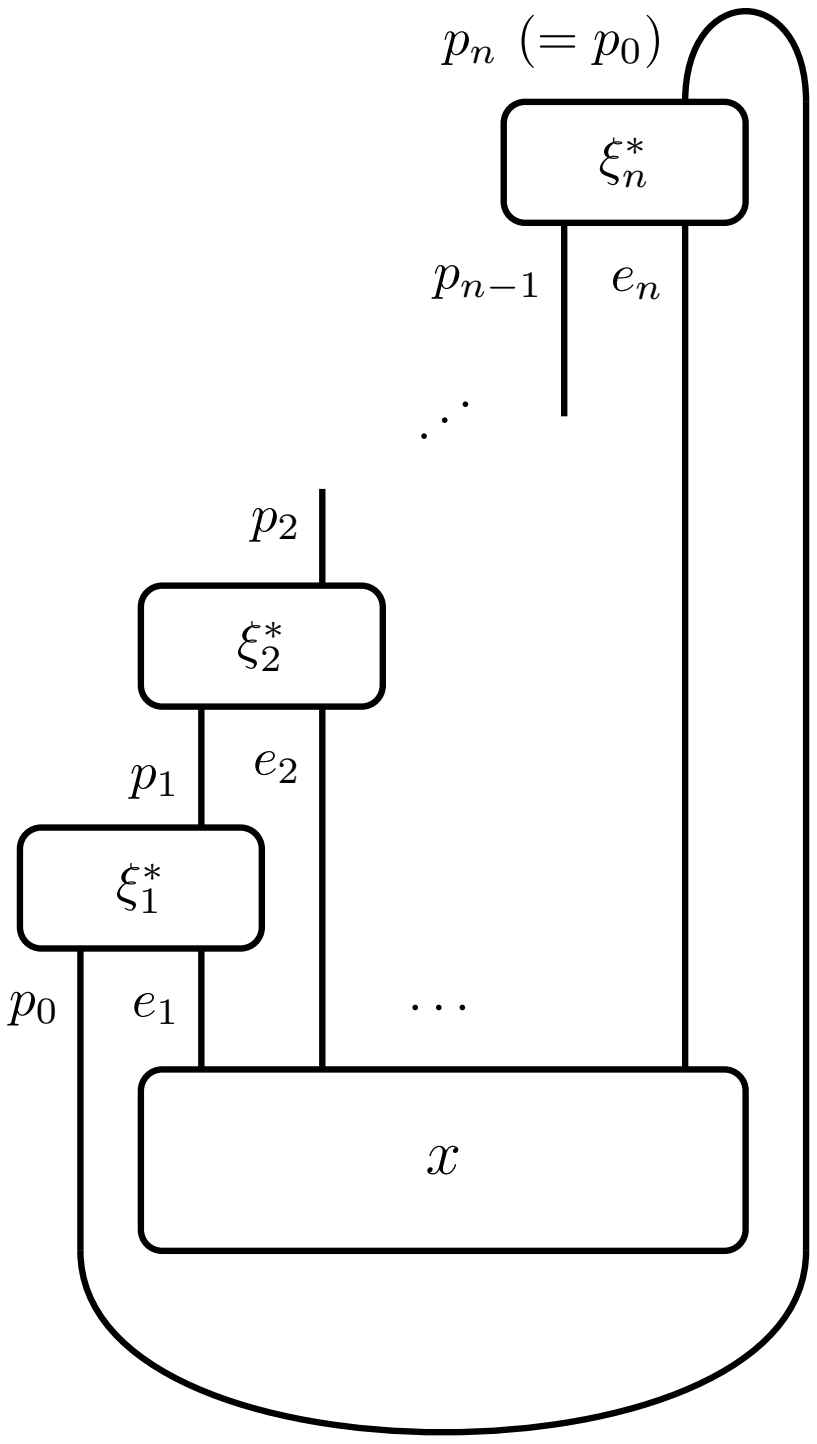
\begin{tikzpicture}
    \draw[rounded corners, very thick] (-2, -3.6) rectangle (2, -2.4);
    \draw[very thick] (0,-3) node[anchor=center]{\large $x$};
    
    \draw[rounded corners, very thick] (-2.8, -1.6) rectangle (-1.2, -.8);
    \draw[very thick] (-2,-1.2) node[anchor=center]{$\xi_1^*$};
    \draw[very thick] (-1.6,-2.4) -- (-1.6,-1.6); 
    \draw[very thick] (-1.6,-2) node[anchor=east]{$e_1$};
    \draw[very thick] (-1.6,-.8) -- (-1.6,0); 
    \draw[very thick] (-1.6,-.5) node[anchor=east]{$p_1$};
    \draw[very thick] (-2.4,-3.6) -- (-2.4,-1.6); 
    \draw[very thick] (-2.4,-2) node[anchor=east]{$p_0$};
    \draw[very thick] (-2.4,-3.6) .. controls (-2.4,-5.2) and (2.4,-5.2) .. (2.4,-3.6);

    \draw[rounded corners, very thick] (-2, 0) rectangle (-.4, .8);
    \draw[very thick] (-1.2,.4) node[anchor=center]{$\xi_2^*$};
    \draw[very thick] (-.8,-2.4) -- (-.8,0); 
    \draw[very thick] (-.8,-.4) node[anchor=east]{$e_2$};
    \draw[very thick] (-.8,.8) -- (-.8,1.44); 
    \draw[very thick] (-.8,1.2) node[anchor=east]{$p_2$};

    \draw[very thick] (0,2) node[anchor=center]{$\iddots$};
    \draw[very thick] (0,-2) node[anchor=center]{$\cdots$};

    \draw[rounded corners, very thick] (.4, 3.2) rectangle (2, 4);
    \draw[very thick] (1.2,3.6) node[anchor=center]{$\xi_n^*$};
    \draw[very thick] (1.6,-2.4) -- (1.6,3.2); 
    \draw[very thick] (1.6,2.8) node[anchor=east]{$e_n$};
    \draw[very thick] (.8,1.92) -- (.8,3.2); 
    \draw[very thick] (.8,2.8) node[anchor=east]{$p_{n-1}$};
    
    \draw[very thick] (1.6,4.4) node[anchor=east]{$p_n\ (=p_0)$};
    \draw[very thick] (1.6,4) .. controls (1.6,4.8) and (2.4,4.8) .. (2.4,4);
    \draw[very thick] (2.4,-3.6) -- (2.4,4);
\end{tikzpicture}\ =\ \frac{1}{d_{p_0}}\cdot
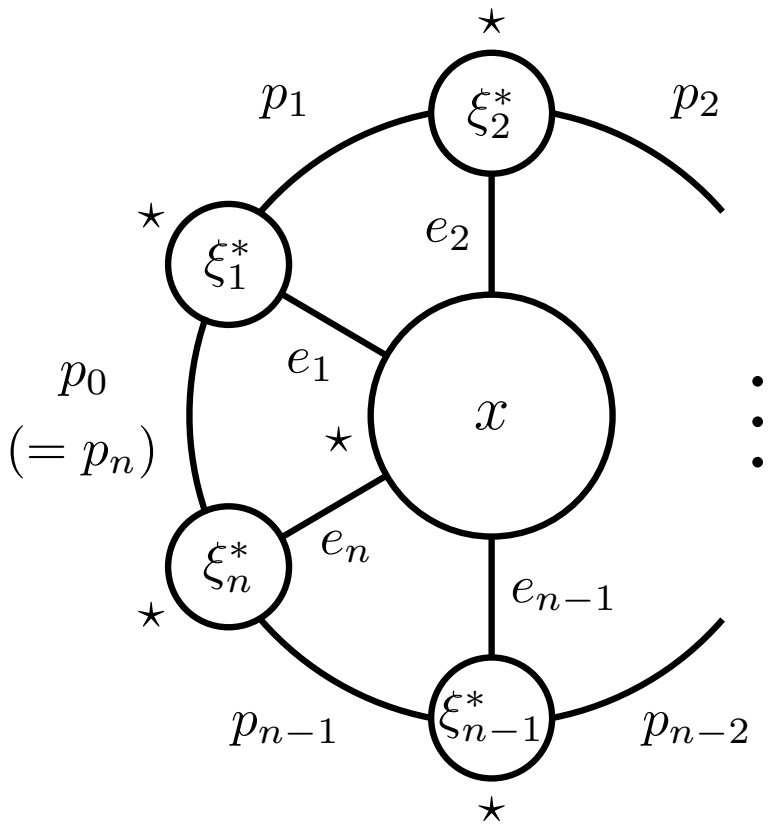
\begin{tikzpicture}
    \draw[very thick](0,0) circle (.8);
    \draw[very thick] (0,0) node[anchor=center]{\large $x$};
    \draw (-.8,-.16) node[anchor=east]{$\star$};

    \draw[very thick](-1.74,1) circle (.4);
    \draw (-1.74,1) node[anchor=center]{$\xi_1^*$};
    \draw[very thick] (-1.38,.8) -- (-0.7,0.4);
    \draw (-1.2,.56) node[anchor=north]{$e_1$};
    \draw[very thick](-.4,2) arc (101:139:2);
    \draw (-1.36,1.84) node[anchor=south]{$p_{1}$};
    \draw (-2.04,1.32) node[anchor=east]{$\star$};

    \draw[very thick](0,2) circle (.4);
    \draw (0,2) node[anchor=center]{$\xi_2^*$};
    \draw[very thick] (0,.8) -- (0,1.6);
    \draw (0,1.2) node[anchor=east]{$e_2$};
    \draw[very thick](.4,2) arc (79:41:2);
    \draw (1.76,0.16) node[anchor=center]{\huge $\vdots$};
    \draw (1.36,1.84) node[anchor=south]{$p_{2}$};
    \draw (0,2.4) node[anchor=south]{$\star$};

    \draw[very thick](0,-2) circle (.4);
    \draw (0,-2) node[anchor=center]{$\xi_{n-1}^*$};
    \draw[very thick] (0,-.8) -- (0,-1.6);
    \draw (0,-1.2) node[anchor=west]{$e_{n-1}$};
    \draw[very thick](.4,-2) arc (281:319:2);
    \draw (1.36,-1.84) node[anchor=north]{$p_{n-2}$};
    \draw (0,-2.4) node[anchor=north]{$\star$};
    
    \draw[very thick](-1.74,-1) circle (.4);
    \draw (-1.74,-1) node[anchor=center]{$\xi_n^*$};
    \draw[very thick] (-1.38,-.8) -- (-0.7,-0.4);
    \draw (-.96,-.64) node[anchor=north]{$e_n$};
    \draw[very thick](-.4,-2) arc (259:221:2);
    \draw (-1.36,-1.84) node[anchor=north]{$p_{n-1}$};
    \draw[very thick](-1.89,-0.65) arc (199:161:2);
    \draw (-2.4,.24) node[anchor=east]{$p_{0}$};
    \draw (-2.08,-.24) node[anchor=east]{$(=p_n)$};
    \draw (-2.04,-1.32) node[anchor=east]{$\star$};
\end{tikzpicture}\label{gpa embedding formula}
    \end{align}
    for $x\in\mathcal{P}_l$. Here $\iota(x)_\gamma$ is the coefficient of the cycle $\gamma$ (or the bypass $(\gamma,p_0)$) in $\iota(x)$. (See the comment after Proposition \ref{banach}.)
\end{defn}

\begin{lem}
    The map $\iota$ is well-defined as a linear map. In particular, for any cycle $l$ in $G$, a decomposition $l=l^1\overline{l^2}$, and $x\in \mathcal{P}_l$ we have $\|\iota(x)\|_{l^1,l^2}<\infty$.
\end{lem}
\begin{proof}
    The map $\iota$ is clearly linear.
    Regard $x$ as an element of $\mathcal{P}_{l,s(l)}$. Then $|\iota(x)_{\gamma}|\le \|x\|$ by the Cauchy-Schwarz inequality and Lemma \ref{onb}. By \eqref{bilip}, we have 
    $$
    \|\iota(x)\|_{l,s(l)}\le \delta_l^2\sup_{\gamma}|\iota(x)_{\gamma}|\le \delta_l^2 \|x\|
    $$
    where the supremum is taken over all cycles $\gamma$ in $\Gamma(\mathcal{P})$ such that $\pi_{\mathcal{P}}(\gamma)=l$.
    Therefore, by Proposition \ref{banach iso}, $\|\iota(x)\|_{l^1,l^2}<\infty$ for any decomposition $l=l^1\overline{l^2}$.
\end{proof}

\begin{lem}\label{star intertwine}
    The map $\iota:\mathcal{P}\rightarrow\mathcal{G}(\pi_{\mathcal{P}})$ intertwines the adjoint. 
\end{lem}
\begin{proof}
    Let $l=v_0e_1v_1e_2\cdots e_nv_0$ and $\gamma=p_0\xi_1p_1\xi_2\cdots\xi_np_0$ be cycles in $G$ and $\Gamma(\mathcal{P})$, respectively such that $\pi_{\mathcal{P}}(\gamma)=l$. Let $x\in\mathcal{P}_l$.  
    \begin{align*}
        d_{p_0}\iota(x^*)_{\overline{\gamma}}=\begin{tikzpicture}[scale=0.9]
    \draw[very thick](0,0) circle (.8);
    \draw[very thick] (0,0) node[anchor=center]{ $x^*$};
    \draw (-.8,-.16) node[anchor=east]{\small$\star$};

    \draw[very thick](-1.74,1) circle (.4);
    \draw (-1.74,1) node[anchor=center]{\small$\overline{\xi}_n^*$};
    \draw[very thick] (-1.38,.8) -- (-0.7,0.4);
    \draw (-1.2,.56) node[anchor=north]{\small$\overline{e}_n$};
    \draw[very thick](-.4,2) arc (101:139:2);
    \draw (-1.36,1.84) node[anchor=south]{\small$p_{n-1}$};
    \draw (-2.04,1.32) node[anchor=east]{\small$\star$};

    \draw[very thick](0,2) circle (.4);
    \draw (0,2) node[anchor=center]{\small$\overline{\xi}_{n-1}^*$};
    \draw[very thick] (0,.8) -- (0,1.6);
    \draw (0,1.2) node[anchor=east]{\small$\overline{e}_{n-1}$};
    \draw[very thick](.4,2) arc (79:41:2);
    \draw (1.76,0.16) node[anchor=center]{\huge $\vdots$};
    \draw (1.36,1.84) node[anchor=south]{\small$p_{n-2}$};
    \draw (0,2.4) node[anchor=south]{\small$\star$};

    \draw[very thick](0,-2) circle (.4);
    \draw (0,-2) node[anchor=center]{\small$\overline{\xi}_{2}^*$};
    \draw[very thick] (0,-.8) -- (0,-1.6);
    \draw (0,-1.2) node[anchor=west]{\small$\overline{e}_{2}$};
    \draw[very thick](.4,-2) arc (281:319:2);
    \draw (1.36,-1.84) node[anchor=north]{\small$p_{2}$};
    \draw (0,-2.4) node[anchor=north]{\small$\star$};
    
    \draw[very thick](-1.74,-1) circle (.4);
    \draw (-1.74,-1) node[anchor=center]{\small$\overline{\xi}_1^*$};
    \draw[very thick] (-1.38,-.8) -- (-0.7,-0.4);
    \draw (-.96,-.64) node[anchor=north]{\small$\overline{e}_1$};
    \draw[very thick](-.4,-2) arc (259:221:2);
    \draw (-1.36,-1.84) node[anchor=north]{\small$p_{1}$};
    \draw[very thick](-1.89,-0.65) arc (199:161:2);
    \draw (-2.4,.24) node[anchor=east]{\small$p_{0}$};
    \draw (-2.08,-.24) node[anchor=east]{\small$(=p_n)$};
    \draw (-2.04,-1.32) node[anchor=east]{\small$\star$};
\end{tikzpicture}=\prod_{i=1}^n \sqrt{\frac{d_{p_{i-1}}}{d_{p_i}}}\begin{tikzpicture}[scale=0.9]
    \draw[very thick](0,0) circle (.8);
    \draw[very thick] (0,0) node[anchor=center]{ $x^*$};
    \draw (-.8,-.16) node[anchor=east]{\small$\star$};

    \draw[very thick](-1.74,1) circle (.4);
    \draw (-1.74,1) node[anchor=center]{\small$\xi_n$};
    \draw[very thick] (-1.38,.8) -- (-0.7,0.4);
    \draw (-1.2,.56) node[anchor=north]{\small$\overline{e}_n$};
    \draw[very thick](-.4,2) arc (101:139:2);
    \draw (-1.36,1.84) node[anchor=south]{\small$p_{n-1}$};
    \draw (-2.04,1.32) node[anchor=east]{\small$\star$};

    \draw[very thick](0,2) circle (.4);
    \draw (0,2) node[anchor=center]{\small$\xi_{n-1}$};
    \draw[very thick] (0,.8) -- (0,1.6);
    \draw (0,1.2) node[anchor=east]{\small$\overline{e}_{n-1}$};
    \draw[very thick](.4,2) arc (79:41:2);
    \draw (1.76,0.16) node[anchor=center]{\Large $\vdots$};
    \draw (1.36,1.84) node[anchor=south]{\small$p_{n-2}$};
    \draw (0,2.4) node[anchor=south]{\small$\star$};

    \draw[very thick](0,-2) circle (.4);
    \draw (0,-2) node[anchor=center]{\small$\xi_{2}$};
    \draw[very thick] (0,-.8) -- (0,-1.6);
    \draw (0,-1.2) node[anchor=west]{\small$\overline{e}_{2}$};
    \draw[very thick](.4,-2) arc (281:319:2);
    \draw (1.36,-1.84) node[anchor=north]{\small$p_{2}$};
    \draw (0,-2.4) node[anchor=north]{\small$\star$};
    
    \draw[very thick](-1.74,-1) circle (.4);
    \draw (-1.74,-1) node[anchor=center]{\small$\xi_1$};
    \draw[very thick] (-1.38,-.8) -- (-0.7,-0.4);
    \draw (-.96,-.64) node[anchor=north]{\small$\overline{e}_1$};
    \draw[very thick](-.4,-2) arc (259:221:2);
    \draw (-1.36,-1.84) node[anchor=north]{\small$p_{1}$};
    \draw[very thick](-1.89,-0.65) arc (199:161:2);
    \draw (-2.4,.24) node[anchor=east]{\small$p_{0}$};
    \draw (-2.08,-.24) node[anchor=east]{\small$(=p_n)$};
    \draw (-2.04,-1.32) node[anchor=east]{\small$\star$};
\end{tikzpicture}=d_{p_0}\overline{\iota(x)_{\gamma}}.
    \end{align*}
    Therefore, $\iota$ intertwines the adjoint.
\end{proof}

\begin{lem}[{\cite[Theorem 4.4]{MW10}}]\label{intertwine}
    The map $\iota:\mathcal{P}\rightarrow\mathcal{G}(\pi_{\mathcal{P}})$ intertwines the action of the tangles.
\end{lem}
\begin{proof}
    By Proposition \ref{gentangle} it suffices prove for the fundamental tangles. In the following computations, the diagram of a tangle $T$ followed by $x$ in parentheses means $Z_T(x)$.
    \begin{description}
        \item[Empty Tangle] Let $v_0\in V^G$. Then for $p_0\in\pi^{-1}(v_0)$
        \begin{align*}
            \iota\left(

\begin{tikzpicture}
    \draw[very thick] (0,0) circle (.5);
    \draw[very thick] (0,0) node[anchor=center]{$v_0$};
\end{tikzpicture}(1)\right)_{p_0}=\frac{\begin{tikzpicture}
    \draw[very thick] (0,0) circle (.3);
    \draw[very thick] (.3,0) node[anchor=west]{$p_0$};
\end{tikzpicture}}{d_{p_0}}=\frac{d_{p_0}}{d_{p_0}}=1.
        \end{align*}
        \begin{align*}
            \left(\begin{tikzpicture}
    \draw[very thick] (0,0) circle (.5);
    \draw[very thick] (0,0) node[anchor=center]{$v_0$};
\end{tikzpicture}\ (\iota(1))\right)_{p_0}&=\left(\sum_{p\in\pi^{-1}(v_0)}\begin{tikzpicture}
    \draw[very thick] (0,0) circle (.5);
    \draw[very thick] (0,0) node[anchor=center]{$p$};
\end{tikzpicture}(\iota(1))\right)_{p_0}=\left(\sum_{p\in\pi^{-1}(v_0)}\begin{tikzpicture}
    \draw[very thick] (0,0) circle (.5);
    \draw[very thick] (0,0) node[anchor=center]{$p$};
\end{tikzpicture}(1)\right)_{p_0}\\
            &=\left(\sum_{p\in\pi^{-1}(v_0)}\begin{tikzpicture}
    \draw[very thick] (0,0) circle (.5);
    \draw[very thick] (0,0) node[anchor=center]{$p$};
\end{tikzpicture}\right)_{p_0}=1.
        \end{align*}
        \item[Identity]
        Let $e_1\in E^G$. Then for any $\xi_1\in \pi^{-1}(e_1)$
        \begin{align*}
            \iota\left( 
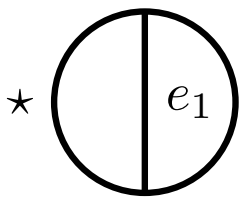
\begin{tikzpicture}
    \draw[very thick] (0,0) circle (.6);
    \draw[very thick] (0,-.6) -- (0,.6);
    \draw[very thick] (0,0) node[anchor=west]{$e_1$};
    \draw[very thick] (-.6,0) node[anchor=east]{$\star$};
\end{tikzpicture}\ (1) \right)_{\xi_1\overline{\xi_1}}&=\frac{1}{d_{p_0}}\cdot
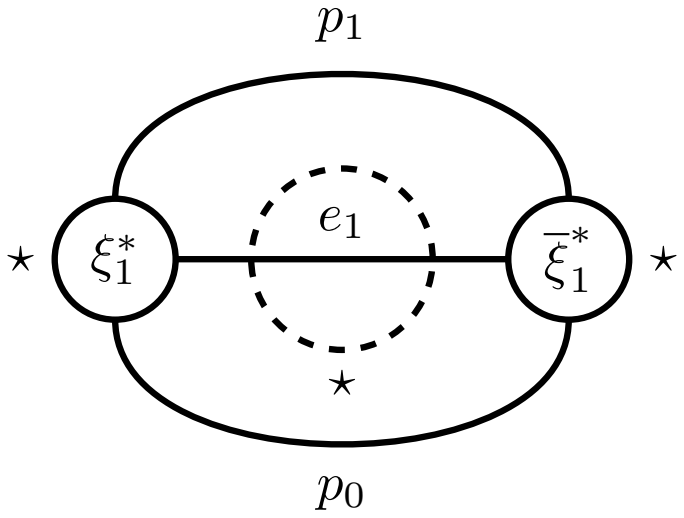
\begin{tikzpicture}
    \draw[very thick, dashed] (0,0) circle (.6);
    \draw[very thick] (-1.1,0) -- (1.1,0);
    \draw[very thick] (0,0) node[anchor=south]{$e_1$};
    \draw[very thick] (0,-.6) node[anchor=north]{$\star$};

    \draw[very thick] (-1.5,0) circle (.4);
    \draw[very thick] (-1.5,0.4) .. controls (-1.5,1.5) and (1.5,1.5).. (1.5,0.4);
    \draw[very thick] (0,1.3) node[anchor=south]{$p_1$};
    \draw[very thick] (-1.5,0) node[anchor=center]{$\xi_1^*$};
    \draw[very thick] (-1.9,0) node[anchor=east]{$\star$};

    \draw[very thick] (1.5,0) circle (.4);
    \draw[very thick] (-1.5,-0.4) .. controls (-1.5,-1.5) and (1.5,-1.5).. (1.5,-0.4);
    \draw[very thick] (0,-1.3) node[anchor=north]{$p_0$};
    \draw[very thick] (1.5,0) node[anchor=center]{$\overline{\xi}_1^*$};
    \draw[very thick] (1.9,0) node[anchor=west]{$\star$};
\end{tikzpicture}=\frac{1}{\sqrt{d_{p_0}d_{p_1}}}\cdot
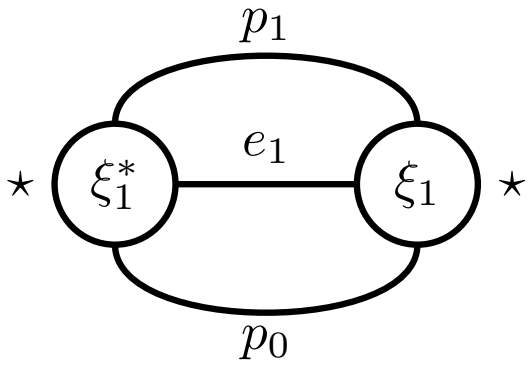
\begin{tikzpicture}
    
    \draw[very thick] (-.6,0) -- (.6,0);
    \draw[very thick] (0,0) node[anchor=south]{$e_1$};

    \draw[very thick] (-1,0) circle (.4);
    \draw[very thick] (-1,0.4) .. controls (-1,1) and (1,1).. (1,0.4);
    \draw[very thick] (0,.8) node[anchor=south]{$p_1$};
    \draw[very thick] (-1,0) node[anchor=center]{$\xi_1^*$};
    \draw[very thick] (-1.4,0) node[anchor=east]{$\star$};

    \draw[very thick] (1,0) circle (.4);
    \draw[very thick] (-1,-0.4) .. controls (-1,-1) and (1,-1).. (1,-0.4);
    \draw[very thick] (0,-.8) node[anchor=north]{$p_0$};
    \draw[very thick] (1,0) node[anchor=center]{$\xi_1$};
    \draw[very thick] (1.4,0) node[anchor=west]{$\star$};
\end{tikzpicture}\\
            &=\frac{1}{\sqrt{d_{p_0}d_{p_1}}}\cdot
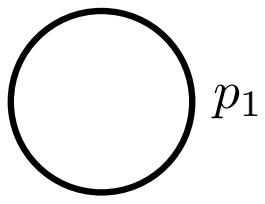
\begin{tikzpicture}
    \draw[very thick] (0,0) circle (.6);
    \draw[very thick] (0.6,0) node[anchor=west]{$p_1$};
\end{tikzpicture}=\sqrt{\frac{d_{p_1}}{d_{p_0}}}.
        \end{align*}
        In the third identity, we used the fact that $\xi_1$ is an orthonormal basis element.
        \begin{align*}
            \left(\begin{tikzpicture}
    \draw[very thick] (0,0) circle (.6);
    \draw[very thick] (0,-.6) -- (0,.6);
    \draw[very thick] (0,0) node[anchor=west]{$e_1$};
    \draw[very thick] (-.6,0) node[anchor=east]{$\star$};
\end{tikzpicture}\ (\iota(1))\right)_{\xi_1\overline{\xi_1}}
            &=\left(\sum_{\xi\in\pi^{-1}(e_1)}\begin{tikzpicture}
    \draw[very thick] (0,0) circle (.6);
    \draw[very thick] (0,-.6) -- (0,.6);
    \draw[very thick] (0,0) node[anchor=west]{$\xi$};
    \draw[very thick] (-.6,0) node[anchor=east]{$\star$};
\end{tikzpicture}(\iota(1))\right)_{\xi_1\overline{\xi_1}}=\left(\sum_{\xi\in\pi^{-1}(e_1)}\begin{tikzpicture}
    \draw[very thick] (0,0) circle (.6);
    \draw[very thick] (0,-.6) -- (0,.6);
    \draw[very thick] (0,0) node[anchor=west]{$\xi$};
    \draw[very thick] (-.6,0) node[anchor=east]{$\star$};
\end{tikzpicture}(1)\right)_{\xi_1\overline{\xi_1}}\\
            &=\left(\sum_{\xi\in\pi^{-1}(e_1)}\begin{tikzpicture}
    \draw[very thick] (0,0) circle (.6);
    \draw[very thick] (0,-.6) -- (0,.6);
    \draw[very thick] (0,0) node[anchor=west]{$\xi$};
    \draw[very thick] (-.6,0) node[anchor=east]{$\star$};
\end{tikzpicture}\right)_{\xi_1\overline{\xi_1}}=\sqrt{\frac{d_{p_1}}{d_{p_0}}}.
        \end{align*}
        \item[Tensor Product]
        Let $l^1,l^2, l^3,l^4$ be paths such that $l^1\overline{l^4}$, $l^2\overline{l^3}$, and $l=l^1l^2\overline{l^3}\ \overline{l^4}$ are cycles. Let $\gamma=\xi^1\xi^2\overline{\xi^3}\ \overline{\xi^4}\in \pi^{-1}(l)$ with $\xi^i\in\pi^{-1}(l^i)$ for $1\le i\le 4$. Set $p_a=r(\xi^1)=s(\xi^2)$, $p_b=r(\xi^2)=s(\overline{\xi^3})$, and $p_c=r(\overline{\xi^3})=s(\overline{\xi^4})$.
        For $x\in \mathcal{P}_{l^1\overline{l^4}}$ and $y\in \mathcal{P}_{l^2\overline{l^3}}$ we have the following:
        \begin{align*}
            &\iota\left(
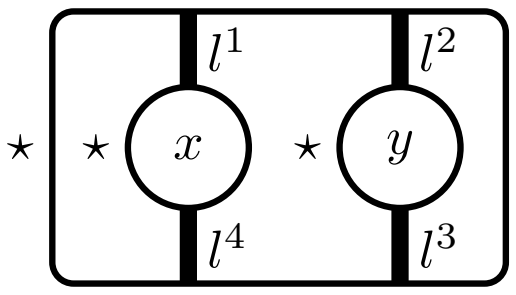
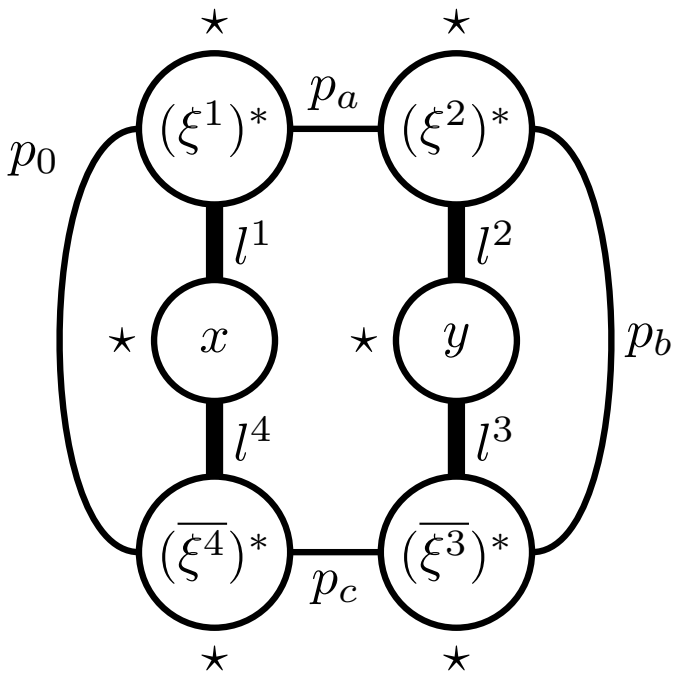
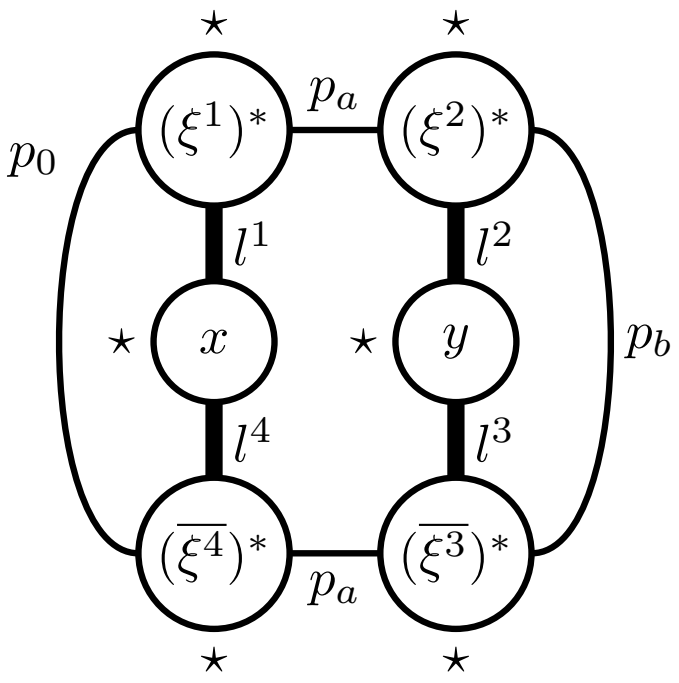
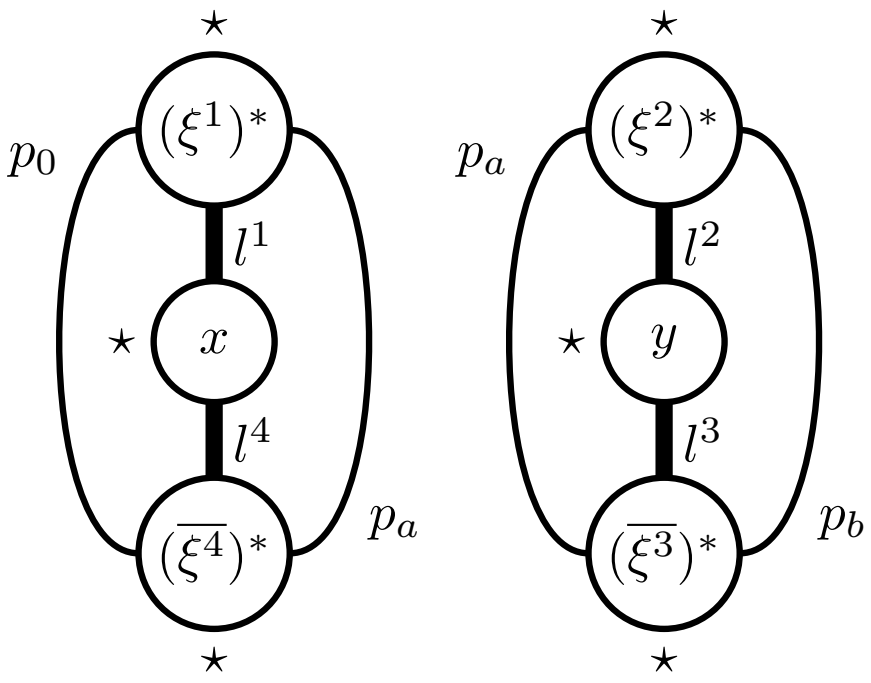
\begin{tikzpicture}
    \draw[very thick, rounded corners] (-1.5,-.9)rectangle(1.5,.9);
    \draw (-1.5,0) node[anchor=east]{$\star$};
    
    \draw[very thick] (-.6,0) circle (.4);
    \draw[very thick] (-.6,0) node[anchor=center]{$x$};
    \filldraw[fill=black] (-.65,0.4) rectangle (-.55,.9);
    \draw (-.6,0.65) node[anchor=west]{$l^1$};
    \filldraw[fill=black] (-.65,-0.4) rectangle (-.55,-.9);
    \draw (-.6,-0.65) node[anchor=west]{$l^4$};
    \draw (-1,0) node[anchor=east]{$\star$};
    
    \draw[very thick] (.8,0) circle (.4);
    \draw (.8,0) node[anchor=center]{$y$};
    \filldraw[fill=black] (.85,0.4) rectangle (.75,.9);
    \draw (.8,0.65) node[anchor=west]{$l^2$};
    \filldraw[fill=black] (.85,-0.4) rectangle (.75,-.9);
    \draw (.8,-0.65) node[anchor=west]{$l^3$};
    \draw (.4,0) node[anchor=east]{$\star$};
\end{tikzpicture}\ \right)_{\gamma}=\frac{1}{d_{p_0}}\cdot\begin{tikzpicture}

    \draw[very thick] (-.8,0) circle (.4);
    \draw[very thick] (-.8,0) node[anchor=center]{$x$};
    \filldraw[fill=black] (-.85,0.4) rectangle (-.75,.9);
    \draw (-.8,0.65) node[anchor=west]{$l^1$};
    \filldraw[fill=black] (-.85,-0.4) rectangle (-.75,-.9);
    \draw (-.8,-0.65) node[anchor=west]{$l^4$};
    \draw (-1.2,0) node[anchor=east]{$\star$};

    \draw[very thick] (-.8,1.4) circle (.5);
    \draw[very thick] (-.8,1.4) node[anchor=center]{$(\xi^1)^*$};
    \draw (-.8,1.9) node[anchor=south]{$\star$};
    \draw[very thick] (-.3,1.4) -- (.3,1.4);
    \draw (0,1.4) node[anchor=south]{$p_a$};

    \draw[very thick] (-.8,-1.4) circle (.5);
    \draw[very thick] (-.8,-1.4) node[anchor=center]{$(\overline{\xi^4})^*$};
    \draw (-.8,-1.9) node[anchor=north]{$\star$};
    \draw[very thick] (-1.3,-1.4) .. controls (-2,-1.4) and (-2,1.4)..(-1.3,1.4);
    \draw (-1.7,1.2) node[anchor=east]{$p_0$};

    \draw[very thick] (.8,0) circle (.4);
    \draw (.8,0) node[anchor=center]{$y$};
    \filldraw[fill=black] (.85,0.4) rectangle (.75,.9);
    \draw (.8,0.65) node[anchor=west]{$l^2$};
    \filldraw[fill=black] (.85,-0.4) rectangle (.75,-.9);
    \draw (.8,-0.65) node[anchor=west]{$l^3$};
    \draw (.4,0) node[anchor=east]{$\star$};

    \draw[very thick] (.8,1.4) circle (.5);
    \draw[very thick] (.8,1.4) node[anchor=center]{$(\xi^2)^*$};
    \draw (.8,1.9) node[anchor=south]{$\star$};
    \draw[very thick] (-.3,-1.4) -- (.3,-1.4);
    \draw (0,-1.4) node[anchor=north]{$p_c$};
    
    \draw[very thick] (.8,-1.4) circle (.5);
    \draw[very thick] (.8,-1.4) node[anchor=center]{$(\overline{\xi^3})^*$};
    \draw (.8,-1.9) node[anchor=north]{$\star$};
    \draw[very thick] (1.3,-1.4) .. controls (2,-1.4) and (2,1.4)..(1.3,1.4);
    \draw (1.8,0) node[anchor=west]{$p_b$};
\end{tikzpicture}\\
            &=\frac{\delta_{p_a=p_c}}{d_{p_0}}\cdot\begin{tikzpicture}

    \draw[very thick] (-.8,0) circle (.4);
    \draw[very thick] (-.8,0) node[anchor=center]{$x$};
    \filldraw[fill=black] (-.85,0.4) rectangle (-.75,.9);
    \draw (-.8,0.65) node[anchor=west]{$l^1$};
    \filldraw[fill=black] (-.85,-0.4) rectangle (-.75,-.9);
    \draw (-.8,-0.65) node[anchor=west]{$l^4$};
    \draw (-1.2,0) node[anchor=east]{$\star$};

    \draw[very thick] (-.8,1.4) circle (.5);
    \draw[very thick] (-.8,1.4) node[anchor=center]{$(\xi^1)^*$};
    \draw (-.8,1.9) node[anchor=south]{$\star$};
    \draw[very thick] (-.3,1.4) -- (.3,1.4);
    \draw (0,1.4) node[anchor=south]{$p_a$};

    \draw[very thick] (-.8,-1.4) circle (.5);
    \draw[very thick] (-.8,-1.4) node[anchor=center]{$(\overline{\xi^4})^*$};
    \draw (-.8,-1.9) node[anchor=north]{$\star$};
    \draw[very thick] (-1.3,-1.4) .. controls (-2,-1.4) and (-2,1.4)..(-1.3,1.4);
    \draw (-1.7,1.2) node[anchor=east]{$p_0$};

    \draw[very thick] (.8,0) circle (.4);
    \draw (.8,0) node[anchor=center]{$y$};
    \filldraw[fill=black] (.85,0.4) rectangle (.75,.9);
    \draw (.8,0.65) node[anchor=west]{$l^2$};
    \filldraw[fill=black] (.85,-0.4) rectangle (.75,-.9);
    \draw (.8,-0.65) node[anchor=west]{$l^3$};
    \draw (.4,0) node[anchor=east]{$\star$};

    \draw[very thick] (.8,1.4) circle (.5);
    \draw[very thick] (.8,1.4) node[anchor=center]{$(\xi^2)^*$};
    \draw (.8,1.9) node[anchor=south]{$\star$};
    \draw[very thick] (-.3,-1.4) -- (.3,-1.4);
    \draw (0,-1.4) node[anchor=north]{$p_a$};
    
    \draw[very thick] (.8,-1.4) circle (.5);
    \draw[very thick] (.8,-1.4) node[anchor=center]{$(\overline{\xi^3})^*$};
    \draw (.8,-1.9) node[anchor=north]{$\star$};
    \draw[very thick] (1.3,-1.4) .. controls (2,-1.4) and (2,1.4)..(1.3,1.4);
    \draw (1.8,0) node[anchor=west]{$p_b$};
\end{tikzpicture}=\frac{\delta_{p_a=p_c}}{d_{p_0}d_{p_a}}\cdot\begin{tikzpicture}

    \draw[very thick] (0,0) circle (.4);
    \draw[very thick] (0,0) node[anchor=center]{$x$};
    \filldraw[fill=black] (-.05,0.4) rectangle (0.05,.9);
    \draw (0,0.65) node[anchor=west]{$l^1$};
    \filldraw[fill=black] (-.05,-0.4) rectangle (.05,-.9);
    \draw (0,-0.65) node[anchor=west]{$l^4$};
    \draw (-.4,0) node[anchor=east]{$\star$};

    \draw[very thick] (0,1.4) circle (.5);
    \draw[very thick] (0,1.4) node[anchor=center]{$(\xi^1)^*$};
    \draw (0,1.9) node[anchor=south]{$\star$};
    \draw[very thick] (.5,-1.4) .. controls (1.2,-1.4) and (1.2,1.4)..(0.5,1.4);
    \draw (0.9,-1.2) node[anchor=west]{$p_a$};

    \draw[very thick] (0,-1.4) circle (.5);
    \draw[very thick] (0,-1.4) node[anchor=center]{$(\overline{\xi^4})^*$};
    \draw (0,-1.9) node[anchor=north]{$\star$};
    \draw[very thick] (-.5,-1.4) .. controls (-1.2,-1.4) and (-1.2,1.4)..(-.5,1.4);
    \draw (-.9,1.2) node[anchor=east]{$p_0$};

\end{tikzpicture}\begin{tikzpicture}

    \draw[very thick] (0,0) circle (.4);
    \draw[very thick] (0,0) node[anchor=center]{$y$};
    \filldraw[fill=black] (-.05,0.4) rectangle (0.05,.9);
    \draw (0,0.65) node[anchor=west]{$l^2$};
    \filldraw[fill=black] (-.05,-0.4) rectangle (.05,-.9);
    \draw (0,-0.65) node[anchor=west]{$l^3$};
    \draw (-.4,0) node[anchor=east]{$\star$};

    \draw[very thick] (0,1.4) circle (.5);
    \draw[very thick] (0,1.4) node[anchor=center]{$(\xi^2)^*$};
    \draw (0,1.9) node[anchor=south]{$\star$};
    \draw[very thick] (.5,-1.4) .. controls (1.2,-1.4) and (1.2,1.4)..(0.5,1.4);
    \draw (0.9,-1.2) node[anchor=west]{$p_b$};

    \draw[very thick] (0,-1.4) circle (.5);
    \draw[very thick] (0,-1.4) node[anchor=center]{$(\overline{\xi^3})^*$};
    \draw (0,-1.9) node[anchor=north]{$\star$};
    \draw[very thick] (-.5,-1.4) .. controls (-1.2,-1.4) and (-1.2,1.4)..(-.5,1.4);
    \draw (-.9,1.2) node[anchor=east]{$p_a$};

\end{tikzpicture}
        \end{align*}
        We used Schur's lemma (Lemma \ref{schur}) in the second identity and the fact that $p_a$ is simple in the third identity.
        \begin{align*}
            &\left(\sum_{\widetilde{\gamma}}
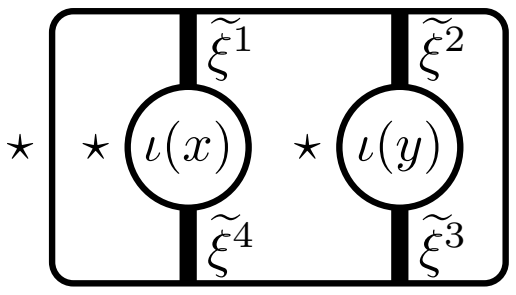
\begin{tikzpicture}
    \draw[very thick, rounded corners] (-1.5,-.9)rectangle(1.5,.9);
    \draw (-1.5,0) node[anchor=east]{$\star$};
    
    \draw[very thick] (-.6,0) circle (.4);
    \draw[very thick] (-.6,0) node[anchor=center]{$\iota(x)$};
    \filldraw[fill=black] (-.65,0.4) rectangle (-.55,.9);
    \draw (-.6,0.65) node[anchor=west]{$\widetilde{\xi}^1$};
    \filldraw[fill=black] (-.65,-0.4) rectangle (-.55,-.9);
    \draw (-.6,-0.65) node[anchor=west]{$\widetilde{\xi}^4$};
    \draw (-1,0) node[anchor=east]{$\star$};
    
    \draw[very thick] (.8,0) circle (.4);
    \draw (.8,0) node[anchor=center]{$\iota(y)$};
    \filldraw[fill=black] (.85,0.4) rectangle (.75,.9);
    \draw (.8,0.65) node[anchor=west]{$\widetilde{\xi}^2$};
    \filldraw[fill=black] (.85,-0.4) rectangle (.75,-.9);
    \draw (.8,-0.65) node[anchor=west]{$\widetilde{\xi}^3$};
    \draw (.4,0) node[anchor=east]{$\star$};
\end{tikzpicture}\ \right)_{\gamma}=\delta_{p_a=p_c}\left[\iota(x)_{\xi^1\overline{\xi^4}}\right]\left[\iota(y)_{\xi^2\overline{\xi^3}}\right]\sqrt{\frac{d_{p_0}^2}{\lambda(\xi^1\overline{\xi^4})}}\sqrt{\frac{d_{p_a}^2}{\lambda(\xi^2\overline{\xi^3})}}\frac{\prod_{\substack{1\le i\le n,\\i\ne a}}d_{p_i}}{\sqrt{\lambda(\gamma)d_{p_0}^2}}\\
            &=\delta_{p_a=p_c}\left[\iota(x)_{\xi^1\overline{\xi^4}}\right]\left[\iota(y)_{\xi^2\overline{\xi^3}}\right]=\frac{\delta_{p_a=p_c}}{d_{p_0}d_{p_a}}\cdot
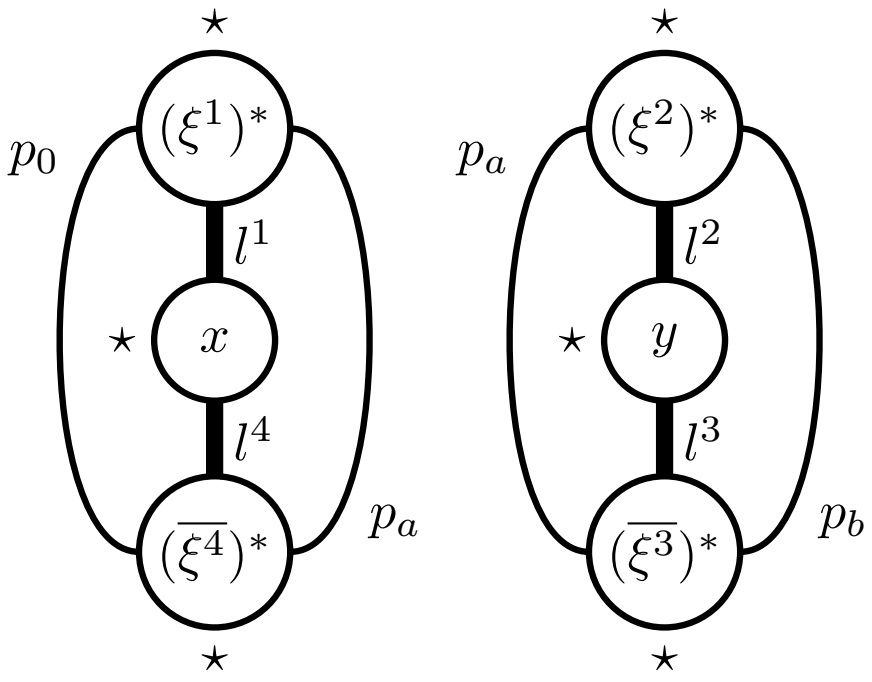
\begin{tikzpicture}

    \draw[very thick] (0,0) circle (.4);
    \draw[very thick] (0,0) node[anchor=center]{$x$};
    \filldraw[fill=black] (-.05,0.4) rectangle (0.05,.9);
    \draw (0,0.65) node[anchor=west]{$l^1$};
    \filldraw[fill=black] (-.05,-0.4) rectangle (.05,-.9);
    \draw (0,-0.65) node[anchor=west]{$l^4$};
    \draw (-.4,0) node[anchor=east]{$\star$};

    \draw[very thick] (0,1.4) circle (.5);
    \draw[very thick] (0,1.4) node[anchor=center]{$(\xi^1)^*$};
    \draw (0,1.9) node[anchor=south]{$\star$};
    \draw[very thick] (.5,-1.4) .. controls (1.2,-1.4) and (1.2,1.4)..(0.5,1.4);
    \draw (0.9,-1.2) node[anchor=west]{$p_a$};

    \draw[very thick] (0,-1.4) circle (.5);
    \draw[very thick] (0,-1.4) node[anchor=center]{$(\overline{\xi^4})^*$};
    \draw (0,-1.9) node[anchor=north]{$\star$};
    \draw[very thick] (-.5,-1.4) .. controls (-1.2,-1.4) and (-1.2,1.4)..(-.5,1.4);
    \draw (-.9,1.2) node[anchor=east]{$p_0$};

\end{tikzpicture}\begin{tikzpicture}

    \draw[very thick] (0,0) circle (.4);
    \draw[very thick] (0,0) node[anchor=center]{$y$};
    \filldraw[fill=black] (-.05,0.4) rectangle (0.05,.9);
    \draw (0,0.65) node[anchor=west]{$l^2$};
    \filldraw[fill=black] (-.05,-0.4) rectangle (.05,-.9);
    \draw (0,-0.65) node[anchor=west]{$l^3$};
    \draw (-.4,0) node[anchor=east]{$\star$};

    \draw[very thick] (0,1.4) circle (.5);
    \draw[very thick] (0,1.4) node[anchor=center]{$(\xi^2)^*$};
    \draw (0,1.9) node[anchor=south]{$\star$};
    \draw[very thick] (.5,-1.4) .. controls (1.2,-1.4) and (1.2,1.4)..(0.5,1.4);
    \draw (0.9,-1.2) node[anchor=west]{$p_b$};

    \draw[very thick] (0,-1.4) circle (.5);
    \draw[very thick] (0,-1.4) node[anchor=center]{$(\overline{\xi^3})^*$};
    \draw (0,-1.9) node[anchor=north]{$\star$};
    \draw[very thick] (-.5,-1.4) .. controls (-1.2,-1.4) and (-1.2,1.4)..(-.5,1.4);
    \draw (-.9,1.2) node[anchor=east]{$p_a$};

\end{tikzpicture}
        \end{align*}
        where the sum is taken over all cycles $\widetilde{\gamma}=\widetilde{\xi}^1\widetilde{\xi}^2\overline{\widetilde{\xi}^3}\ \overline{\widetilde{\xi}^4}\in \pi^{-1}(l)$ such that $r(\widetilde{\xi}^1)=s(\widetilde{\xi}^2)=s(\widetilde{\xi}^3)=r(\widetilde{\xi}^4)$.
        \item[Multiplication]
        Let $l^1,l^2,l^3$ be paths in $G$ such that $s(l^1)=s(l^2)=s(l^3)$ and $r(l^1)=r(l^2)=r(l^3)$ and let $\gamma^1,\gamma^3$ be paths in $\Gamma(\mathcal{P})$ such that $\gamma^1\in\pi^{-1}(l^1)$, $\gamma^3\in\pi^{-1}(l^3)$ and $\gamma=\gamma^1\overline{\gamma^3}$ is a cycle and $p_a=r(\gamma^1)=r(\gamma^3)$.
        Let $K\subseteq \prod_{i=1}^3\pi^{-1}(l^i)$ be the set of triples $(\widetilde{\gamma}^1,\widetilde{\gamma}^2,\widetilde{\gamma}^3)$ such that $s(\widetilde{\gamma}^1)=s(\widetilde{\gamma}^2)=s(\widetilde{\gamma}^3)$ and $r(\widetilde{\gamma}^1)=r(\widetilde{\gamma}^2)=r(\widetilde{\gamma}^3)$. Then for $x\in \mathcal{P}_{l^1\overline{l^2}}$ and $y\in \mathcal{P}_{l^2\overline{l^3}}$
        . 
        \begin{align*}
            &\left(\sum_{(\widetilde{\gamma}^1,\widetilde{\gamma}^2,\widetilde{\gamma}^3)\in K}
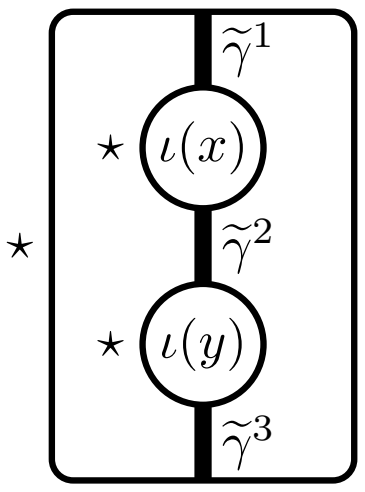
\begin{tikzpicture}
    \draw[very thick, rounded corners] (-1,-1.55)rectangle(1,1.55);
    \draw (-1,0) node[anchor=east]{$\star$};

    \filldraw[fill=black] (-.05,1.05) rectangle (.05,1.55);
    \draw (0,1.3) node[anchor=west]{$\widetilde{\gamma}^1$};
    
    \draw[very thick] (0,0.65) circle (.4);
    \draw[very thick] (0,0.65) node[anchor=center]{$\iota(x)$};
    \draw (-.4,0.65) node[anchor=east]{$\star$};
    
    \filldraw[fill=black] (-.05,-0.25) rectangle (.05,.25);
    \draw (0,0) node[anchor=west]{$\widetilde{\gamma}^2$};
    
    \draw[very thick] (0,-0.65) circle (.4);
    \draw (0,-.65) node[anchor=center]{$\iota(y)$};
    \draw (-.4,-.65) node[anchor=east]{$\star$};
    
    \filldraw[fill=black] (-.05,-1.05) rectangle (.05,-1.55);
    \draw (0,-1.3) node[anchor=west]{$\widetilde{\gamma}^3$};
    
\end{tikzpicture}\ \right)_{\gamma}
            =\left(\sum_{\tilde{\gamma}^2:\ (\gamma^1,\widetilde{\gamma}^2,\gamma^3)\in K}\begin{tikzpicture}
    \draw[very thick, rounded corners] (-1,-1.55)rectangle(1,1.55);
    \draw (-1,0) node[anchor=east]{$\star$};

    \filldraw[fill=black] (-.05,1.05) rectangle (.05,1.55);
    \draw (0,1.3) node[anchor=west]{$\gamma^1$};
    
    \draw[very thick] (0,0.65) circle (.4);
    \draw[very thick] (0,0.65) node[anchor=center]{$\iota(x)$};
    \draw (-.4,0.65) node[anchor=east]{$\star$};
    
    \filldraw[fill=black] (-.05,-0.25) rectangle (.05,.25);
    \draw (0,0) node[anchor=west]{$\widetilde{\gamma}^2$};
    
    \draw[very thick] (0,-0.65) circle (.4);
    \draw (0,-.65) node[anchor=center]{$\iota(y)$};
    \draw (-.4,-.65) node[anchor=east]{$\star$};
    
    \filldraw[fill=black] (-.05,-1.05) rectangle (.05,-1.55);
    \draw (0,-1.3) node[anchor=west]{$\gamma^3$};
    
\end{tikzpicture}\ \right)_{\gamma}\\
            &=\sum_{\tilde{\gamma}^2:\ (\gamma^1,\widetilde{\gamma}^2,\gamma^3)\in K}\iota(x)_{\gamma^1\overline{\widetilde{\gamma}^2}} \iota(y)_{\widetilde{\gamma}^2\overline{\gamma^3}}\sqrt{\frac{d_{p_0}^2}{\lambda(\gamma^1\overline{\widetilde{\gamma}^2})}}\sqrt{\frac{d_{p_0}^2}{\lambda(\widetilde{\gamma}^2\overline{\gamma^3})}}\frac{d_{p_0}d_{p_a}\prod_q d_q}{\sqrt{\lambda(\gamma^1\overline{\gamma^3})d_{p_0}^2}}\\
            &=\sum_{\tilde{\gamma}^2:\ (\gamma^1,\widetilde{\gamma}^2,\gamma^3)\in K}\iota(x)_{\gamma^1\overline{\widetilde{\gamma}^2}}\iota(y)_{\widetilde{\gamma}^2\overline{\gamma^3}}d_{p_0}^{1/2}d_{p_a}^{-1/2}.
        \end{align*}
        where the product $\prod_q d_q$ is taken over all the non-endpoints in $\gamma^1,\widetilde{\gamma}^2,\gamma^3$. Note that 
        \begin{align*}
            &\sum_{\tilde{\gamma}^2:\ (\gamma^1,\widetilde{\gamma}^2,\gamma^3)\in K}\iota(x)_{\gamma^1\overline{\widetilde{\gamma}^2}}\iota(y)_{\widetilde{\gamma}^2\overline{\gamma^3}}d_{p_0}^{1/2}d_{p_a}^{-1/2}\\
            &=\sum_{\tilde{\gamma}^2:\ (\gamma^1,\widetilde{\gamma}^2,\gamma^3)\in K}d_{p_0}^{-3/2}d_{p_a}^{-1/2}\cdot
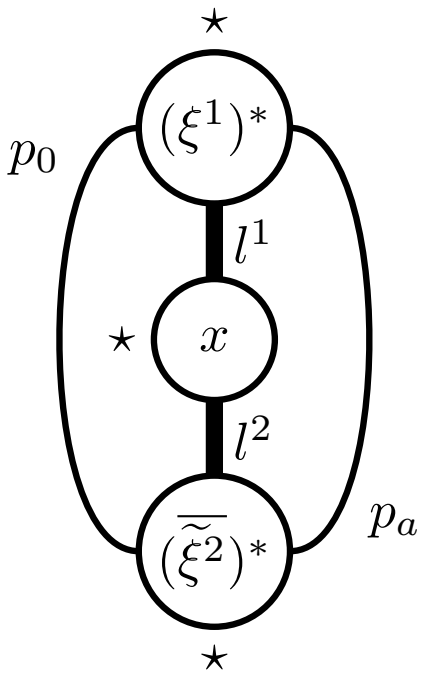
\begin{tikzpicture}

    \draw[very thick] (0,0) circle (.4);
    \draw[very thick] (0,0) node[anchor=center]{$x$};
    \filldraw[fill=black] (-.05,0.4) rectangle (0.05,.9);
    \draw (0,0.65) node[anchor=west]{$l^1$};
    \filldraw[fill=black] (-.05,-0.4) rectangle (.05,-.9);
    \draw (0,-0.65) node[anchor=west]{$l^2$};
    \draw (-.4,0) node[anchor=east]{$\star$};

    \draw[very thick] (0,1.4) circle (.5);
    \draw[very thick] (0,1.4) node[anchor=center]{$(\xi^1)^*$};
    \draw (0,1.9) node[anchor=south]{$\star$};
    \draw[very thick] (.5,-1.4) .. controls (1.2,-1.4) and (1.2,1.4)..(0.5,1.4);
    \draw (0.9,-1.2) node[anchor=west]{$p_a$};

    \draw[very thick] (0,-1.4) circle (.5);
    \draw[very thick] (0,-1.4) node[anchor=center]{$(\overline{\widetilde{\xi}^2})^*$};
    \draw (0,-1.9) node[anchor=north]{$\star$};
    \draw[very thick] (-.5,-1.4) .. controls (-1.2,-1.4) and (-1.2,1.4)..(-.5,1.4);
    \draw (-.9,1.2) node[anchor=east]{$p_0$};

\end{tikzpicture}
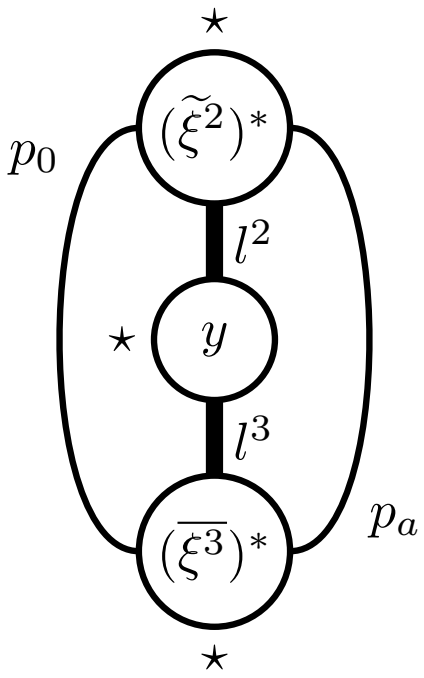
\begin{tikzpicture}

    \draw[very thick] (0,0) circle (.4);
    \draw[very thick] (0,0) node[anchor=center]{$y$};
    \filldraw[fill=black] (-.05,0.4) rectangle (0.05,.9);
    \draw (0,0.65) node[anchor=west]{$l^2$};
    \filldraw[fill=black] (-.05,-0.4) rectangle (.05,-.9);
    \draw (0,-0.65) node[anchor=west]{$l^3$};
    \draw (-.4,0) node[anchor=east]{$\star$};

    \draw[very thick] (0,1.4) circle (.5);
    \draw[very thick] (0,1.4) node[anchor=center]{$(\widetilde{\xi}^2)^*$};
    \draw (0,1.9) node[anchor=south]{$\star$};
    \draw[very thick] (.5,-1.4) .. controls (1.2,-1.4) and (1.2,1.4)..(0.5,1.4);
    \draw (0.9,-1.2) node[anchor=west]{$p_a$};

    \draw[very thick] (0,-1.4) circle (.5);
    \draw[very thick] (0,-1.4) node[anchor=center]{$(\overline{\xi^3})^*$};
    \draw (0,-1.9) node[anchor=north]{$\star$};
    \draw[very thick] (-.5,-1.4) .. controls (-1.2,-1.4) and (-1.2,1.4)..(-.5,1.4);
    \draw (-.9,1.2) node[anchor=east]{$p_0$};

\end{tikzpicture}\\
            &=\sum_{\tilde{\gamma}^2:\ (\gamma^1,\widetilde{\gamma}^2,\gamma^3)\in K}d_{p_0}^{-3/2}d_{p_a}^{1/2}\cdot\begin{tikzpicture}

    \draw[very thick] (0,1.4) circle (.4);
    \draw[very thick] (0,1.4) node[anchor=center]{$x$};
    \filldraw[fill=black] (-.05,1.8) rectangle (0.05,2.3);
    \draw (0,2.05) node[anchor=west]{$l^3$};
    \filldraw[fill=black,rotate=30,shift={(.05,1.21)}] (-0.25,-.05) rectangle (0.25,.05);
    \draw (-.4,1) node[anchor=north]{$l^2$};
    \draw (-.28,1.68) node[anchor=east]{$\star$};

    \draw[very thick] (0,2.8) circle (.5);
    \draw[very thick] (0,2.8) node[anchor=center]{$(\xi^1)^*$};
    \draw (0,3.3) node[anchor=south]{$\star$};
    \draw[very thick] (.5,-2.8) .. controls (1.2,-2.8) and (1.2,2.8)..(0.5,2.8);
    \draw (1,0) node[anchor=west]{$p_a$};

    \draw[very thick] (-1.21,0.7) circle (.5);
    \draw[very thick] (-1.21,0.7) node[anchor=center]{$(\overline{\widetilde{\xi}^2})^*$};
    \draw (-1.71,.7) node[anchor=east]{$\star$};
    \draw[very thick] (-1.21,1.2) .. controls (-1.21,1.4) and (-1.2,2.8)..(-.5,2.8);
    \draw (-.9,2.6) node[anchor=east]{$p_0$};

    \draw[very thick] (0,-1.4) circle (.4);
    \draw[very thick] (0,-1.4) node[anchor=center]{$y$};
    \filldraw[fill=black] (-.05,-1.8) rectangle (0.05,-2.3);
    \draw (0,-2.05) node[anchor=west]{$l^1$};
    \filldraw[fill=black,rotate=-30,shift={(.05,-1.21)}] (-0.25,-.05) rectangle (0.25,.05);
    \draw (-.4,-1) node[anchor=south]{$l^2$};
    \draw (-.28,-1.68) node[anchor=east]{$\star$};

    \draw[very thick] (0,-2.8) circle (.5);
    \draw[very thick] (0,-2.8) node[anchor=center]{$(\overline{\xi^3})^*$};
    \draw (0,-3.3) node[anchor=north]{$\star$};
    \draw (-1.21,0) node[anchor=east]{$p_a$};

    \draw[very thick] (-1.21,-0.7) circle (.5);
    \draw[very thick] (-1.21,-0.7) node[anchor=center]{$(\widetilde{\xi}^2)^*$};
    \draw (-1.71,-.7) node[anchor=east]{$\star$};
    \draw[very thick] (-1.21,-1.2) .. controls (-1.21,-1.4) and (-1.2,-2.8)..(-.5,-2.8);
    \draw (-.9,-2.6) node[anchor=east]{$p_0$};
    \draw[very thick] (-1.21,-0.2) --(-1.21,0.2);
\end{tikzpicture}=\sum_{\tilde{\gamma}^2:\ (\gamma^1,\widetilde{\gamma}^2,\gamma^3)\in K}d_{p_0}^{-1}\cdot
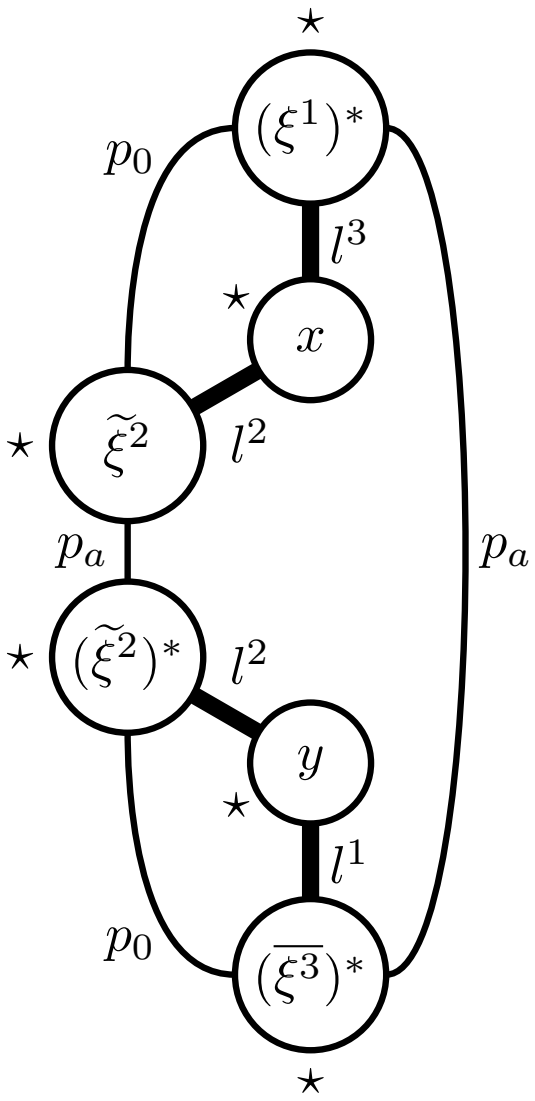
\begin{tikzpicture}

    \draw[very thick] (0,1.4) circle (.4);
    \draw[very thick] (0,1.4) node[anchor=center]{$x$};
    \filldraw[fill=black] (-.05,1.8) rectangle (0.05,2.3);
    \draw (0,2.05) node[anchor=west]{$l^3$};
    \filldraw[fill=black,rotate=30,shift={(.05,1.21)}] (-0.25,-.05) rectangle (0.25,.05);
    \draw (-.4,1) node[anchor=north]{$l^2$};
    \draw (-.28,1.68) node[anchor=east]{$\star$};

    \draw[very thick] (0,2.8) circle (.5);
    \draw[very thick] (0,2.8) node[anchor=center]{$(\xi^1)^*$};
    \draw (0,3.3) node[anchor=south]{$\star$};
    \draw[very thick] (.5,-2.8) .. controls (1.2,-2.8) and (1.2,2.8)..(0.5,2.8);
    \draw (1,0) node[anchor=west]{$p_a$};

    \draw[very thick] (-1.21,0.7) circle (.5);
    \draw[very thick] (-1.21,0.7) node[anchor=center]{$\widetilde{\xi}^2$};
    \draw (-1.71,.7) node[anchor=east]{$\star$};
    \draw[very thick] (-1.21,1.2) .. controls (-1.21,1.4) and (-1.2,2.8)..(-.5,2.8);
    \draw (-.9,2.6) node[anchor=east]{$p_0$};

    \draw[very thick] (0,-1.4) circle (.4);
    \draw[very thick] (0,-1.4) node[anchor=center]{$y$};
    \filldraw[fill=black] (-.05,-1.8) rectangle (0.05,-2.3);
    \draw (0,-2.05) node[anchor=west]{$l^1$};
    \filldraw[fill=black,rotate=-30,shift={(.05,-1.21)}] (-0.25,-.05) rectangle (0.25,.05);
    \draw (-.4,-1) node[anchor=south]{$l^2$};
    \draw (-.28,-1.68) node[anchor=east]{$\star$};

    \draw[very thick] (0,-2.8) circle (.5);
    \draw[very thick] (0,-2.8) node[anchor=center]{$(\overline{\xi^3})^*$};
    \draw (0,-3.3) node[anchor=north]{$\star$};
    \draw (-1.21,0) node[anchor=east]{$p_a$};

    \draw[very thick] (-1.21,-0.7) circle (.5);
    \draw[very thick] (-1.21,-0.7) node[anchor=center]{$(\widetilde{\xi}^2)^*$};
    \draw (-1.71,-.7) node[anchor=east]{$\star$};
    \draw[very thick] (-1.21,-1.2) .. controls (-1.21,-1.4) and (-1.2,-2.8)..(-.5,-2.8);
    \draw (-.9,-2.6) node[anchor=east]{$p_0$};
    \draw[very thick] (-1.21,-0.2) --(-1.21,0.2);
\end{tikzpicture}.
        \end{align*}
        We used the fact that $p_a$ is simple in the second identity and that 
        $\overline{(\widetilde{\xi^2})}^*=\sqrt{\frac{d_{p_0}}{d_{p_a}}}\widetilde{\xi^2}$ in the third identity. By Schur's lemma, the last part of the above identity is equal to
        \begin{align*}
            \sum_{\substack{\tilde{\gamma}^2\in\pi^{-1}(l^2),\\ s(\widetilde{\gamma}^2)=p_0}}d_{p_0}^{-1}\cdot
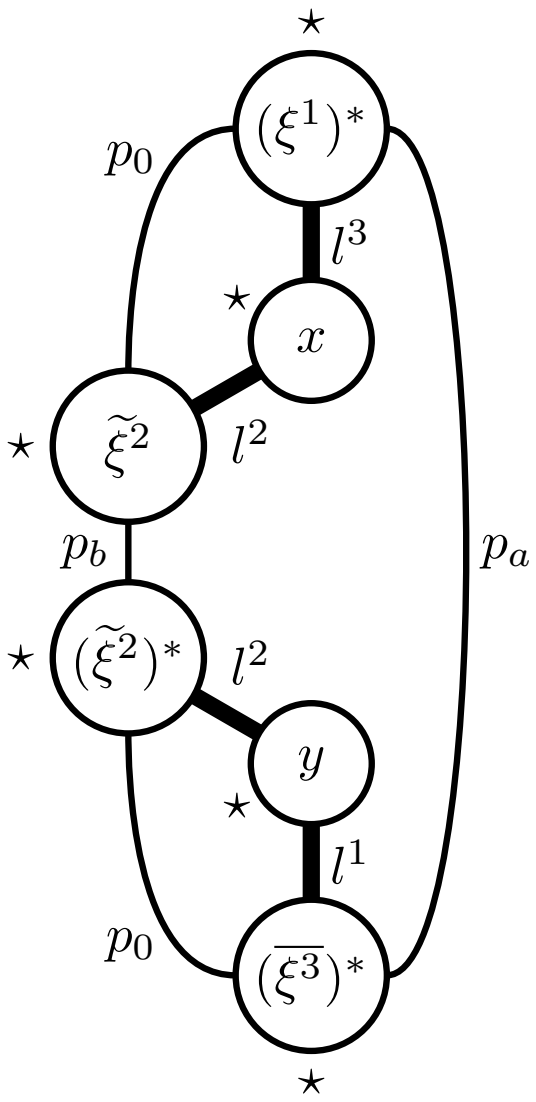
\begin{tikzpicture}

    \draw[very thick] (0,1.4) circle (.4);
    \draw[very thick] (0,1.4) node[anchor=center]{$x$};
    \filldraw[fill=black] (-.05,1.8) rectangle (0.05,2.3);
    \draw (0,2.05) node[anchor=west]{$l^3$};
    \filldraw[fill=black,rotate=30,shift={(.05,1.21)}] (-0.25,-.05) rectangle (0.25,.05);
    \draw (-.4,1) node[anchor=north]{$l^2$};
    \draw (-.28,1.68) node[anchor=east]{$\star$};

    \draw[very thick] (0,2.8) circle (.5);
    \draw[very thick] (0,2.8) node[anchor=center]{$(\xi^1)^*$};
    \draw (0,3.3) node[anchor=south]{$\star$};
    \draw[very thick] (.5,-2.8) .. controls (1.2,-2.8) and (1.2,2.8)..(0.5,2.8);
    \draw (1,0) node[anchor=west]{$p_a$};

    \draw[very thick] (-1.21,0.7) circle (.5);
    \draw[very thick] (-1.21,0.7) node[anchor=center]{$\widetilde{\xi}^2$};
    \draw (-1.71,.7) node[anchor=east]{$\star$};
    \draw[very thick] (-1.21,1.2) .. controls (-1.21,1.4) and (-1.2,2.8)..(-.5,2.8);
    \draw (-.9,2.6) node[anchor=east]{$p_0$};

    \draw[very thick] (0,-1.4) circle (.4);
    \draw[very thick] (0,-1.4) node[anchor=center]{$y$};
    \filldraw[fill=black] (-.05,-1.8) rectangle (0.05,-2.3);
    \draw (0,-2.05) node[anchor=west]{$l^1$};
    \filldraw[fill=black,rotate=-30,shift={(.05,-1.21)}] (-0.25,-.05) rectangle (0.25,.05);
    \draw (-.4,-1) node[anchor=south]{$l^2$};
    \draw (-.28,-1.68) node[anchor=east]{$\star$};

    \draw[very thick] (0,-2.8) circle (.5);
    \draw[very thick] (0,-2.8) node[anchor=center]{$(\overline{\xi^3})^*$};
    \draw (0,-3.3) node[anchor=north]{$\star$};
    \draw (-1.21,0) node[anchor=east]{$p_b$};

    \draw[very thick] (-1.21,-0.7) circle (.5);
    \draw[very thick] (-1.21,-0.7) node[anchor=center]{$(\widetilde{\xi}^2)^*$};
    \draw (-1.71,-.7) node[anchor=east]{$\star$};
    \draw[very thick] (-1.21,-1.2) .. controls (-1.21,-1.4) and (-1.2,-2.8)..(-.5,-2.8);
    \draw (-.9,-2.6) node[anchor=east]{$p_0$};
    \draw[very thick] (-1.21,-0.2) --(-1.21,0.2);
\end{tikzpicture}=d_{p_0}^{-1}\cdot
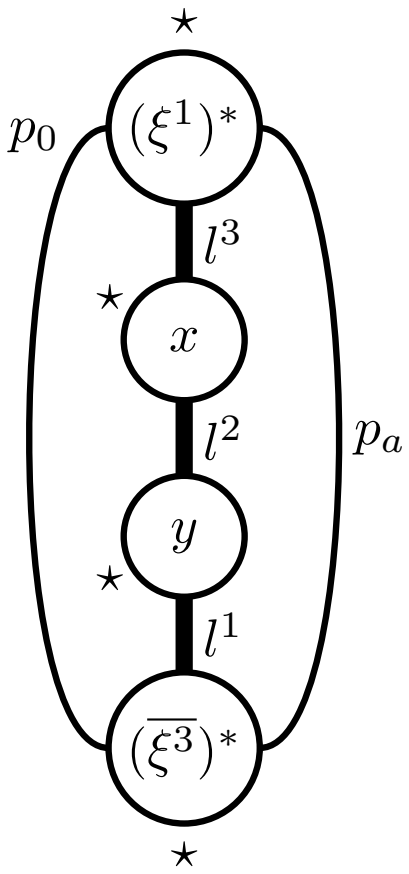
\begin{tikzpicture}

    \draw[very thick] (0,0.65) circle (.4);
    \draw[very thick] (0,0.65) node[anchor=center]{$x$};
    \filldraw[fill=black] (-.05,1.05) rectangle (0.05,1.55);
    \draw (0,1.3) node[anchor=west]{$l^3$};

    \draw (-.28,.93) node[anchor=east]{$\star$};

    \draw[very thick] (0,2.05) circle (.5);
    \draw[very thick] (0,2.05) node[anchor=center]{$(\xi^1)^*$};
    \draw (0,2.55) node[anchor=south]{$\star$};
    \draw[very thick] (.5,-2.05) .. controls (1.2,-2.05) and (1.2,2.05)..(0.5,2.05);
    \draw (1,0) node[anchor=west]{$p_a$};

    \draw[very thick] (0,-0.65) circle (.4);
    \draw[very thick] (0,-0.65) node[anchor=center]{$y$};
    \filldraw[fill=black] (-.05,-1.05) rectangle (0.05,-1.55);
    \draw (0,-1.3) node[anchor=west]{$l^1$};
    \filldraw[fill=black] (-0.05,-.25) rectangle (0.05,.25);
    \draw (0,0) node[anchor=west]{$l^2$};
    \draw (-.28,-0.93) node[anchor=east]{$\star$};

    \draw[very thick] (0,-2.05) circle (.5);
    \draw[very thick] (0,-2.05) node[anchor=center]{$(\overline{\xi^3})^*$};
    \draw (0,-2.55) node[anchor=north]{$\star$};

    \draw[very thick] (-.5,-2.05) .. controls (-1.2,-2.05) and (-1.2,2.05)..(-0.5,2.05);
    \draw (-.7,2) node[anchor=east]{$p_0$};

\end{tikzpicture}=\iota\left(
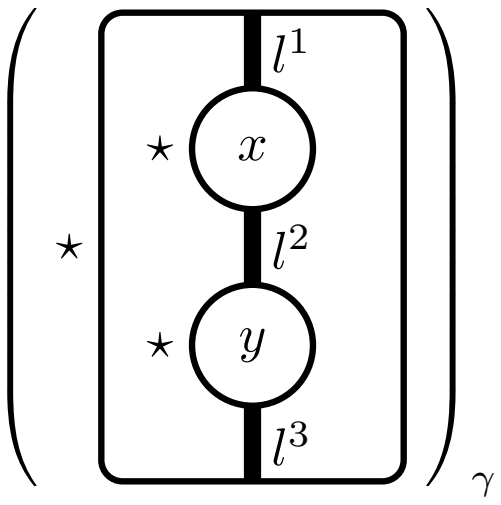
\begin{tikzpicture}
    \draw[very thick, rounded corners] (-1,-1.55)rectangle(1,1.55);
    \draw (-1,0) node[anchor=east]{$\star$};

    \filldraw[fill=black] (-.05,1.05) rectangle (.05,1.55);
    \draw (0,1.3) node[anchor=west]{$l^1$};
    
    \draw[very thick] (0,0.65) circle (.4);
    \draw (0,0.65) node[anchor=center]{$x$};
    \draw (-.4,0.65) node[anchor=east]{$\star$};
    
    \filldraw[fill=black] (-.05,-0.25) rectangle (.05,.25);
    \draw (0,0) node[anchor=west]{$l^2$};
    
    \draw[very thick] (0,-0.65) circle (.4);
    \draw (0,-.65) node[anchor=center]{$y$};
    \draw (-.4,-.65) node[anchor=east]{$\star$};
    
    \filldraw[fill=black] (-.05,-1.05) rectangle (.05,-1.55);
    \draw (0,-1.3) node[anchor=west]{$l^3$};
    
\end{tikzpicture}\ \right)_{\gamma}.
        \end{align*}
        In the first identity, $p_b=r(\widetilde{\gamma}^2)$, and we used the fact that $\{\widetilde{\xi}^2\}$ is an orthonormal basis for fixed $p_b$. Summation over all possible $b$ gives the identity.\qedhere
    \end{description}
\end{proof}

\begin{thm}[{\cite[Theorem 4.10]{MW10}}]\label{gpa embedding}
    Let $G$ be a graph and $\mathcal{P}$ be a subfactor $G$-planar algebra. The map $\iota:\mathcal{P}\rightarrow\mathcal{G}(\pi_{\mathcal{P}})$ is a $*$-embedding of a planar algebra.
\end{thm}
\begin{proof}
    By Lemma \ref{star intertwine} and \ref{intertwine}, $\iota$ is a $*$-homomorphism. To show $\iota$ is an embedding let $x\in \mathcal{P}_{l,v_0}\cap\ker\iota$. 
    Then $\iota(x^*x)=\iota(x)^*\iota(x)=0$. Since $\mathcal{P}$ is evaluable, $x^*x$ is a scalar multiple of an empty tangle. Since $\iota$ intertwines empty tangle, $x^*x=0$. Since $\mathcal{P}$ is a C*-planar algebra, $x=0$. Thus, $\ker \iota=0$.
\end{proof}

\begin{prop}\label{restriction to component}
    Suppose that $G$ is a connected graph, $\Gamma$ is a nonempty graph, $\pi:\Gamma\rightarrow G$ is a Perron-Frobenius homomorphism, and $\varepsilon:\mathcal{P}\rightarrow \mathcal{G}(\pi)$ be an $*$-embedding of a subfactor $G$-planar algebra. For a component $\Gamma_0$ of $\Gamma$, define $\varepsilon_0:\mathcal{P}\rightarrow \mathcal{G}(\pi|_{\Gamma_0})$ by $\varepsilon_0(x)_\gamma=\varepsilon(x)_{\gamma}$ for all $x\in \mathcal{P}_l$ and a cycle $\gamma$ in $\Gamma_0$ with $\pi(\gamma)=l$. Then $\varepsilon_0$ is an embedding of a planar algebra.
\end{prop}
\begin{proof}
    By Proposition \ref{component}, $\pi|_{\Gamma_0}$ is surjective. Thus, $\id_{\mathcal{G}(\pi|_{\Gamma_0})_{v,v}}\ne0$ for each vertex $v\in V^G$. Since $\Gamma_0$ is a component, it is clear that $\varepsilon_0$ is a $*$-homomorphism.
    Let $x\in\mathcal{P}_{l,v}$ with $v=s(l)$ and $x^*x=c\id_{\mathcal{P}_{v,v}}$ for some $c\ge 0$. Then $\varepsilon(x^*x)=c\id_{\mathcal{G}(\pi)_{v,v}}$, and thus $\varepsilon_0(x)^*\varepsilon_0(x)=\varepsilon_0(x^*x)=c\id_{\mathcal{G}(\pi|_{\Gamma_0})_{v,v}}$. Thus, $x=0$ if and only if $\varepsilon_0(x)=0$. 
\end{proof}
Restricting Theorem \ref{gpa embedding} to the finite depth case and applying Proposition \ref{restriction to component} yields the Jones-Penneys graph planar algebra embedding theorem \cite[Corollary 4.2]{MR2812459}.

\begin{prop}\label{stdinv}
    Let $\pi:\Gamma\rightarrow G$ be a Perron-Frobenius homomorphism, $\mathcal{P}$ be a subfactor $G$-planar algebra, and $\varepsilon:\mathcal{P}\rightarrow \mathcal{G}(\pi)$ is a $*$-embedding of planar algebra.
    Fix $p\in V^{\Gamma}$ and set $v=\pi(p)$. For $x\in \mathcal{P}_{l^1,l^2}$ with $v=s(l^1)=s(l^2)$, define $\varepsilon_p=(\varepsilon_p)_{l^1,l^2}:\mathcal{P}_{l^1,l^2}\rightarrow p\otimes\mathcal{G}(\pi)_{l^1,l^2}$ by $p\otimes \varepsilon(x)$ where $p$ is regarded as the bypass $(p,p)$. Then 
    $\varepsilon_p$ is an embedding of vector spaces satisfying 
    \begin{enumerate}
        \item $\varepsilon_p(v)=p$, 
        \item  $\varepsilon_p(\id_{\mathcal{P}_{l,l}})=\id_{p\otimes\mathcal{G}(\pi)_{l,l}}$ for all path $l$ in $G$ with $s(l)=v$
        \item $\varepsilon_p(x)\varepsilon_p(y)=\varepsilon_p(xy)$ whenever $x\in\mathcal{P}_{l^1,l^2}$, $y\in\mathcal{P}_{l^2,l^3}$ with $v=s(l^1)=s(l^2)=s(l^3)$.
        \item $\varepsilon_p(x\otimes y)=\varepsilon_p(x)\otimes \varepsilon(y)$ whenever $x\in \mathcal{P}_{l^1, l^4}$ $y\in \mathcal{P}_{l^2, l^3}$ with $v=s(l^1)=s(l_4)$
        \item $\varepsilon_p(x^*)=\varepsilon_p(x)^*$ whenever $x\in \mathcal{P}_{l^1,l^2}$ with $v=s(l^1)=s(l^2)$.
        \item Let $\psi_{l_1^{\diamond},l_2^{\diamond}}$ be as in Proposition \ref{banach iso}. If we identify $\mathcal{P}$ with its image under $\varepsilon$, then $\varepsilon_p(\psi_{l_1^{\diamond},l_2^{\diamond}}(x))=\psi_{l_1^{\diamond},l_2^{\diamond}}(\varepsilon_p(x))$.
    \end{enumerate} 
\end{prop}
\begin{proof}
    The proof of Parts 1-6 is straightforward. To show that $\varepsilon_p$ is an embedding, let $x\in\mathcal{P}_l$ with $s(l)=v$. Then $x^*x=cv$ for some $c\ge 0$, and $cp=\varepsilon_p(x^*x)=\varepsilon_p(x)^*\varepsilon_p(x)$. Thus, $\varepsilon_p(x)=0$ if and only if $x=0$.
\end{proof}

\begin{cor}
    If $\Gamma=\Gamma(\mathcal{P})$, $\varepsilon=\iota$, and $p=v\in \mathcal{P}_{v}$ in Proposition \ref{stdinv}, then $\varepsilon_p$ is a collection of vector space isomorphisms. 
\end{cor}
\begin{proof}
    The bijectivity follows from the dimension count.
\end{proof}

\begin{cor}
    Let $N\subseteq M$ be a finite index extremal $\rm{II}_1$ subfactor, $\mathcal{P}$ be its planar algebra, $N\subseteq M\subseteq M_1\subseteq M_2\subseteq \cdots$ be its Jones tower, and $(*)=1_{N'\cap N}$. Then the higher relative commutants $N'\cap M_i$ are $*$-isomorphic to $(*)\otimes\mathcal{G}(\pi_{\mathcal{P}})_{i+1,+}$, where $\mathcal{G}(\pi_{\mathcal{P}})_{i+1,+}$ denotes the usual positively shaded $(i+1)$-box space. Moreover, these identifications intertwine the trace-preserving conditional expectations between successive higher-relative commutants with the normalized right-capping maps in the graph planar algebra.
\end{cor}

\section{Change-of-Basis Automorphisms}
Construction of a subfactor planar algebra often involves identifying an embedding of an evaluable planar algebra into a graph planar algebra of the principal graph. As long as the subfactor planar algebra exists, the existence of such an embedding is guaranteed by Theorem \ref{gpa embedding}. However, prior to construction, we do not have the embedding formula \eqref{gpa embedding formula}, and identifying the embedding involves solving a large system of nonlinear equations. These equations are indeterminate as there are multiple ways to embed a subfactor planar algebra into the same graph planar algebra. Indeed, \eqref{gpa embedding formula} depends on the choice of projections $p$ and orthonormal bases $\{\xi_{p,q,e,i}\}_i$. In this section, we discuss \textit{change-of-basis} automorphisms of a graph planar algebra, which is easily generalized from \textit{multiplication operators} in \cite[Lemma 3.3]{MR2674118}. The change-of-basis automorphisms tell us some information about the equivalence of solutions, which often allows us to find a relatively simple solution in the equivalence class.
\begin{defn}\label{change-of-basis}
    Let $\pi:\Gamma\rightarrow G$ be a Perron-Frobenius homomorphism. We choose an orientation of the edges  $e\in E^{G}$. Let $\mathfrak{u}=\{u_e\}_{e\in E^{G}}$ be a collection of unitary elements such that $u_e\in\mathcal{G}(\pi)_{e,e}$ for each edge $e\in E^G$, and $u_{e}=\overline{u_e^*}$ when $e$ is a loop. (See Definition \ref{patocat}.) Define $u_{\overline{e}}\in\mathcal{G}_{\overline{e},\overline{e}}$ by $u_{\overline{e}}=\overline{u_e^*}$. For a path $l=v_0e_1v_1e_2\cdots e_nv_n$ in $G$, define $u_l$ by $u_l=u_{e_1}\otimes u_{e_2}\otimes\cdots\otimes u_{e_n}$. When $l=v$ has length $0$, then $u_v=1_v$.
    The change-of-basis automorphism $\Phi_{\mathfrak{u}}:\mathcal{G}(\pi)\rightarrow\mathcal{G}(\pi)$ associated to $\mathfrak{u}$ is given by $\Phi_{\mathfrak{u}}(x)=u_l x$ for a cycle $l$ in $G$ and $x\in \mathcal{G}(\pi)_{l}=\mathcal{G}(\pi)_{l,s(l)}$.
\end{defn}

\begin{prop}
    Let $\pi:\Gamma\rightarrow G$ be a Perron-Frobenius homomorphism and $\mathfrak{u}=\{u_e\}_{e\in E^G}$ be as in Definition \ref{change-of-basis}. Then $\Phi_{\mathfrak{u}}$ is a planar algebra $*$-automorphism of $\mathcal{G}(\pi)$.
\end{prop}
\begin{proof}
    To show that $\Phi_{\mathfrak{u}}$ is a planar algebra homomorphism, it suffices to show that $\Phi_{\mathfrak{u}}$ intertwines the action of the fundamental tangles by Proposition \ref{gentangle}.
    \begin{description}
        \item[Empty Tangle] The map $\Phi_{\mathfrak{u}}$ is the identity on $\mathcal{G}(\pi)_{v}$ for any $v\in V^{G}$.
        \item[Identity] For any $e\in E^{G}$ the map $\Phi_{\mathfrak{u}}$ preserves the identity in $\mathcal{G}(\pi)_{e\overline{e}}$, since $\Phi_{\mathfrak{u}}$ acts on $\mathcal{G}(\pi)_{e,e}$ by $\Ad(u_e)$.
        \item[Tensor Product]
        Let $l^1,l^2, l^3,l^4$ be paths such that $l^1\overline{l^4}$, $l^2\overline{l^3}$, and $l=l^1l^2\overline{l^3}\ \overline{l^4}$ are cycles. Suppose $x\in \mathcal{G}(\pi)_{l^1,l^4}$ and $y\in \mathcal{G}(\pi)_{l^2,l^3}$. Then $\Phi_{\mathfrak{u}}(x)\otimes \Phi_{\mathfrak{u}}(y)=(u_{l^1} \otimes u_{l^2} \otimes u_{\overline{l^3}} \otimes u_{\overline{l^4}}) (x\otimes y)=\Phi_{\mathfrak{u}}(x\otimes y)$.
        
        \item[Multiplication]
        Let $l^1,l^2,l^3$ be paths in $G$ such that $s(l^1)=s(l^2)=s(l^3)$ and $r(l^1)=r(l^2)=r(l^3)$. Suppose $x\in \mathcal{G}(\pi)_{l^1,l^2}$ and $y\in \mathcal{G}(\pi)_{l^2,l^3}$. Then $\Phi_{\mathfrak{u}}(x)\Phi_{\mathfrak{u}}(y)=\left(u_{l^1}x\overline{u_{\overline{l^2}}}\right)\left(u_{l^2}y\overline{u_{\overline{l^3}}}\right)=\left(u_{l^1}xu_{l^2}^*\right)\left(u_{l^2}y\overline{u_{\overline{l^3}}}\right)=u_{l^1}xy\overline{u_{\overline{l^3}}}=\Phi_{\mathfrak{u}}(xy)$.
    \end{description}
    Clearly, $\Phi_{\mathfrak{u}}$ is a $*$-homomorphism, since for $x\in\mathcal{G}(\pi)_{l}$ $\Phi_{\mathfrak{u}}(x)^*=(u_{l} x)^*=\overline{u_{l}^*}x^*=u_{\overline{l}}x^*=\Phi_{u}(x^*)$. Define a collection of unitaries $\mathfrak{u}^*$ by $\mathfrak{u}^*=\{u_e^*\}_{e\in E^G}$. Then $\Phi_{\mathfrak{u}^*}$ is the inverse of $\Phi_{\mathfrak{u}}$. Therefore, $\Phi_{\mathfrak{u}}$ is a $*$-automorphism.
\end{proof}

\begin{rmk}
    Choosing $\mathfrak{u}$ in Definition \ref{change-of-basis} is equivalent to choosing unitaries $u_{e,v,w}$ from $\mathcal{G}(\pi)_{e,\overline{e},v,w}$ with analogous properties for all $e\in E^G$ and $v,w\in V^{\Gamma}$ with $v\sim_{\pi^{-1}(e)} w$. In many instances, $\Gamma$ is a simple graph. Thus, the unitaries $u_{e,v,w}$ become unimodular scalars, and $\Phi_{\mathfrak{u}}$ induces an automorphism on $\mathcal{G}(\Gamma)$. 
\end{rmk}

\bibliographystyle{alpha}
\bibliography{Reference}{}

\newcommand{\etalchar}[1]{$^{#1}$}
\begin{thebibliography}{GMP{\etalchar{+}}23}

\bibitem[BC25]{BCgpa23}
D.~Bisch and J.~C\'aceres.
\newblock Graph planar algebra embeddings and infinite depth subfactors.
\newblock {\em Internat. J. Math.}, 36(13):Paper No. 2550052, 31, 2025.

\bibitem[Bur10]{MR2674118}
R.~D. Burstein.
\newblock Automorphisms of the bipartite graph planar algebra.
\newblock {\em J. Funct. Anal.}, 259(9):2384--2403, 2010.

\bibitem[Che24]{MR4721020}
Q.~Chen.
\newblock Standard {$\lambda$}-lattices, rigid {$\rm C^*$} tensor categories, and (bi)modules.
\newblock {\em Doc. Math.}, 29(2):247--341, 2024.

\bibitem[CHPS21]{MR4227743}
D.~Coles, P.~Huston, D.~Penneys, and S.~Srinivas.
\newblock The module embedding theorem via towers of algebras.
\newblock {\em J. Funct. Anal.}, 280(11):Paper No. 108965, 52, 2021.

\bibitem[GdlHJ89]{MR999799}
F.~M. Goodman, P.~de~la Harpe, and V.~F.~R. Jones.
\newblock {\em Coxeter graphs and towers of algebras}, volume~14 of {\em Mathematical Sciences Research Institute Publications}.
\newblock Springer-Verlag, New York, 1989.

\bibitem[GJS10]{MR2732052}
A.~Guionnet, V.~F.~R. Jones, and D.~Shlyakhtenko.
\newblock Random matrices, free probability, planar algebras and subfactors.
\newblock In {\em Quanta of maths}, volume~11 of {\em Clay Math. Proc.}, pages 201--239. Amer. Math. Soc., Providence, RI, 2010.

\bibitem[GMP{\etalchar{+}}23]{MR4598730}
P.~Grossman, S.~Morrison, D.~Penneys, E.~Peters, and N.~Snyder.
\newblock The extended {H}aagerup fusion categories.
\newblock {\em Ann. Sci. \'Ec. Norm. Sup\'er. (4)}, 56(2):589--664, 2023.

\bibitem[Jon83]{MR0696688}
V.~F.~R. Jones.
\newblock Index for subfactors.
\newblock {\em Invent. Math.}, 72(1):1--25, 1983.

\bibitem[Jon87]{MR0934296}
V.~F.~R. Jones.
\newblock Subfactors of type {${\rm II}_1$} factors and related topics.
\newblock In {\em Proceedings of the {I}nternational {C}ongress of {M}athematicians, {V}ol. 1, 2 ({B}erkeley, {C}alif., 1986)}, pages 939--947. Amer. Math. Soc., Providence, RI, 1987.

\bibitem[Jon99]{jones1999planaralgebrasi}
V.~F.~R. Jones.
\newblock Planar algebras, {I}, 1999.
\newblock \url{https://arxiv.org/abs/math/9909027}.

\bibitem[Jon00]{MR1865703}
V.~F.~R. Jones.
\newblock The planar algebra of a bipartite graph.
\newblock In {\em Knots in {H}ellas '98 ({D}elphi)}, volume~24 of {\em Ser. Knots Everything}, pages 94--117. World Sci. Publ., River Edge, NJ, 2000.

\bibitem[Jon19]{Jon19}
V.~F.~R. Jones.
\newblock Lecture notes on planar algebras.
\newblock Vanderbilt University, Fall 2019.
\newblock \url{https://my.vanderbilt.edu/jonesvf/vanderbilt-course-fall-2019-planar-algebras/}.

\bibitem[Jon22]{MR4374438}
V.~F.~R. Jones.
\newblock Planar algebras, {I}.
\newblock {\em New Zealand J. Math.}, 52:1--107, 2021 [2021--2022].

\bibitem[JP11]{MR2812459}
V.~F.~R. Jones and D.~Penneys.
\newblock The embedding theorem for finite depth subfactor planar algebras.
\newblock {\em Quantum Topol.}, 2(3):301--337, 2011.

\bibitem[JP17]{MR3687214}
C.~Jones and D.~Penneys.
\newblock Operator algebras in rigid {$\rm C^*$}-tensor categories.
\newblock {\em Comm. Math. Phys.}, 355(3):1121--1188, 2017.

\bibitem[JY21]{MR4261588}
N.~Johnson and D.~Yau.
\newblock {\em 2-dimensional categories}.
\newblock Oxford University Press, Oxford, 2021.

\bibitem[Kaw95]{MR1308617}
Y.~Kawahigashi.
\newblock On flatness of {O}cneanu's connections on the {D}ynkin diagrams and classification of subfactors.
\newblock {\em J. Funct. Anal.}, 127(1):63--107, 1995.

\bibitem[Lon89]{MR1027496}
R.~Longo.
\newblock Index of subfactors and statistics of quantum fields. {I}.
\newblock {\em Comm. Math. Phys.}, 126(2):217--247, 1989.

\bibitem[LR97]{MR1444286}
R.~Longo and J.~E. Roberts.
\newblock A theory of dimension.
\newblock {\em $K$-Theory}, 11(2):103--159, 1997.

\bibitem[Mon23]{MR4593126}
Michael Montgomery.
\newblock Colored planar algebras for commuting squares and applications to {H}adamard subfactors.
\newblock {\em J. Funct. Anal.}, 285(5):Paper No. 110010, 56, 2023.

\bibitem[M{\"u}g03]{MR1966524}
M.~M{\"u}ger.
\newblock From subfactors to categories and topology. {I}. {F}robenius algebras in and {M}orita equivalence of tensor categories.
\newblock {\em J. Pure Appl. Algebra}, 180(1-2):81--157, 2003.

\bibitem[MW10]{MW10}
K.~Morrison and K.~Walker.
\newblock The graph planar algebra embedding theorem.
\newblock (preprint) \url{http://tqft.net/gpa}, 2010.

\bibitem[NT13]{MR3204665}
S.~Neshveyev and L.~Tuset.
\newblock {\em Compact quantum groups and their representation categories}, volume~20 of {\em Cours Sp\'ecialis\'es [Specialized Courses]}.
\newblock Soci\'et\'e{} Math\'ematique de France, Paris, 2013.

\bibitem[Pop94]{MR1278111}
S.~Popa.
\newblock Classification of amenable subfactors of type {II}.
\newblock {\em Acta Math.}, 172(2):163--255, 1994.

\bibitem[Pop95]{MR1334479}
S.~Popa.
\newblock An axiomatization of the lattice of higher relative commutants of a subfactor.
\newblock {\em Invent. Math.}, 120(3):427--445, 1995.

\end{thebibliography}
\end{document}